\documentclass[twoside,11pt]{article}

\usepackage{blindtext}

\usepackage[abbrvbib, preprint]{jmlr2e}

\usepackage{amsmath,mathtools}
\usepackage{booktabs}
\usepackage{array}
\usepackage{enumitem}
\usepackage{microtype}
\usepackage{graphicx}
\usepackage{mathrsfs}
\usepackage{tikz}
\usetikzlibrary{positioning,arrows.meta,fit}

\newtheorem{condition}{Condition}

\newcommand{\relint}{\operatorname{relint}}

\newcommand{\N}{\mathbb{N}}
\newcommand{\R}{\mathbb{R}}

\newcommand{\E}{\mathbb{E}}

\usepackage{lastpage}
\jmlrheading{}{2026}{}{}{}{}{Álvaro López-Caro, Anders Jonsson and Miguel Calvo-Fullana}

\ShortHeadings{A Convex Analytic Theory for Nonstationary CMDPs}{López-Caro et al.}
\firstpageno{1}

\begin{document}

\title{A Convex Analytic Theory for Nonstationary Constrained Markov Decision Processes with Borel Spaces}

\author{\name Álvaro López-Caro \email alvaro.lopezc@upf.edu \\
       \addr Department of Engineering\\
       Universitat Pompeu Fabra\\
       Barcelona, Spain
       \AND
       \name Anders Jonsson \email anders.jonsson@upf.edu \\
       \addr Department of Engineering\\
       Universitat Pompeu Fabra\\
       Barcelona, Spain
       \AND
       \name Miguel Calvo-Fullana \email miguel.calvo@upf.edu \\
       \addr Department of Engineering\\
       Universitat Pompeu Fabra\\
       Barcelona, Spain}

\editor{My editor}

\maketitle
\thispagestyle{plain}

\begin{abstract}
Sequential decision problems often need to accommodate several long-term performance criteria. In constrained Markov decision processes, this can make randomization essential for optimality and raises a basic structural question: how complex must an optimal randomized policy be in models with general, possibly continuous, state and action spaces? We study this question for nonstationary Borel models under expected total reward criteria through the convex geometry of state-action marginal flows. Analyzing the minimal faces containing extreme points of the constrained flow set, we show that the optimal randomization pattern, attained at an extreme feasible flow, has a rigid finite-dimensional structure: randomization occurs only at finitely many state-time atoms, with total degree matching the dimension of the corresponding minimal face and bounded by the number of active constraints. This reduces the relevant randomization to a finite product of simplices and yields two representations in terms of deterministic Markov policies: one at the policy level, through a staircase triangulation of that polytope, and another at the induced flow or strategic-measure level, via direct flow-splitting. We extend classical structural results to nonstationary Borel models without requiring absorption or transience assumptions and go further by uncovering a finite-dimensional geometry within an otherwise infinite-dimensional stochastic control problem.
\end{abstract}


\section{Introduction}
\label{intro}

Markov Decision Processes (MDPs) provide a general mathematical framework for sequential decision-making under uncertainty. \citet{blackwellDiscountedDynamicProgramming1965, blackwell1967positive} and \citet{Strauch1966} pioneered the theory of MDPs with Borel state and action spaces under the Expected Total Reward (ETR) criterion. \citet{furukawaMARKOVDECISIONPROCESS1968}, \citet{hindererFoundationsNonstationaryDynamic1970} and \citet{DynkinYushkevich} extended the former key findings, establishing the foundations of general nonstationary MDPs. A comprehensive overview of this subject and other important references can be found in \citet{feinbergTotalRewardCriteria2002}.

All these fundamental contributions primarily adopt the Dynamic Programming (DP) approach, securing the existence of optimal policies through the Bellman optimality equations under suitable semicontinuity, compactness and reward convergence assumptions. Furthermore, nonstationary MDPs can be embedded into stationary models using the known time-augmentation transformation, described in \citet[Section 8]{schalConditionsOptimalityDynamic1975}, allowing many stationary existence and structural results to be transferred to the nonstationary setting, provided that the corresponding assumptions are satisfied in the augmented model. In particular, under suitable regularity assumptions, \citet[Theorems 15.2 and 16.2]{schalConditionsOptimalityDynamic1975} established the existence of a deterministic stationary policy in a general (stationary) Borel MDP that is uniformly optimal, that is, that maximizes the ETR conditioned on any choice of initial state. The latter is one of the most powerful and broadly used results in the literature, while the aforementioned transformation yields an equivalent deterministic nonstationary optimal policy in the nonstationary setting. Thus, the classical theory provides an extensive treatment of optimality and sufficient classes of (optimal) policies under different configurations. However, this becomes substantially more intricate when additional performance objectives are introduced. 

In many sequential decision problems, compressing all consequences of a decision into one scalar is a useful abstraction but neither natural nor innocuous. Hence one has to consider several forms of reward and this leads to a multiobjective MDP, where we will again consider the ETR criterion for each of the objectives we would like to maximize. Since there might not exist a single policy that is optimal for every criterion, Constrained Markov Decision Processes (CMDPs) arise as one of the most natural mechanisms for selecting among trade-offs between them, by treating one criterion as the primary objective while the remaining objectives are required to satisfy prescribed constraints or performance levels to be considered feasible.

\citet{Frid1972} was one of the first researchers to write about MDPs with multiple criteria. Example \(1\) in his original paper shows that randomization is not a mathematical artifact and, on the contrary, it may be necessary to achieve the best possible feasible policy. Moreover, Example \(2\) indicates that such an optimal policy may change given different initial conditions. Thus, CMDPs are commonly formulated in terms of \(p\)-optimality in the sense of \citet{hindererFoundationsNonstationaryDynamic1970}, i.e. a feasible policy is optimal if it maximizes the ETR associated with the main objective given an initial fixed distribution \(p\), and an optimal policy need not be deterministic unlike in the unconstrained case. This creates the need for new existence results and raises a fundamental structural question: how much randomization is necessary for optimality and to what extent can an optimal randomized policy be represented by deterministic policies? Our paper addresses this question for a general nonstationary Borel CMDP.

Since we are no longer dealing with a single objective, the DP approach is not readily available to us anymore. The other natural way of dealing with a CMDP is the so-called convex analytic approach. The latter has been formulated and extensively studied in the stationary literature, so we will now review its main developments and results in that setting before returning to the nonstationary one and discussing which questions remain unresolved.

\subsection{The Convex Analytic Approach in Stationary CMDPs}

The convex analytic approach relies on the idea of reframing the original optimization problem over the set of policies as a static optimization problem over the set of occupation measures, which encode the expected number of visits to each measurable set of state-action pairs of the controlled process. This representation seeks to allow the ETR criteria to be expressed as linear functionals of these measures on the appropriate ambient vector space. This linear-programming formulation can be traced back to the works of \citet{Manne} and the general convex analytic approach was developed by \citet{dermanFiniteStateMarkovian1970}; see the references therein. Later important developments can be found in the well-known CMDP monograph of \cite{altmanConstrainedMarkovDecision1999}, as well as in the surveys by \cite{piunovskiiControlledRandomSequences1998} and \cite{borkarConvexAnalyticMethods2002}. 

However, even in the stationary setting, the literature on the convex analytic method for the ETR criteria without additional restrictive conditions is scarce. Indeed, the approach might fail if the occupation measures diverge and the analysis behind their characterization becomes harder regardless; see \citet[pp. 357--358]{borkarConvexAnalyticMethods2002}. A series of papers by \citet{dufourExpectedTotalCost2012}, \citet{dufourExpectedTotalCost2013} and \citet{dufourConvexProgrammingApproach2019} are able to successfully implement the convex analytic approach and obtain existence results under very general conditions. Otherwise, structural results on which we will focus in the following typically impose transience/absorption properties on the MDP so that the expected lifetime of the underlying process is finite in order to avoid this problem, discounted models being the most studied case with geometric decay of the occupation measures.

In the context of a plain single-constraint discounted CMDP with a countable state space, \citet{sennottConstrainedDiscountedMarkov1991} established the existence of two types of optimal representations: a Bernoulli-modulated policy, obtained by randomly selecting one of two deterministic stationary policies at the initial time, and a stationary randomized policy which randomizes between their actions at each visit to a state. Crucially, both constructions involve deterministic stationary policies that differ in at most one state, a property that a representation may have and which we will call being simple or adjacent. This contribution showcases two levels of sufficient randomization or control: at the level of the underlying process or, equivalently, of the strategic measure of the full trajectory (what is called a policy mixture) and at the level of the policy itself. 

For a general discounted CMDP with a countable state space and bounded-above rewards, \citet[Theorem 2.1 and Corollary 5.3]{FeinbergConstrainedDiscountedDynamic1996} proved, under suitable regularity conditions, the existence of an optimal \(m\)-randomized stationary policy, that is, a randomized Markov policy that uses at most \(m\) actions more than a deterministic Markov policy across all states, where \(m\) denotes the number of constraints as a convention we will carry throughout the introduction. Given this finite randomization structure, they proved the existence of an optimal policy mixture of \(m+1\) deterministic stationary policies, also called an \(m\)-deterministic stationary policy. Under these conditions, \citet[Theorem 10.2]{FeinbergRothblum2012} developed a splitting algorithm which, applied to \(m\)-randomized stationary policies, yields the existence of an optimal \(m\)-deterministic stationary policy whose deterministic components are also ordered in a list of adjacent pairs, thus recovering what we call a simple \(m\)-deterministic representation. \citet{feinbergConstrainedDiscountedMarkov2020} extended this result, though losing the adjacency property, to a Borel setting with general unbounded rewards. Moreover, they introduced the notion of a chattering stationary policy, which is a randomized stationary policy that can be expressed as a convex combination of finitely many deterministic stationary policies at every state, proving the sufficiency of such a class of policies with a support of cardinality \(m+1\), said to be of order \(m\). In terms of the two levels of randomization we talked about, we can view a chattering policy as an \textit{ex post} mixture of the underlying deterministic components as opposed to the \textit{ex ante} mixture given by an \(m\)-deterministic representation of the same induced occupation measure. Precise and generalized definitions of these policy classes are provided in Subsection \ref{subsec:model}.

The relationship between the extreme points of constrained sets of occupation measures, the finite (\(m\)-)randomization phenomenon and the existence of optimal \(m\)-deterministic stationary policies was also studied for other optimality criteria for which an initial key overview can be found in the works of \citet{altmanConstrainedMarkovDecision1999} for a countable state space and \citet{borkarErgodicControlMarkov1994,borkarConvexAnalyticMethods2002} for a Borel model, respectively (the construction of the latter being very significant to our work). Going back to the ETR criterion, \citet[Section 9]{FeinbergRothblum2012} established the existence of an optimal \(m\)-deterministic stationary policy for an absorbing Borel CMDP with bounded-above rewards and under general compactness, semicontinuity and convergence conditions. The role of these necessary model assumptions, as well as their extensions to nonstationary models, will be discussed in Subsection \ref{subsubsec:model-assumptions}.

A substantial part of the subsequent literature on absorbing CMDPs has focused on the more restrictive class of uniformly absorbing models, introduced by \citet[Definition 3.6]{feinbergSufficiencyDeterministicPolicies2019}. Recent papers, such as \citet{dufourAbsorbingMarkovDecision2024,piunovskiyContinuityProjectionMapping2024,zhangFurtherRemarksAbsorbing2024} among others, have further clarified how this restriction is motivated by the fact that the uniformly absorbing property characterizes when the set of occupation measures may be compact or the projection mapping between the set of strategic measures and the former is continuous under appropriate topologies, which is essential for the convex analytic approach to work and the desired structural results to hold. Under this framework, \citet[Theorem 3.8]{feinbergSufficiencyDeterministicPolicies2019} proved through a classical purification process that deterministic policies are sufficient in uniformly absorbing and atomless (i.e. the initial distribution and the probability transitions being atomless measures) Borel CMDPs with bounded rewards, without imposing additional continuity or compactness conditions, and extended this result to unbounded rewards under additional assumptions. More recently, \cite{dufourFeinbergPiunovskiyTheoremIts2025} extended this same sufficiency result to a more general framework with measurable state spaces as a consequence of establishing, before adding the atomless hypothesis, the sufficiency of chattering stationary policies of order at most \(d\), where \(d\) in this case denotes the dimension of the performance vector. Their approach relies on a characterization of the extreme points of sets of occupation measures satisfying integral equality constraints, under the absorption hypothesis. Building on these results, \citet{dufourAbsorbingMarkovDecision2025a} proved in this setting that \(d\)-deterministic stationary policies are sufficient to reproduce every attainable performance vector, along with an interesting geometric characterization of the faces of the set of occupation measures and of the minimal number of deterministic stationary components required for such representations.

Moving beyond uniformly absorbing models, \citet{piunovskiyExtremeOccupationMeasures2024} considered Borel CMDPs with a costless absorbing state, allowing some policies to induce infinite occupation measures. They proved that every extreme finite occupation measure is induced by a deterministic stationary policy and established the sufficiency of \(m\)-deterministic policies under suitable semicontinuity--compactness conditions, nonnegative costs and the requirement that policies inducing infinite occupation measures have an infinite value in at least one criterion. Finally, \citet{jaskiewiczConstrainedMarkovDecision2019} were able to recover a structural result such as Feinberg-Piunovskiy's Theorem for Borel CMDPs under the ETR criterion and bounded-above rewards, without requiring absorption or transience. In particular, they first established the existence of optimal randomized stationary policies under already mentioned suitable semicontinuity, compactness and convergence conditions, however adding a feasibility condition and requiring the transition probabilities to admit densities continuous in the action variable. The sufficiency of deterministic stationary policies then follows by assuming that the Borel algebra on the state space has no conditional atoms in the subalgebra generated by the density functions and the action correspondence, thus restricting the class of models beyond just nonatomic ones and requiring additional regularity conditions on the transition probabilities but completely dropping the absorption assumption.

\subsection{Towards a Convex Analytic Theory for Nonstationary Borel CMDPs: Motivation and Contributions}

Although a nonstationary CMDP can always be formally reformulated as a stationary one by the aforementioned transformation, the latter does not by itself place the resulting model within the classes for which most of the preceding stationary structural results are available. In particular, the time-augmented process may have infinite expected lifetime and its occupation measures have infinite total mass, so it is neither transient nor absorbing in the sense required by the standard finite-occupation formulations. One may artificially introduce this (uniform) absorption through subsequent transformations but preserving the original undiscounted performance criteria then requires a corresponding rescaling of the one-stage rewards, which may destroy the boundedness assumptions imposed by many of the previous results. Thus, to the best of our knowledge, the structural conclusions reviewed above cannot in general be recovered for the general nonstationary setting by applying known stationary reductions. In our work, we consider bounded-above one-stage rewards under the classical semicontinuity--compactness assumptions, together with feasibility and convergence assumptions which will be introduced formally in subsection  \ref{subsubsec:model-assumptions}. A detailed discussion on the relation between this setting and others in the literature, along with reasons why this setting may not be reducible to the stationary one, can be found in Appendix~\ref{app:transformation}. The latter is not the case of the work done by \citet{feinbergMultipleObjectiveNonatomic2000, FeinbergNonatomicTotalRewards2002}, in which they do establish the existence of an optimal deterministic Markov policy for an atomless nonstationary Borel model, though assuming essentially negative rewards in the sense of \citet{hindererFoundationsNonstationaryDynamic1970}, a stronger assumption with which one can appropriately kill the process. Regarding the rest of the limited nonstationary Borel literature, we highlight the existence result of \citet{unbound} for a nonstationary setting with unbounded rewards.

It is now clear that there is a strong motivation for the direct treatment of the nonstationary Borel CMDP with the ETR criteria in order to establish structural results on the optimal randomization pattern in this setting. Not only that, but we can notice how these results in the stationary setting are also incomplete and not only for the ETR criteria. That is, the simplicity property is lost and the existence of an optimal representation consisting of a constant-weight convex combination of deterministic policies has not been achieved in the general Borel setting, with or without absorption.

In this paper, we develop a unified convex analytic theory for nonstationary Borel CMDPs that addresses these gaps in the literature and provides a comprehensive geometric characterization of sufficient optimal randomization, arriving at two simple optimal representations in terms of deterministic Markov policies. We work with state-action marginal flows, which retain the analytic advantages of occupation measures while avoiding the need to aggregate an infinite sequence into a single finite measure. Thus, the remainder of the paper is organized as follows. Section \ref{sec_prelim} introduces the nonstationary Borel model, along with the ETR criteria and the necessary model assumptions. In Section \ref{sec:flow-compactness}, we establish the compactness and convexity properties required for optimization and prove the existence of an optimal flow that is an extreme point of the constrained flow set. We further characterize the attainable flow set through the so-called flow balance equations, thereby establishing the sufficiency of randomized Markov policies to generate all attainable flows in our nonstationary setting.
Combining a characterization of the extreme points of the
unconstrained flow set in terms of deterministic Markov policies with an extension of the classical decomposition result of \citet{dubins:62}, we show that any extreme feasible flow can be expressed as a convex combination of at most $a^\star+1$ flows induced by deterministic Markov policies, where $a^\star$ denotes the number of active constraints at that flow. 
In particular, an extreme optimal flow admits such a decomposition with at most $m+1$ components, where $m$ is the total number of constraints.
Through disintegration, we prove that chattering policies of order at most $m$ constitute
a sufficient class of policies for optimality.

Section~\ref{sec:finite_randomization_product_simplices} develops the main structural and geometric contributions of the paper. Starting from an extreme optimal flow and building on the previous results, we construct local two-sided perturbations of the inducing Markov policy and show that they propagate affinely through the nonstationary dynamics into two-sided directions of the whole state--action flow space. This perturbation mechanism reveals the
local geometry of the unconstrained flow set: the space of
all two-sided directions through the optimal flow coincides
with the direction space of the minimal face containing it. Extremality in the constrained flow set then bounds the
dimension of this minimal face by the number $a^\star\leq m$
of active constraints. This identifies the finite-dimensional geometry that ultimately controls all optimal randomization.

We next translate this geometric restriction back to the policy itself. We prove that genuine randomization is supported, up
to state marginal null sets, only at point atoms of the
induced state marginals and the randomization contributed by different atomic state--time pairs is independent. This yields a nonstationary finite-randomization theorem: an extreme optimal flow can be induced by a Markov policy that is deterministic everywhere except at finitely many atomic state--time pairs and uses, in total, a number of actions \(D\leq a^\star\leq m\) in excess of determinism that coincides with the dimension of the minimal face containing said extreme optimal flow. Conversely, we characterize extreme feasible flows through
a full-column-rank condition on the effects of
elementary perturbations on the active constraints.
The sufficiency of deterministic Markov policies under
nonatomic dynamics is recovered as an immediate consequence
of this structural characterization.

Once this finite randomization structure has been
established, the remaining randomization can be described
within a finite product of probability simplices, which
we call the randomization polytope. Its vertices correspond to deterministic
restrictions of the optimal policy obtained by selecting one
supported action at each randomized state--time atom.
The resulting randomization pattern is represented
by a point in the relative interior of this polytope and a staircase triangulation
yields a convex representation of this point in terms of
\(D+1\) vertices, ordered so that consecutive
vertices are adjacent. At the policy level, this yields an optimal representation in the form of
a convex combination of \(D+1\) deterministic Markov
policies satisfying the simplicity property. The staircase
geometry further allows us to characterize degeneracy
in these representations.

A second construction operates directly at the flow level. By adapting the splitting procedure of \citet{FeinbergRothblum2012} to the nonstationary Borel setting, we successively extract flows induced by
deterministic restrictions until the residual policy
becomes deterministic. The finite-randomization structure guarantees that this procedure terminates after finitely many steps and produces a convex decomposition of the optimal flow into at most \(D+1\) deterministic Markov flows. Resolving degenerate iterations yields an ordering in which consecutive deterministic policies are again adjacent and, eventually, an optimal simple \(D\)-deterministic representation. We interpret the splitting
procedure in terms of the two-sided perturbation geometry
and show that it also generates a maximal staircase
simplex of the randomization polytope.

Finally, we investigate the relationship between these two representations. Although both are generated by the same finite randomization pattern and both admit an adjacent staircase structure, their deterministic components and convex weights need not coincide. The difference is caused by reachability: the kernel decomposition depends only on the local action probabilities at the randomized state--time pairs, while the flow decomposition also depends on how likely each deterministic restriction is to reach those pairs. We derive an
explicit correspondence between the two representations
and illustrate through a CMDP example how they may give
rise to incompatible staircase simplices and different
forms of degeneracy.

\section{Preliminaries}
\label{sec_prelim}

Following the structure laid out in the introduction, we will start by formulating the nonstationary Borel model along with the precise mathematical definitions and notation in order to handle the nonstationary setting and the relevant classes of policies involved in our structural results. After that, we will formally construct and justify the Expected Total Reward optimality criteria and their equivalent convex analytic formulation, as well as present and discuss the necessary model assumptions we will require throughout our work.

\subsection{Model Formulation and Randomization Classes of Policies}
\label{subsec:model}

Let \(\N\) be the set of positive integers. Moreover, we denote \(\N_0:=\N\cup\{0\}\) and \(\R_{-}:=\R\cup\{-\infty\}\). We consider a discrete-time nonstationary multicriteria Markov Decision Process defined by the tuple
\(
    \mathcal M
    =
    \bigl(
        \{\mathsf S_t\}_{t\in\mathbb N_0},
        \{\mathsf A_t\}_{t\in\mathbb N_0},
        \{\Psi_t\}_{t\in\mathbb N_0},
        p_{\mathrm{init}},
        \{p_t\}_{t\in\mathbb N_0},
        \{\mathsf r_t\}_{t\in\mathbb N_0}
    \bigr),
\)
such that:

\begin{enumerate}
    \item \(\{\mathsf S_t\}_{t\in\mathbb N_0}\) and \(\{\mathsf A_t\}_{t\in\mathbb N_0}\) are sequences of standard Borel spaces representing,
respectively, the state and action spaces at each time \(t\in\N_0\). That is, they are Borel subsets of Polish (complete, separable and metrizable) spaces, equipped with their induced metrizable topology and their corresponding Borel \(\sigma\)-algebras.

    \item At time \(t\in\mathbb N_0\), the actions available at a state \(s\in\mathsf S_t\) are
described by a nonempty-valued multifunction
\(
    \Psi_t:\mathsf S_t\rightrightarrows\mathsf A_t.
\)
Thus, \(\Psi_t(s)\) is precisely the set of admissible actions that may be chosen when
the current state is \(s\) at time \(t\). We denote its graph by
\(
    K_t:=\operatorname{Gr}(\Psi_t)
    =\{(s,a)\in\mathsf S_t\times\mathsf A_t:a\in\Psi_t(s)\}.
\)
We assume that \(K_t\in\mathcal B(\mathsf S_t\times\mathsf A_t)\), where the latter represents the (Borel) product \(\sigma\)-algebra, and that
\(\Psi_t\) admits a measurable selector. In other words, there also exists a measurable map
\(\tilde{f}_t:\mathsf S_t\to\mathsf A_t\) such that
\(\tilde{f}_t(s)\in\Psi_t(s)\) for every \(s\in\mathsf S_t\).

    \item The controlled dynamics of the environment are Markovian, given by a sequence \(\{p_t\}_{t\in\N_0}\) of stochastic kernels \(p_t\) on \(\mathsf S_{t+1}\) given \(K_t\), representing the probability transitions, and a probability measure \(p_{\mathrm{init}}\in\mathcal P(\mathsf S_0)\) which stands for the fixed initial state distribution of the process.

    \item \(\{\mathsf r_t\}_{t\in\mathbb N_0}\) is a sequence of \((m+1)\)-dimensional vectors 
\[
    \mathsf r_t(s,a)
    =
    \bigl(r_t^0(s,a), r_t^1(s,a), \ldots, r_t^{m}(s,a)\bigr)\in(\R_{-})^{m+1}, \forall (s,a) \in K_t, t\in\mathbb{N}_0,
\]
of measurable bounded-above rewards, where \( m\in\mathbb{N}_0 \) such that \(m+1\) is the number of objectives in our problem.
\end{enumerate}

Let us define recursively
\(
    \mathsf H_0:=\mathsf S_0,
\)
\(
    \mathsf H_t
    :=
    \mathsf H_{t-1}\times\mathsf A_{t-1}\times\mathsf S_t,\forall t\geq1.
\)
The previous set includes all histories up to time \(t\in\mathbb{N}_0\), written as \(h_t=(s_0,a_0,\ldots,s_{t-1},a_{t-1},s_t)\in\mathsf H_t\), and it is equipped with the product \(\sigma\)-algebra \(\mathcal B(\mathsf H_t)\).

A policy is a sequence \(\pi=\{\pi_t\}_{t\in\mathbb N_0}\) of stochastic kernels \(\pi_t\) on \(\mathsf A_t\) given
\(\mathsf H_t\), satisfying the admissibility condition
\(
    \pi_t(\Psi_t(s_t)\mid h_t)=1,
    \forall h_t\in\mathsf H_t.
\)
The collection of all (admissible) policies is denoted by \(\Pi\).

A policy \(\pi\in\Pi\) is a \emph{randomized Markov policy} if, for every time
\(t\in\N_0\), its decision rule depends on a history only through its current state,
that is, \(\pi_t(\cdot\mid h_t)=\pi_t(\cdot\mid s_t), \forall h_t\in\mathsf H_t\). We denote the class
of randomized Markov policies by \(\Pi_{RM}\). A policy
\(\pi\in\Pi_{RM}\) is \emph{deterministic Markov} if, for every time \(t\in\N_0\), there exist measurable
selectors \(f_t:\mathsf S_t\to\mathsf A_t\), with
\(f_t(s)\in\Psi_t(s)\), such that
\(\pi_t(\cdot\mid s)=\delta_{f_t(s)}(\cdot), \forall s\in\mathsf S_t\). The set of
deterministic Markov policies is denoted by \(\Pi_M\).

The canonical trajectory space consists of
\(
    \Omega\equiv\mathsf H_\infty
    :=
    \prod_{t=0}^{\infty}(\mathsf S_t\times\mathsf A_t),
\)
equipped with the product topology and the corresponding product
\(\sigma\)-algebra \(\mathcal F\). Since all factors are standard Borel and
the product is countable, \((\Omega,\mathcal F)\) is again a standard Borel
space \cite[Lemma~6.4.2]{bogachev:07} and \(\mathcal F=\mathcal B(\Omega)\). For
\(\omega=(s_0,a_0,s_1,a_1,\ldots)\in\Omega\), the canonical coordinate
projections are \(S_t(\omega)=s_t\) and \(A_t(\omega)=a_t\). That is, \(\{S_t\}_{t\in\N_0}\) and \(\{A_t\}_{t\in\N_0}\) are the stochastic state and action processes induced by our model \(\mathcal M\), respectively. Given the random vector \(H_t=(S_0,A_0,\ldots,S_{t-1},A_{t-1},S_t)\), we write
\(
    \mathcal H_t
    :=
    \sigma(H_t)
\)
for the information available immediately before the action at a given time \(t\in\N_0\).

Let \(\mathsf S\) and \(\mathsf A\) be arbitrary standard Borel spaces. For a probability measure \(\mu\) on \(\mathsf S\) and a stochastic
kernel \(\varphi\) on \(\mathsf A\) given \(\mathsf S\), we denote by
\(
    \bigl[\mu\otimes\varphi\bigr](ds,da)
\)
or simply \(\mu(ds)\varphi(da\mid s)\), \(s\) being a dummy variable,
the unique probability measure on
\(\mathsf S\times\mathsf A\) satisfying
\[
    \bigl[\mu(ds)\varphi(da\mid s)\bigr](B\times C)
    =
    \int_B \varphi(C\mid s)\,\mu(ds),
\]
for every \(B\in\mathcal B(\mathsf S)\) and
\(C\in\mathcal B(\mathsf A)\), whose existence and uniqueness follow
from \citet[Theorem~10.7.2]{bogachev:07}. Since this measure is
unchanged by modifying \(\varphi\) on a \(\mu\)-null set, we use the
same notation for a measurable kernel of finite signed measures
\(\varphi(da\mid s)\), called a signed kernel, which is probability-valued
\(\mu\)-almost everywhere, the notation then referring to the measure
induced by any stochastic version of \(\varphi\). The same notation and rectangle identity extend, by
Jordan decomposition, to finite signed measures \(\mu\)
and signed kernels \(\varphi\) satisfying
\(
    \int_{\mathsf S}
    |\varphi(\cdot\mid s)|(\mathsf A)\,|\mu|(ds)<+\infty,
\)
where \(|\cdot|\) denotes the total variation measure.

The extension of the previous result is well known as the Ionescu--Tulcea theorem \cite[Corollary~10.7.4]{bogachev:07}. That is, for every policy \(\pi\in\Pi\) there exists
a unique probability measure \(P^\pi\in\mathcal P(\Omega)\) such that, for any \(t\in\N_0\), \(P^\pi(S_0\in B)=p_{\mathrm{init}}(B)\), 
\[  
    P^\pi(S_{t+1}\in C\mid\mathcal H_t\vee\sigma(A_t))
    =p_t(C\mid S_t,A_t)
    \quad \text{and} \quad
    P^\pi(A_t\in D\mid\mathcal H_t)
    =\pi_t(D\mid H_t),
\]
\(P^\pi\)-almost surely
for any \(B\in\mathcal B(\mathsf S_0)\),
\(D\in\mathcal B(\mathsf A_t)\) and
\(C\in\mathcal B(\mathsf S_{t+1})\). Furthermore, by construction, the admissibility structure of our model \(\mathcal M\) forces the concentration conditions \(\gamma_t^\pi(K_t)=1\), where \(\gamma_t^\pi:=P^\pi\circ(S_t,A_t)^{-1}={(S_t,A_t)}_\#P^\pi\in\mathcal P(\mathsf S_t\times \mathsf A_t)\) denotes the marginal of \(P^\pi\) on \(\mathsf S_t\times \mathsf A_t\) at a given time \(t\in\N_0\). Other useful marginals are the state marginals at each time \(t\) which we will denote by \(\mu_t^\pi:=P^\pi\circ S_t^{-1}={S_t}_\#P^\pi\in\mathcal P(\mathsf S_t)\). 

We call \(P^\pi\) the
\emph{strategic measure} induced by \(\pi\). We will denote expectations with
respect to it by \(\mathbb E^\pi\) and the set of all strategic measures induced by policies by \(\mathcal D := \{P^\pi : \pi \in \Pi\}\). Moreover, we will call 
\(
    \Gamma^\pi:=(\gamma_t^\pi)_{t\in\mathbb N_0}
\)
the \emph{state-action marginal flow} induced by \(\pi\). The set of all attainable
flows is denoted by
\(
    \Lambda:=\{\Gamma^\pi:\pi\in\Pi\}
\) and, analogously, the sets of attainable flows induced by randomized Markov policies or by deterministic Markov policies are denoted by \(\Lambda_{RM}:=\{\Gamma^\pi:\pi\in\Pi_{RM}\}\) and \(\Lambda_M:=\{\Gamma^\pi:\pi\in\Pi_M\}\), respectively.
Sometimes, we may have a strategic measure or a state-action flow induced by an unknown policy, hence denoted \(P\in\mathcal D\) or \(\Gamma=(\gamma_t)_{t\in\mathbb N_0}\in\Lambda\), respectively. However, if we know that the latter is induced by the former, we may denote it by writing \(\Gamma^P=(\gamma_t^P)_{t\in\mathbb N_0}\in\{\Gamma^Q:Q\in\mathcal D\}=\Lambda\). 

In particular, for an admissible family of measurable selectors
\(f=(f_t)_{t\in\N_0}\), we write
\(\delta_f\in\Pi_M\) for the deterministic Markov policy defined by
\(
    (\delta_f)_t(\cdot\mid s)
    :=
    \delta_{f_t(s)}(\cdot),
\) such that \(f_t(s)\in\Psi_t(s)\), \(\forall s\in\mathsf S_t, \ \forall t\in\N_0\).
When referring to the objects induced by this policy, we simplify the notation and write, for instance,
\(
    P^f:=P^{\delta_f}, \text{ }
    \Gamma^f:=\Gamma^{\delta_f}, \text{ }
    \gamma_t^f:=\gamma_t^{\delta_f} \text{ or }
    \mu_t^f:=\mu_t^{\delta_f}.
\)

Since \(\Omega\) is a standard Borel space, let \(\mathcal P(\Omega)\) be the set of
probability measures on \(\Omega\) and let
\(
    \mathscr M(\Omega)
    :=
    \sigma\{P\mapsto P(E):E\in\mathcal B(\Omega)\}
\)
be the evaluation \(\sigma\)-field on \(\mathcal P(\Omega)\). Then
\((\mathcal P(\Omega),\mathscr M(\Omega))\) is itself a standard Borel space; see
\citet[Appendix~5]{DynkinYushkevich}. In particular, the set
\(\mathcal D\) of strategic measures is a measurable subset of
\((\mathcal P(\Omega),\mathscr M(\Omega))\) and is convex as proved by
\citet[\S\S3.5 and 5.5]{DynkinYushkevich}. The measurability of other classes of restricted strategic measures, such as those induced by policies from \(\Pi_{RM}\) or \(\Pi_{M}\), is proved by \citet[Theorem~3.2]{Feinberg1996} in a stationary setting (though the results could be extended to the nonstationary case via time augmentation).

The first level of randomization we can now consider is strategic. More specifically, a policy \(\pi\in\Pi\) is called a
\emph{policy mixture} if there exists a probability
measure \(\xi\in\mathcal P(\mathcal D)\) such that
\(
    P^\pi(E)
    =
    \int_{\mathcal D}P(E)\,\xi(dP),
    \forall E\in\mathcal F.
\)
Moreover, \(\mathcal D\) is convex in the stronger barycentric sense of
Dynkin and Yushkevich: If \(\xi\) is a probability measure on
\((\mathcal D,\mathscr M(\Omega)|_{\mathcal D})\), then the probability
measure \(P_\xi\), defined exactly as
\(
    P_\xi(E):=\int_{\mathcal D}P(E)\,\xi(dP),
    \forall E\in\mathcal F,
\)
belongs again to \(\mathcal D\). In particular, every such
barycenter is itself generated by an admissible policy and any policy can trivially be represented as a policy mixture.

Of special interest are finite policy mixtures. That is, given \(k\in\N_0\), a policy \(\pi\) is called \(k\)-\emph{deterministic} if there exist
deterministic Markov policies \(\delta_{f^0},\ldots,\delta_{f^k}\in\Pi_M\) and
weights \(\alpha_j\geq0\), such that \(\sum_{j=0}^{k}\alpha_j=1\) and
\(
    P^\pi
    =
    \sum_{j=0}^{k}\alpha_jP^{f^j}.
\)
Operationally, this means that one of the deterministic Markov policies is
sampled at the beginning of the process according to
\((\alpha_0,\ldots,\alpha_{k})\) and is then followed for the entire
trajectory. Furthermore, we will say that the deterministic Markov policies
\(
    \pi^j:=\delta_{f^j},
\) ordered in a certain way,
satisfy the \emph{simplicity or adjacency property} if
consecutive deterministic policies \(\pi^{j-1}\) and \(\pi^j\) differ at
exactly one state--time pair, which we call being \emph{adjacent}, for all \(j=1,\ldots,k\). If this property holds, we say that \(\pi\) is a \emph{simple \(k\)-deterministic policy}.

At the kernel level, we can otherwise consider pointwise mixtures of finitely many deterministic Markov policies that randomize locally at each state--time pair over a finite set of actions. Formally, a \emph{chattering policy} of order \(k\in\N_0\) is a randomized Markov policy \(\pi\in\Pi_{RM}\) such that there exist deterministic Markov policies \(\delta_{f^0},\ldots,\delta_{f^k}\in\Pi_M\) and measurable functions \(\beta_{j,t}:\mathsf S_t\to[0,1]\), for all \(j=0,\ldots,k\) and \(t\in\N_0\), satisfying
\(
\sum_{j=0}^k \beta_{j,t}(s)=1
\)
and
\(
\pi_t(da\mid s)
=
\sum_{j=0}^k
\beta_{j,t}(s)\delta_{f_t^j(s)}(da),
\)
for every $t\in\N_0$ and $s\in\mathsf S_t$.

Ultimately, we can randomize at the policy level. Drawing from Game Theory terminology, given \(k\in\N_0\), we can define a \emph{behavioral mixture} of \(k+1\) deterministic Markov policies \(\pi^1,\ldots,\pi^{k+1}\in\Pi_M\) as a randomized Markov policy \(\pi\in\Pi_{RM}\) such that it belongs to the convex hull of the former deterministic policies, i.e. \(\pi\in\operatorname{conv}\{\pi^1,\ldots,\pi^{k+1}\}\). In particular, this is a chattering policy of order \(k\) with constant mixing weights \(\beta_{j,t}\equiv\alpha_j\) for all \(t\in\N_0\) and \(j=1,\ldots,k+1\). If the deterministic Markov policies \(\pi^j\) making up the behavioral mixture \(\pi\) can be ordered in such a way that they satisfy the simplicity property, we say that \(\pi\) is a \emph{simple policy} of order \(k\).

\subsection{The ETR Optimality Criteria and an Equivalent Convex Analytic Formulation}
\label{subsec:total-reward}

Since the reward functions are only bounded above, we will be dealing with random variables and functionals which may take the value \(-\infty\), hence considered in an \emph{extended-real} sense in \(\R_-\). Moreover, we will say that
a map \(f:C\to\R_{-}\) on a convex set \(C\) is
affine in the extended-real sense if it satisfies
\(f(\lambda x+(1-\lambda)y)
=\lambda f(x)+(1-\lambda)f(y)\) for every \(x,y\in C\) and
\(\lambda\in(0,1)\). This equality is unambiguous in our setting because
the value \(+\infty\) never occurs. Given any \(x\in\R_{-}\), we will write
\(
    x^+:=\max\{x,0\} \text{ and }
    x^-:=(-x)^+,
\)
with the conventions
\(
    (-\infty)^+=0, \
    (-\infty)^-=+\infty.
\)

For each \(n=0,\ldots,m\) and \(0\leq k\leq T<\infty\),
let us define the partial cumulative reward
\(
    \overline r_{k,T}^{\,n}
    :=
    \sum_{t=k}^{T}r_t^n(S_t,A_t),
\)
with the convention that \(\overline r_{k,T}^{\,n}:=0\) whenever \(T<k\).
Moreover, for \(k\leq T\leq\infty\), we denote the
stage-wise positive and negative reward accumulations by
\(
    \alpha_{k,T}^n
    :=
    \sum_{t=k}^{T}\bigl(r_t^n(S_t,A_t)\bigr)^+
    \text{ and }
    \beta_{k,T}^n
    :=
    \sum_{t=k}^{T}\bigl(r_t^n(S_t,A_t)\bigr)^-,
\) respectively.

In order for the cumulative rewards and their expectations
to be well defined in the extended-real sense over an
infinite time horizon, \(T=\infty\), we assume throughout the paper
the following General Convergence condition:
\begin{equation}
\tag{GC}
\label{eq:general-convergence}
    \mathbb E^\pi
    \left[
        \alpha_{0,\infty}^n
    \right]
    <\infty,
    \qquad
    \forall \pi\in\Pi,\quad n=0,\ldots,m.
\end{equation}
Under Condition~\eqref{eq:general-convergence}, the infinite
cumulative reward
\(
    \overline r_{k,\infty}^{\,n}
    :=
    \alpha_{k,\infty}^n-\beta_{k,\infty}^n
\)
is well defined \(P^\pi\)-almost surely for every
\(\pi\in\Pi\) and admits a policy-independent measurable
version on \(\Omega\) with values in \(\R_-\).
Moreover, for every \(0\leq k\leq T\leq\infty\), the
cumulative reward \(\overline r_{k,T}^{\,n}\) is
quasi-integrable under every strategic measure.
Consequently, we can define the expected cumulative
reward functionals at the policy and strategic-measure
levels, respectively, as
\[
    \overline R_{k,T}^{\,n}(\pi)
    :=
    \mathbb E^\pi
    \left[
        \overline r_{k,T}^{\,n}
    \right],
    \qquad
    \widehat R_{k,T}^n(P)
    :=
    \int_\Omega
        \overline r_{k,T}^{\,n}\,P(d\omega).
\]
Equivalently, at the flow level, for any attainable
flow \(\Gamma=(\gamma_t)_{t\in\N_0}\in\Lambda\), we define
\[
    R_{k,T}^n(\Gamma)
    :=
    \sum_{t=k}^{T}
        \int_{K_t}r_t^{n,+}\,d\gamma_t
    -
    \sum_{t=k}^{T}
        \int_{K_t}r_t^{n,-}\,d\gamma_t.
\]
All three functionals take values in \(\R_-\), with the
convention that they are identically zero whenever \(T<k\).
Furthermore, let
\(
    \Phi:\mathcal D\longrightarrow
    \prod_{t\in\N_0}
    \mathcal P(\mathsf S_t\times\mathsf A_t)
\),
defined by
\(
    \Phi(P):=\Gamma^P,
\)
denote the affine projection from the space of strategic
measures to the space of state--action marginal flows
so that \(\Phi(\mathcal D)=\Lambda\).
The three formulations of the expected cumulative
rewards are related through the functional identity
\(
    \overline R_{k,T}^{\,n}(\pi)
    =
    \widehat R_{k,T}^n(P^\pi)
    =
    R_{k,T}^n(\Gamma^\pi),
    \,
    \forall\pi\in\Pi.
\)
Equivalently,
\(
    \widehat R_{k,T}^n=R_{k,T}^n\circ\Phi.
\)
In particular, the expected reward over any finite or
infinite tail depends on a strategic measure only
through its sequence of state--action marginals.
Moreover, both \(\widehat R_{k,T}^n\) and
\(R_{k,T}^n\) are affine in the extended-real sense.

Accordingly, we define the Expected Total Reward (ETR)
criteria as
\[
    \overline R^{\,n}:=\overline R_{0,\infty}^{\,n},
    \qquad
    \widehat R^n:=\widehat R_{0,\infty}^n,
    \qquad
    R^n:=R_{0,\infty}^n,
\]
where the same \(n\)-th objective is formulated on
\(\Pi\), \(\mathcal D\) and \(\Lambda\), respectively.
Each of these functionals is the pointwise limit of its
finite-horizon counterpart as \(T\to\infty\).
Moreover, Condition~\eqref{eq:general-convergence},
together with the barycentric closure of \(\mathcal D\),
already guarantees uniform boundedness of the positive part of the ETRs. Namely,
\(
    \sup_{\pi\in\Pi}\overline R^{\,n,+}(\pi)<\infty.
\)
Consequently, all the ETR criteria are uniformly bounded
from above:
\[
    \sup_{\pi\in\Pi}\overline R^{\,n}(\pi)
    =
    \sup_{P\in\mathcal D}\widehat R^n(P)
    =
    \sup_{\Gamma\in\Lambda}R^n(\Gamma)
    <\infty.
\]
The details of the preceding construction and the
justification of these properties under
Condition~\eqref{eq:general-convergence} are provided
in Appendix~\ref{app:etr-construction}.

Now, in order to study the multiobjective problem introduced with \(\mathcal M\), we will consider the Constrained Markov Decision Process with the ETR criteria defined above, arriving at the following constrained optimization problem: Given constraint levels \(d=(d_1,\ldots,d_m)\in\mathbb R^m\) and a feasible set of policies 
\(
    F
    :=
    \{\pi\in\Pi:\overline R^{\,n}(\pi)\geq d_n,\ n=1,\ldots,m\}
\),
we want to find an optimal policy \(\pi^\star\) in the following sense:
\begin{equation}
\label{eq:crl}
    \sup_{\pi\in F}\overline R^{\,0}(\pi)=\overline R^{\,0}(\pi^\star).
\end{equation}

The previous supremum is also well defined, understood in the extended-real sense. However, we are interested in optimizing over the set of state-action marginal flows. Let us define the feasible set of flows
\(
    \Lambda_F
    :=
    \left\{
        \Gamma\in\Lambda:
        R^n(\Gamma)\geq d_n,\ n=1,\ldots,m
    \right\}.
\)
Since, for every \(\pi\in\Pi\) and \(n=0,\ldots,m\), \(
    \overline R^{\,n}(\pi)
    =
    \widehat R^n(P^\pi)
    =
    R^n(\Gamma^\pi),
    \text{ where }
    \Gamma^\pi=\Phi(P^\pi),
\)
it follows that
\(
    \Gamma^\pi\in\Lambda_F
    \text{ if and only if }
    \pi\in F.
\)
In other words, we trivially arrive at the conclusion that 
\(
    \{\Gamma^\pi:\pi\in F\}
    =
    \Lambda_F.
\)
It follows that
\(
    \sup_{\pi\in F}\overline R^{\,0}(\pi)
    =
    \sup_{\pi\in F}R^0(\Gamma^\pi)
    =
    \sup_{\Gamma\in\Lambda_F}R^0(\Gamma).
\)
Thus the original CMDP optimization problem~\eqref{eq:crl} is equivalent to finding an optimal state-action marginal flow \(\Gamma^\star\) such that
\begin{equation}
\label{eq:lp}
    \sup_{\Gamma\in\Lambda_F}R^0(\Gamma)=R^0(\Gamma^\star).
\end{equation}

That is, a feasible policy
\(\pi^\star\in F\) is optimal for~\eqref{eq:crl} if and only if its induced flow
\(\Gamma^{\pi^\star}\) is optimal for~\eqref{eq:lp}. Conversely, if a feasible flow
\(\Gamma^\star\in\Lambda_F\) is optimal, then every policy
\(\pi^\star\) satisfying
\(
    \Gamma^{\pi^\star}=\Gamma^\star
\)
is feasible and optimal for~\eqref{eq:crl}.

For such an optimal policy or flow to exist, as well as for the structural results we seek to be attainable, in the following we present the set of standing assumptions, along with the General Convergence condition \eqref{eq:general-convergence}, that will be used throughout this paper. The topologies and notions of measure convergence associated with these conditions can be found in Appendix~\ref{app:topologies}.

\subsection{Model Assumptions}
\label{subsubsec:model-assumptions}

We assume that \emph{either} Condition~\ref{cond:W} or
Condition~\ref{cond:S} below holds, along with Conditions \eqref{eq:general-convergence}, \ref{cond:C} and \ref{cond:F}.

{
\renewcommand{\thecondition}{(W)}
\begin{condition}
\label{cond:W}
For every \(t\in\mathbb N_0\):

\smallskip
\noindent
\textup{(W1)}
The correspondence
\(\Psi_t:\mathsf S_t\rightrightarrows\mathsf A_t\) is nonempty
compact-valued and upper semicontinuous.

\smallskip
\noindent
\textup{(W2)}
The map
\(
    (s,a)\mapsto p_t(\cdot\mid s,a)
\)
is continuous from \(K_t\) into
\(\mathcal P(\mathsf S_{t+1})\) endowed with the \(w\)-topology.
Equivalently, for every \(g\in C_b(\mathsf S_{t+1})\), the map
\(
    (s,a)\mapsto
    \int g(s')\,p_t(ds'\mid s,a)
\)
is continuous on \(K_t\).

\smallskip
\noindent
\textup{(W3)}
For every \(n=0,\ldots,m\), the reward
\(
    r_t^n:K_t\to\R_{-}
\)
is upper semicontinuous on \(K_t\).
\end{condition}
}

{
\renewcommand{\thecondition}{(S)}
\begin{condition}
\label{cond:S}
For every \(t\in\mathbb N_0\):

\smallskip
\noindent
\textup{(S1)}
The set \(\Psi_t(s)\) is nonempty and compact for every
\(s\in\mathsf S_t\).

\smallskip
\noindent
\textup{(S2)}
For every fixed \(s\in\mathsf S_t\), the map
\(
    a\mapsto p_t(\cdot\mid s,a)
\)
is continuous from \(\Psi_t(s)\) into
\(\mathcal P(\mathsf S_{t+1})\) endowed with the \(s\)-topology.
Equivalently, for every \(B\in\mathcal B(\mathsf S_{t+1})\), the map
\(
    a\mapsto p_t(B\mid s,a)
\)
is continuous on \(\Psi_t(s)\).

\smallskip
\noindent
\textup{(S3)}
For every \(n=0,\ldots,m\) and every fixed \(s\in\mathsf S_t\), the map
\(
    a\mapsto r_t^n(s,a)
\)
is upper semicontinuous on \(\Psi_t(s)\).
\end{condition}
}

{
\renewcommand{\thecondition}{(C)}
\begin{condition}
\label{cond:C}
\(
    z_N^n
    :=
    \sup_{M\geq N}
    \sup_{\pi\in\Pi}
    \overline R_{N+1,M}^{\,n}(\pi)
    \longrightarrow0
    \text{ as }N\to\infty,
    \forall n=0,\ldots,m.
\)
\end{condition}
}

{
\renewcommand{\thecondition}{(F)}
\begin{condition}
\label{cond:F}
There exists a feasible policy \(\bar\pi\in F\) such that
\(
    \overline R^{\,0}(\bar\pi)>-\infty
\).
\end{condition}
}

We just saw how the General Convergence condition~\eqref{eq:general-convergence}
already guarantees that the ETR criteria \(\overline R^{\,n}\)
are well defined for every \(n=0,\ldots,m\) and every
\(\pi\in\Pi\), with values in \(\R_{-}\) that are uniformly upper bounded. Condition~\ref{cond:F}, on top of the previous upper bound, implies that the constrained problem is feasible and proper in the sense that the optimal value in~\eqref{eq:crl} or \eqref{eq:lp} belongs to \(\mathbb R\).

The rest of the conditions will be sufficient in order for such an optimal value to be attainable. For a general unconstrained decision process, \citet{schal:75} was the first one to introduce the two sets of conventional weak and setwise conditions, which are now standard in the literature.
Conditions \ref{cond:W} and \ref{cond:S} are the Markovian versions of
Sch\"al's classical semicontinuity-compactness conditions.

In addition to either \ref{cond:W} or \ref{cond:S}, we impose Condition~\ref{cond:C}, also introduced by \citet{schal:75, schalConditionsOptimalityDynamic1975}. The latter is not strictly necessary for the upper semicontinuity of the ETRs or the existence of optimal policies in every individual model but it is the classical uniform upper-tail condition under which upper semicontinuity of the finite-horizon expected-reward functionals passes to the infinite-horizon ETR. Without such uniform tail control, the existence of optimal policies may fail even for absorbing countable-state finite-action MDPs, as shown by \citet[Example~6.8]{feinbergTotalRewardCriteria2002} already in the stationary setting. The relation of Conditions \eqref{eq:general-convergence} and \ref{cond:C} to the classical negative, discounted, finite-horizon, positive, absorbing and uniformly absorbing settings, as well as their role in the possibility of finding suitable stationary reductions of the present nonstationary model, is discussed extensively in Appendix~\ref{app:transformation}.

\section{A Characterization of Extreme Optimal Flows and the Chattering Representation} 
\label{sec:flow-compactness}

As reviewed in the \hyperref[intro]{Introduction}, the existence of optimal deterministic Markov policies in the unconstrained case, i.e. \(m=0\), is well known through the Dynamic Programming approach; with our model assumptions, see Theorem \(15.2\) and Theorem \(16.2\) by \citet{schalConditionsOptimalityDynamic1975}. This classical sufficiency result also admits a convex
analytic interpretation in terms of the extreme points
of the attainable-flow set \(\Lambda\).
In the constrained case, however, the introduction of
performance constraints may create new extreme points
that are not extreme in \(\Lambda\), thereby potentially
making randomization necessary for optimality. We will exploit the convex geometry of \(\Lambda_F\) in order to find the optimal representations whose randomization is just sufficient. That is, in this section we prove that, given the assumptions introduced above, we can always find an optimal state-action marginal flow that is an extreme point of \(\Lambda_F\), a condition which will be characterized, and which yields an optimal chattering representation of the corresponding optimal policy inducing such a flow.

\subsection{Existence of an Extreme Optimal Flow}

Under Condition~\ref{cond:W},
\citet[Theorem~5.6]{schal:75} proved the compactness of the set of strategic
measures \(\mathcal D\) in the ordinary \(w\)-topology, together with the
\(w\)-upper semicontinuity of the corresponding expected stage-reward
functionals \(\widehat R^n_t\equiv\widehat R_{t,t}^n, \forall t\in\N_0, \forall n=0,\ldots,m\). Under Condition~\ref{cond:S},
\citet[Theorem~6.6]{schal:75} obtained the analogous conclusions in the
\(ws^\infty\)-topology.

For our purposes, these two topologies need not be carried separately
through the remainder of our analysis.
\citet[Theorems~2.1--2.2 and Propositions~3.1--3.2]{balder:89}
introduced a set of conditions, weaker than both \ref{cond:W} and
\ref{cond:S}, under which the ordinary \(w\)-topology is already a
resolution topology on the set of strategic measures. Consequently, under either Condition~\ref{cond:W}
or Condition~\ref{cond:S}, the set of strategic measures is weakly
compact and the expected stage-reward functionals are weakly upper
semicontinuous. Moreover, under Condition~\ref{cond:S},
\citet{nowak1988weak} showed that the relative \(w\)- and
\(ws^\infty\)-topologies coincide on the set of strategic measures.
Henceforth, we will work exclusively with the ordinary weak
topology. Furthermore, since \(\Omega\) is standard Borel, the evaluation \(\sigma\)-algebra \(\mathscr M(\Omega)\) coincides with the Borel \(\sigma\)-algebra generated by the weak topology \cite[Theorems~8.2.1 and~8.9.4, Proposition~8.9.8]{bogachev:07}.

By the preceding compactness results, under either Condition~\ref{cond:W} or Condition~\ref{cond:S}, \(\mathcal D\) is weakly compact and every finite-horizon functional
\(\widehat R_{0,T}^n\) is weakly upper semicontinuous and bounded from above. Moreover, for every \(M>T\) and \(P\in\mathcal D\),
\[
    \widehat R_{0,M}^n(P)
    =
    \widehat R_{0,T}^n(P)
    +
    \widehat R_{T+1,M}^n(P)
    \leq
    \widehat R_{0,T}^n(P)+z_T^n,
\]
where \(z_T^n\to0\) by Condition~\ref{cond:C}. Hence Proposition \(10.1.1\) of 
\citet{schalConditionsOptimalityDynamic1975} implies that the pointwise limit of \(
    \widehat R_{0,T}^n
\) is weakly upper semicontinuous on \(\mathcal D\). In other words, 
\(
    \widehat R^n:\mathcal D\to\R_-
\)
is weakly upper semicontinuous for every \(n=0,\ldots,m\).

Before studying the topological properties of the attainable flows, we specify the ambient locally convex vector space in which they live. For each \(t\in\N_0\), let
\(\mathcal M(\mathsf S_t\times\mathsf A_t)\) denote the real vector
space of finite signed Borel measures on
\(\mathsf S_t\times\mathsf A_t\), endowed with the topology
\(
    \sigma\!\left(
        \mathcal M(\mathsf S_t\times\mathsf A_t),
        C_b(\mathsf S_t\times\mathsf A_t)
    \right).
\)
This is a Hausdorff locally convex topology generated by the
seminorms
\(
    \mu\longmapsto
    \left|\int f\,d\mu\right|,\,
    f\in C_b(\mathsf S_t\times\mathsf A_t)
\); see \citet[Section~5.14 and Theorem~5.73]{aliprantis:border:06}.
Its relative topology on
\(\mathcal P(\mathsf S_t\times\mathsf A_t)\) is the ordinary weak
topology. Hence
\[
    E
    :=
    \prod_{t\in\N_0}
    \mathcal M(\mathsf S_t\times\mathsf A_t),
\]
endowed with the product topology, is a Hausdorff locally convex space and the relative topology induced by \(E\) on
\(
    \prod_{t\in\N_0}
    \mathcal P(\mathsf S_t\times\mathsf A_t)
\)
is precisely the corresponding product weak topology.

Recall the projection map
\(
    \Phi:
    \mathcal D
    \longrightarrow
    \prod_{t\in\N_0}
    \mathcal P(\mathsf S_t\times\mathsf A_t)
    \subset E.
\)
The following lemma transfers the relevant topological properties from
\(\mathcal D\) to the attainable-flow set
\(\Lambda=\Phi(\mathcal D)\).

\begin{lemma}
\label{lem:flow-projection}
The projection map \(\Phi\) is continuous and 
\(
    R^n
\) is
upper semicontinuous in the
product weak topology, for every \(n=0,\ldots,m\).
\end{lemma}

Since \(\Phi\) is continuous and affine, \(\mathcal D\) being weakly compact and convex, \(
    \Lambda=\Phi(\mathcal D)
\)
is a compact convex subset of the Hausdorff locally convex space \(E\).
We can now establish the existence of an extreme optimal flow.

\begin{proposition}
\label{prop:optimal-extreme-flow}
There exists an extreme optimal flow
\(
    \Gamma^\star\in\operatorname{ext}(\Lambda_F).
\)
\end{proposition}

\subsection{Decomposition of Extreme Feasible Flows}

Let \(\Gamma^\star\in\operatorname{ext}(\Lambda_F)\), whose existence is justified by Proposition \ref{prop:optimal-extreme-flow}, and define the set of active constraints
\(
    I^\star
    :=
    \{n\in\{1,\ldots,m\}:R^n(\Gamma^\star)=d_n\}.
\)
We will denote the number of active constraints of \(\Gamma^\star\) as \(A(\Gamma^\star):=a^\star=|I^\star|\). Our central idea is to apply Dubins' Theorem \citep[Theorem 1]{dubins:62} in order to get a useful representation of \(\Gamma^\star\) in terms of extreme points of \(\Lambda\). The main difficulty in this approach is that the constraint
functionals \(R^n, n=1,\ldots,m,\) are well defined only on the set of attainable flows
$\Lambda$ and are, in general, extended real-valued. Consequently,
their equality sets cannot be directly represented as affine hyperplanes of the ambient vector space \(E\). However, these functionals
are necessarily finite-valued on the minimal face of $\Lambda$
containing $\Gamma^\star$, which allows us to construct affine extensions of their restrictions to the ambient space. Exploiting this observation, together
with the slack of the inactive constraints, we show that
$\Gamma^\star$ remains an extreme point of the intersection of
$\Lambda$ with at most $a^\star$ affine hyperplanes. This yields
the following decomposition result, valid for any extreme feasible flow.

\begin{proposition}[Decomposition of an Extreme Feasible Flow]
\label{prop:dubins-flow}
Let \(\Gamma^\star\in\operatorname{ext}(\Lambda_F)\). Then \(\Gamma^\star\) is a convex combination of at most
\(a^\star+1\) extreme points of \(\Lambda\). In particular, it is a
convex combination of at most \(m+1\) extreme points of \(\Lambda\).
\end{proposition}

To exploit the previous decomposition result, we now seek to
characterize the extreme points of $\Lambda$ in terms of the
policies that induce them. As a preliminary step, we establish an intrinsic characterization of the attainable flow space
$\Lambda$ through the so-called \emph{characteristic or flow balance equations}.

The following result also establishes, for the sake of
completeness, that the class of randomized Markov policies is sufficient in order to generate all attainable flows in our nonstationary
setting; see the work of \citet[Theorem~4.1]{Strauch1966} for the classical
result in the stationary setting. Also of great importance for our
subsequent analysis, its proof provides a constructive way of
recovering a Markov policy from any attainable flow by
disintegrating each of its state-action marginals with respect to the corresponding state marginal.

\begin{proposition}[Characterization of \(\Lambda\)]
\label{prop:flow-characterization}
Let \(\Gamma=(\gamma_t)_{t\geq0}\in\prod_{t\geq0}\mathcal P(\mathsf S_t\times\mathsf A_t)\) be a sequence such that
\(\gamma_t\in\mathcal P(K_t)\) and let
\(\mu_t\in\mathcal P(\mathsf S_t)\) denote the \(\mathsf S_t\)-marginal of
\(\gamma_t\), for every \(t\in\mathbb N_0\).
Then \(\Gamma\) is induced by an admissible policy if and only if
\[
    \mu_0=p_{\mathrm{init}},
    \qquad
    \mu_{t+1}(C)
    =
    \int_{K_t}
        p_t(C\mid s,a)\,\gamma_t(ds,da),
    \quad
    C\in\mathcal B(\mathsf S_{t+1}),\ t\in\N_0.
\]
Moreover, whenever these equations hold, \(\Gamma\) is induced by a
randomized Markov policy \(\varphi\) such that \(\gamma_t(ds,da)
    =
    \mu_t(ds)\varphi_t(da\mid s), \, \forall t\in\N_0\).
\end{proposition}

Proposition \ref{prop:flow-characterization} shows that \(\Lambda_{RM}=\Lambda\), i.e. every attainable flow is induced by a randomized Markov policy. We are now in a position to establish the correspondence between the extreme points of $\Lambda$ and deterministic Markov policies.

The underlying idea is that randomization at the policy level
gives rise to convex decomposability at the flow level.
More precisely, any nontrivial randomization on a set of positive state marginal measure can be perturbed in two opposite directions, yielding two distinct attainable flows whose midpoint is the original flow, which forbids randomized Markov policies with such nontrivial randomization from inducing extreme flows in \(\Lambda\). We will further exploit this perturbation argument in Subsection \ref{subsec:perturbations}. Conversely, the extremality of
Dirac measures, together with the recursive structure of the
flow balance equations, ensures that any flow induced by a
deterministic Markov policy is extreme in $\Lambda$.

\begin{proposition}[Characterization of Extreme Flows]
\label{prop:extreme-flow-deterministic}
\(\operatorname{ext}(\Lambda)=\Lambda_M\).
\end{proposition}

\subsection{Finite-Support Markov Representations of Extreme Feasible Flows}

From now on, let \(\Gamma^\star\in\operatorname{ext}(\Lambda_F)\) be a fixed extreme optimal flow given by Proposition \ref{prop:optimal-extreme-flow} and let \(\pi^\star\) be a randomized Markov policy inducing it, whose existence follows from
Proposition~\ref{prop:flow-characterization}. Though we intentionally chose \(\Gamma^\star\) and \(\pi^\star\) to be optimal, all the structural results developed throughout the rest of the paper do not rely on optimality and apply to any extreme feasible flow,
with an appropriate choice of its inducing Markov policy
whenever needed.

Combining Propositions~\ref{prop:dubins-flow}
and~\ref{prop:extreme-flow-deterministic}, we can express
$\Gamma^\star$ as a convex combination of at most
$a^\star+1$ flows induced by deterministic Markov policies.
We now seek to translate this representation from the flow
space to the policy space. The key observation is that each
component's state marginal is absolutely continuous with
respect to the corresponding state marginal of $\Gamma^\star$.
The resulting Radon--Nikodym derivatives allow us to obtain
the following representation.

\begin{theorem}[Finite-Support Disintegration of Flow Mixtures]
\label{cor:finite_statewise_randomization}
There exist deterministic Markov policies $\delta_{f^0},\ldots,\delta_{f^q}$, with $q\leq a^\star\leq m$,
and coefficients $\alpha_j>0$, $\sum_{j=0}^q\alpha_j=1$,
such that, for every $t\in\N_0$,
\[
    \pi_t^\star(da\mid s)
    =
    \sum_{j=0}^q
    \beta_{j,t}(s)\delta_{f_t^j(s)}(da)
    \qquad
    \mu_t^\star\text{-a.e.},
\]
where
\[
    \beta_{j,t}(s)
    :=
    \alpha_j\frac{d\mu_t^{f^j}}{d\mu_t^\star}(s),
    \quad \beta_{j,t}\geq0, 
    \quad \sum_{j=0}^q\beta_{j,t}=1 \qquad \mu_t^\star\text{-a.e.}
\]
Hence,
for every $t\in\N_0$,
\(
    \left|\operatorname{supp}\pi_t^\star(\cdot\mid s)\right|
    \leq q+1\leq a^\star+1\leq m+1
    \,\, \mu_t^\star\text{-a.e.}
\)
\end{theorem}

By appropriately modifying the mixing weights \(
    \beta_{j,t}
\) given by Theorem~\ref{cor:finite_statewise_randomization} on
$\mu_t^\star$-null sets, the preceding representation can trivially be
extended to every state without altering the induced flow.
This yields the following immediate consequence.

\begin{corollary}
\label{cor:chatteringg}
There exists an optimal chattering policy of order at most \(a^\star\leq m\).
\end{corollary}

The weights \(\alpha_j\) supplied by the flow decomposition given by Proposition \ref{prop:dubins-flow} are constant at the
level of the flow, whereas after disintegration they become
the state- and time-dependent weights
\(
    \beta_{j,t}(s)
\) in Theorem~\ref{cor:finite_statewise_randomization}.
Thus, a convex combination of flows does not, in
general, disintegrate into a finite behavioral mixture of the corresponding deterministic policies with the same weights. In the following, we show that the
policy-level representation can be further refined.

\section{Perturbation Geometry: Finite Randomization and Two Simple Optimal Representations}
\label{sec:finite_randomization_product_simplices}

The most important objective of this section is to characterize the randomization structure of the Markov policy \(\pi^\star\) inducing the extreme feasible flow \(\Gamma^\star\). The argument is geometric and rests on a perturbation mechanism: local redistributions of probability mass at the policy level generate two-sided perturbation directions through \(\Gamma^\star\) in the unconstrained flow space. Relating both, we establish that the dimension of the space of such directions coincides with what we define as the total essential randomization degree of \(\pi^\star\) and, by extremality, is bounded by the number \(a^\star\) of active constraints. This establishes an exact correspondence between the local geometry of the attainable-flow set and the randomization structure of the inducing policy, while the effects of these perturbations on the active constraints yield a characterization of extreme feasible flows.

Once this finite-dimensional randomization structure has been established and its geometry analyzed, we will exploit the latter in order to obtain the main contribution of our paper: two simple optimal representations in terms of deterministic Markov policies, at the policy and the flow or strategic-measure levels, respectively, expanding upon and advancing previous definitions and structural results in the literature.

\subsection{Local Perturbations and Two-Sided Perturbation Directions}
\label{subsec:perturbations}

Let us formally define the perturbation notions used throughout the section.

A nonzero vector \(V\in E\) is called a \emph{two-sided perturbation direction through \(\Gamma^\star\)} if there exists \(\varepsilon>0\) such that
\(
    \Gamma^\star+\varepsilon V\in\Lambda
\)
and
\(
    \Gamma^\star-\varepsilon V\in\Lambda
\).
Thus, a two-sided perturbation direction is a direction along
which sufficiently small perturbations of either sign remain
within the attainable flow set. Since all subsequent
perturbations are taken through $\Gamma^\star$, we will often simply refer to these as \emph{two-sided directions}.

We are interested in analyzing how such directions arise from a local perturbation of the optimal policy $\pi^\star$.
Fix \(t\in\N_0\). A signed kernel \(q_t(\cdot\mid s)\) on \(\mathsf A_t\) given \(\mathsf S_t\) is called a \emph{local kernel perturbation of \(\pi_t^\star\)} if \(q_t(\mathsf A_t\mid s)=0\) for every \(s\in\mathsf S_t\) and there exists \(\varepsilon_0>0\) such that, for every \(|\varepsilon|\leq\varepsilon_0\),
\(
    \pi_t^\star(\cdot\mid s)+\varepsilon q_t(\cdot\mid s)
\)
is a probability measure concentrated on \(\Psi_t(s)\), for every \(s\in\mathsf S_t\). Its associated \emph{local state--action perturbation} is
\(
    \zeta_t(ds,da):=\mu_t^\star(ds)q_t(da\mid s)
\).
We call the perturbation \emph{nontrivial} when \(\zeta_t\neq0\) or, equivalently, when \(q_t(\cdot\mid s)\neq0\) on a set of positive
\(\mu_t^\star\)-measure.

The zero-mass condition \(q_t(\mathsf A_t\mid s)=0\) means that the perturbation redistributes action probability without changing its total mass. Requiring both signs to remain admissible means that the kernel can be moved locally both forward and backward in that direction. The elementary building block we will use to build these perturbations is a \emph{contrast} between two admissible actions,
\(
    \delta_a-\delta_b
\).
Adding \(\varepsilon(\delta_a-\delta_b)\) transfers an amount \(\varepsilon\) of probability from \(b\) to \(a\), while the opposite sign transfers the same amount back. If both actions initially receive positive probability, both signs remain admissible for sufficiently small \(\varepsilon\). Later we will localize these contrasts either at a state atom or on a measurable set of states. Finally, a \emph{reference action} will simply be one action chosen as the common second endpoint of several such contrasts. It is not intrinsically distinguished, but provides a convenient basis for the tangent space of a finite probability simplex, that is, the linear space of zero-mass vectors parallel to the affine hull of such a simplex.

Given a local kernel perturbation \(q_t\), for each sufficiently small \(\varepsilon\geq0\) and each sign let \(\pi^{\pm,\varepsilon}\) be the Markov policy obtained by replacing only the time-\(t\) component by \(\pi_t^\star\pm\varepsilon q_t\) and leaving all other
components of $\pi^\star$ unchanged. Let \(\Gamma^{\pm,\varepsilon}\) be the corresponding flows induced by these perturbed policies. Since only one temporal component of the policy is perturbed, the perturbation propagates linearly through the subsequent
flow balance equations. The following lemma establishes that
this propagation generates a two-sided perturbation direction through \(\Gamma^\star\) that is independent of the perturbation magnitude.

\begin{lemma}[Propagation of Local Perturbations]
\label{lem:affine_perturbation}
Fix \(t\in\N_0\) and let \(q_t\) be a nontrivial local kernel perturbation of \(\pi_t^\star\). Then there exists a nonzero vector \(V_{t,q_t}=((V_{t,q_t})_u)_{u\in\N_0}\in E\), such that, for every sufficiently small \(\varepsilon\geq0\),
\[
    \Gamma^{\pm,\varepsilon}
    =
    \Gamma^\star\pm\varepsilon V_{t,q_t}.
\]
That is, \(V_{t,q_t}\) is a two-sided direction independent of \(\varepsilon\). Moreover, \((V_{t,q_t})_u=0\) for \(u<t\) and \((V_{t,q_t})_t=\zeta_t\).

\end{lemma}

The temporal structure of the flows therefore allows us to reduce the
linear independence of two-sided directions originating from local kernel perturbations to that
of their corresponding local state-action perturbations at each time, since perturbations introduced at later times cannot affect
earlier flow components. The following short lemma formalizes this
observation, which will later be crucial in establishing the
finite-randomization bound.

\begin{lemma}[Earliest-Time Linear Independence]
\label{lem:earliest_time}
Let \(N\in\N\). For each \(i=1,\ldots,N\), let \(V_i\) be a nonzero two-sided direction generated by
a local perturbation at time \(t_i\) and denote its first nonzero component by
\((V_i)_{t_i}=\zeta_i.\)
Assume that, for every \(t\in\N_0\), the family
\((\zeta_i)_{i:t_i=t}\)
is linearly independent in \(\mathcal M(\mathsf S_t\times\mathsf A_t)\). Then
\(V_1,\ldots,V_N\)
are linearly independent in \(E\).
\end{lemma}

To study the geometry induced by two-sided directions,
let us collect them, together with the zero vector, in
the set
\(
    \mathcal T^\star
    :=
    \left\{
        V\in E:
        \text{there exists }\varepsilon>0
        \text{ such that }
        \Gamma^\star\pm\varepsilon V\in\Lambda
    \right\}.
\)
The following lemma follows from the convexity of \(\Lambda\).
\begin{lemma}
\label{lem:span-two-sided-directions}
$\mathcal T^\star$ is a linear subspace of $E$.
\end{lemma}

Let \(\mathcal C^\star\) denote the minimal face of \(\Lambda\)
containing \(\Gamma^\star\) and let
\(
    \mathcal V^\star
    :=
    \operatorname{span}(\mathcal C^\star-\Gamma^\star).
\)
We now show that extremality in the constrained flow space
imposes a bound on the dimension of \(\mathcal T^\star\).
As in the proof of Proposition~\ref{prop:dubins-flow}, the constraint functionals are finite-valued and
affine on \(\mathcal C^\star\). If there were more linearly independent
two-sided directions than active constraints, a nonzero
linear combination of these directions would leave every
active constraint unchanged. By sufficiently reducing the
magnitude of the perturbation, the inactive constraints would also
remain satisfied, hence contradicting the extremality of
$\Gamma^\star$ in $\Lambda_F$.

\begin{theorem}[A Dimension Bound on \(\mathcal T^\star\)]
\label{thm:dimension_bound}
Let \(V_1,\ldots,V_N\) be linearly independent two-sided directions through \(\Gamma^\star\). Then
\(
    N\leq a^\star\leq m
\).
\end{theorem}

The geometric significance of the preceding result will immediately become apparent by identifying the two-sided direction space $\mathcal T^\star$ with the direction
space \(\mathcal V^\star\) of the minimal face \(\mathcal C^\star\) containing \(\Gamma^\star\). Consequently, the finite-dimensional bound established above extends to the minimal face itself.
\begin{corollary}[Geometry of the Minimal Face]
\label{cor:two-sided-direction-space}
\(
    \operatorname{aff}(\mathcal C^\star)
    =
    \Gamma^\star+\mathcal T^\star.
\) That is, 
\(
    \mathcal T^\star=\mathcal V^\star
\)
and 
\(
    \dim\mathcal C^\star
    =
    \dim\mathcal T^\star
    \leq a^\star
    \leq m.
\)
\end{corollary}

Notice that the propagation and linear independence
properties of local perturbations, as well as the
identification of the two-sided direction space with the
direction space of the minimal face, do not rely on
the extremality of \(\Gamma^\star\). These arguments
apply equally to any attainable flow and a Markov policy
inducing it. Extremality in the constrained flow set is nonetheless used to establish the finite-dimensional bound.

\subsection{The Atomic Nature of Randomization and its Finite-Dimensional Structure}

Let \(\mu\) be a probability measure on a standard Borel space \(X\) and define the set of point atoms as
\(
    \operatorname{At}(\mu):=\{x\in X:\mu(\{x\})>0\}.
\)
Let us recall the following useful property of probability measures on standard Borel spaces.

\begin{lemma}[Atoms of Standard Borel Probability Measures]
\label{lem:point-atoms}
\(\operatorname{At}(\mu)\) is at most countable. Moreover, every
\(\mu\)-atom is concentrated, up to a \(\mu\)-null set, at a single point
of \(\operatorname{At}(\mu)\). Consequently,
\(\mu|_{X\setminus\operatorname{At}(\mu)}\) is nonatomic.
\end{lemma}

Given Lemma~\ref{lem:point-atoms}, we refer to
\(\mu|_{X\setminus\operatorname{At}(\mu)}\) as the
\emph{nonatomic part} of \(\mu\). Notice that the countability
of \(\operatorname{At}(\mu)\) only relies on the finiteness
of \(\mu\), whereas the standard Borel assumption allows
us to identify every atom with a point
mass modulo a null set.

Going back to our setting, the finite-dimensionality of the two-sided direction space
\(\mathcal T^\star\) imposes a fundamental restriction on
where randomization can occur. Indeed, for a fixed time \(t\in\N_0\), genuine randomization
on a nonatomic set of positive \(\mu_t^\star\)-measure would allow us to exploit
the finite-support representation given by
Theorem~\ref{cor:finite_statewise_randomization} in order to
construct arbitrarily many linearly independent local state-action perturbations
by localizing contrasts on pairwise disjoint measurable
subsets of positive \(\mu_t^\star\)-measure. By propagating these local perturbations into
\(\mathcal T^\star\), the dimension bound
established in Theorem~\ref{thm:dimension_bound} would be violated, contradicting the extremality of \(\Gamma^\star\) in \(\Lambda_F\).
This argument leads to the following structural result, revealing the atomic nature of the randomization that suffices for optimality.

\begin{theorem}[Atomicity of Randomization]
\label{thm:randomization_atomic}
For every \(t\in\N_0\), \(\pi_t^\star(\cdot\mid s)\) is
a Dirac measure for \(\mu_t^\star\)-almost every
\(s\notin\operatorname{At}(\mu_t^\star)\). Equivalently, if
\(
    D_t:=\{s\in\mathsf S_t:|\operatorname{supp}\pi_t^\star(\cdot\mid s)|\geq2\}
\),
then \(D_t\) is contained, up to a \(\mu_t^\star\)-null set, in \(\operatorname{At}(\mu_t^\star)\).
\end{theorem}

Motivated by the preceding theorem, we seek to extend
the classical notion and results about \(k\)-randomization, e.g. from
\citet[Section~2, Theorem~2.1]{FeinbergConstrainedDiscountedDynamic1996},
to the general nonstationary Borel setting with the ETR criteria.
Let \(\pi\) be a Markov policy with induced state marginals
\((\mu_t^\pi)_{t\in\N_0}\). For every \(t\in\N_0\) and
\(s\in\mathsf S_t\), define
\[
    r_t^\pi(s):=
    \begin{cases}
        |\operatorname{supp}\pi_t(\cdot\mid s)|,
        & \text{if }|\operatorname{supp}\pi_t(\cdot\mid s)|\in\N,\\
        +\infty,
        & \text{otherwise}.
    \end{cases}
\]
We define the \emph{essential randomization degree} of
\(\pi\) as
\[
    d_{\rm rnd}(\pi)
    :=
    \sum_{t\in\N_0}
    \sum_{s\in\operatorname{At}(\mu_t^\pi)}
    \bigl(r_t^\pi(s)-1\bigr)
    \in\N_0\cup\{+\infty\}.
\]
This quantity is well defined as a countable nonnegative
extended sum by Lemma~\ref{lem:point-atoms}.
Given \(k\in\N_0\), we call \(\pi\)
\emph{essentially \(k\)-randomized} whenever
\(d_{\rm rnd}(\pi)\leq k\).

The essential randomization degree counts the total number
of extra actions beyond determinism taken at state--time
pairs with positive probability mass. In particular, it
disregards randomization outside the point atoms of the
induced state marginals. The rationale behind this
distinction is provided by
Theorem~\ref{thm:randomization_atomic}, which establishes
that randomization with respect to the nonatomic parts of
the induced state marginals is unnecessary for optimality.
Thus, the essential randomization degree is not intended
to quantify all the randomization performed by an arbitrary
Markov policy, but rather to capture the type of randomization
that may be needed to attain optimality. Moreover, this
quantity is invariant under modifications of the policy
kernels on their corresponding state marginal null sets
and, by uniqueness of disintegration, depends only on the
induced flow. Therefore, we may equivalently define the essential
randomization degree of an attainable flow \(\Gamma\)
as that of any Markov policy inducing it and extend
the definition to any admissible policy \(\pi\) through
its induced flow \(\Gamma^\pi\).

For the optimal Markov policy \(\pi^\star\),
Theorem~\ref{thm:randomization_atomic} establishes
determinism almost everywhere with respect to the nonatomic
part of each induced state marginal. On the other hand,
for every state--time pair \((t,s)\) with
\(s\in\operatorname{At}(\mu_t^\star)\),
Theorem~\ref{cor:finite_statewise_randomization} guarantees
finite support, since no \(\mu_t^\star\)-null exceptional
set can contain a point atom. Thus, writing
\(r_t(s):=r_t^{\pi^\star}(s)\) for notational convenience,
we have that
\(
    r_t(s)
    =
    |\operatorname{supp}\pi_t^\star(\cdot\mid s)|
    \leq a^\star+1\leq m+1.
\)
We can therefore consider the set of randomized
state--time atoms
\[
    \mathcal Z^\star
    :=
    \left\{
        (t,s):
        t\in\N_0,\
        s\in\operatorname{At}(\mu_t^\star),\
        r_t(s)\geq2
    \right\}.
\]

At each randomized state--time atom, the corresponding
action distribution lies in the relative interior of a
probability simplex whose vertices are the Dirac measures
associated with its supported actions. By choosing a reference
action and constructing contrasts with the remaining supported
actions, we can translate the dimension of this simplex into
an equal number of linearly independent two-sided directions.

\begin{lemma}[Dimension Contributed by a Randomized State--Time Atom]
\label{lem:atom_dimension}
For every randomized state--time atom
\((t,s)\in\mathcal Z^\star\), there exist \(r_t(s)-1\)
local kernel perturbations vanishing outside \(\{s\}\)
whose associated local state--action perturbations, and
hence their induced two-sided directions, are linearly
independent.
\end{lemma}

We can now accumulate the local simplex dimensions across
randomized state--time atoms, yielding a lower bound on
the dimension of \(\mathcal T^\star\). Conversely, the
flow balance equations ensure that every two-sided direction
is uniquely determined by its local conditional variations
at these atoms. Thus, the local simplex dimensions exhaust
the dimension of the two-sided direction space, yielding
the following finite-randomization result.

\begin{theorem}[Finite Essential Randomization]
\label{thm:global_randomization}
The Markov policy \(\pi^\star\) inducing the extreme optimal
flow \(\Gamma^\star\) is essentially \(D\)-randomized, where
\[
    D
    :=
    d_{\rm rnd}(\pi^\star)
    =
    \sum_{(t,s)\in\mathcal Z^\star}
    \bigl(r_t(s)-1\bigr),
    \qquad
    |\mathcal Z^\star|\leq D
    =\dim\mathcal T^\star =
    \dim\mathcal C^\star\leq a^\star\leq m,
\]
such that the \(D\) two-sided directions generated by
the elementary local kernel perturbations of
Lemma~\ref{lem:atom_dimension} constitute a basis of
\(\mathcal T^\star\).

Moreover, there exists an equivalent Markov policy
\(\overline\pi^\star\), in the sense that it induces the same
flow \(\Gamma^\star\), such that \(\overline\pi_t^\star(\cdot\mid s)\) is a Dirac measure
at every state--time pair \((t,s)\notin\mathcal Z^\star\)
and
\(\overline\pi_t^\star(\cdot\mid s)=\pi_t^\star(\cdot\mid s)\)
at every point atom \(s\in\operatorname{At}(\mu_t^\star)\),
for every \(t\in\N_0\).
\end{theorem}

The preceding theorem establishes, in a more general way, that the essential randomization degree of an extreme feasible flow equals
the dimension of its minimal face in the attainable-flow
set. However, the converse does not follow merely from
the bound on the essential randomization degree: the
active constraints must also eliminate all available
two-sided perturbation directions.
To characterize this additional requirement, consider an
arbitrary feasible flow \(\Gamma\in\Lambda_F\) and a Markov
policy \(\pi\) inducing it. 

Analogously to the notation
introduced for \(\Gamma^\star\), let
\(\mathcal C_\Gamma\) be the minimal face of \(\Lambda\)
containing \(\Gamma\), let
\(
    \mathcal T_\Gamma
\) be the space of two-sided perturbation directions through \(\Gamma\)
and define the set of active constraints
\(
    I_\Gamma
    :=
    \{n\in\{1,\ldots,m\}:R^n(\Gamma)=d_n\}
    \text{ such that }
    a_\Gamma:=|I_\Gamma|.
\)
Suppose that \(\pi\) is deterministic almost everywhere
with respect to the nonatomic parts of its induced state
marginals and that
\(
    D_\Gamma:=d_{\rm rnd}(\Gamma)=d_{\rm rnd}(\pi)<+\infty.
\)
Let \(V_1,\ldots,V_{D_\Gamma}\) be the two-sided directions
generated by the elementary local kernel contrasts at
its randomized state--time atoms, constructed as in
Lemma~\ref{lem:atom_dimension}. Notice that, once finite atomic randomization has been
established, the arguments identifying the essential
randomization degree with the dimension of the two-sided
direction space in the proof of
Theorem~\ref{thm:global_randomization} do not rely on
extremality. Thus, under the preceding assumptions,
\(
    \dim\mathcal C_\Gamma
    =
    \dim\mathcal T_\Gamma
    =
    D_\Gamma,
\)
and the elementary propagated directions
\(V_1,\ldots,V_{D_\Gamma}\) constitute a basis of
\(\mathcal T_\Gamma\).

Once again, recall from the proof of Proposition~\ref{prop:dubins-flow}
that the constraint functionals are finite-valued and
affine on the minimal face containing any feasible flow.
Thus, for each \(n=1,\ldots,m\), there exists a real-valued
linear functional
\(
    \ell_{n,\Gamma}:
    \operatorname{span}(\mathcal C_\Gamma-\Gamma)
    \to\mathbb R
\)
satisfying
\(
    R^n(\widetilde\Gamma)-R^n(\Gamma)
    =
    \ell_{n,\Gamma}(\widetilde\Gamma-\Gamma),
    \,\forall
    \widetilde\Gamma\in\mathcal C_\Gamma.
\)

We define the \emph{active-constraint perturbation matrix}
associated with \(\Gamma\) as
\[
    M_\Gamma
    :=
    \bigl(\ell_{n,\Gamma}(V_j)\bigr)_{
        n\in I_\Gamma,\ j=1,\ldots,D_\Gamma}
    \in\mathbb R^{a_\Gamma\times D_\Gamma}.
\]
Each column of \(M_\Gamma\) records the effects on the
active constraints of an elementary local redistribution
of action probability, including its propagation through
the subsequent dynamics.

The matrix \(M_\Gamma\) admits a natural differential
interpretation. Consider the active-constraint performance
map
\(
    \mathcal R_\Gamma:
    \mathcal C_\Gamma\to\mathbb R^{a_\Gamma},
    \,
    \mathcal R_\Gamma(\widetilde\Gamma)
    :=
    \bigl(R^n(\widetilde\Gamma)\bigr)_{n\in I_\Gamma}.
\)
Since \(\Gamma\) lies in the relative interior of its
finite-dimensional minimal face \(\mathcal C_\Gamma\)
and
\(
    \operatorname{aff}(\mathcal C_\Gamma)
    =
    \Gamma+\mathcal T_\Gamma,
\)
the G\^ateaux differential of \(\mathcal R_\Gamma\)
at \(\Gamma\) in any direction \(V\in\mathcal T_\Gamma\)
is well-defined. By the affineness of the constraint
functionals on \(\mathcal C_\Gamma\), it is given by
\[
    \mathrm d\mathcal R_\Gamma(\Gamma)[V]
    :=
    \lim_{\varepsilon\to0}
    \frac{
        \mathcal R_\Gamma(\Gamma+\varepsilon V)
        -
        \mathcal R_\Gamma(\Gamma)
    }{\varepsilon}
    =
    \bigl(\ell_{n,\Gamma}(V)\bigr)_{n\in I_\Gamma}.
\]
Since this differential is linear and continuous in \(V\),
it defines the G\^ateaux derivative
\(
    \mathrm d\mathcal R_\Gamma(\Gamma):
    \mathcal T_\Gamma\to\mathbb R^{a_\Gamma}
\)
and the corresponding first-order description is exact, that is, we have that
\(
    \mathcal R_\Gamma(\Gamma+\varepsilon V)
    =
    \mathcal R_\Gamma(\Gamma)
    +
    \varepsilon\,
    \mathrm d\mathcal R_\Gamma(\Gamma)[V]
\)
whenever \(\Gamma+\varepsilon V\in\mathcal C_\Gamma\).
The active-constraint perturbation matrix \(M_\Gamma\)
is thus the matrix representation of this G\^ateaux
derivative with respect to the basis
\(V_1,\ldots,V_{D_\Gamma}\) of \(\mathcal T_\Gamma\)
and the canonical basis of \(\mathbb R^{a_\Gamma}\).

The kernel of this derivative captures precisely those
two-sided perturbation directions that leave all active
constraint criteria unchanged. Since the inactive
constraints retain positive slack, the absence of such
nonzero directions emerges as the natural condition
for extremality. Together with the finite atomic
randomization structure established above, this yields
the following characterization of extreme feasible flows.

\begin{corollary}[Characterization of Extreme Feasible Flows]
\label{cor:extreme-feasible-rank}
Let \(\Gamma\in\Lambda_F\) and let \(\pi\) be a Markov
policy inducing it. Then
\(\Gamma\in\operatorname{ext}(\Lambda_F)\) if and only if
the following conditions hold:
\begin{enumerate}
    \item For every \(t\in\N_0\),
    \(\pi_t(\cdot\mid s)\) is a Dirac measure for
    \(\mu_t^\pi\)-almost every
    \(s\notin\operatorname{At}(\mu_t^\pi)\).

    \item The essential randomization degree
    \(D_\Gamma:=d_{\rm rnd}(\Gamma)\) is finite.

    \item The G\^ateaux derivative of the active-constraint
    performance map is injective, i.e.,
    \(
        \ker\mathrm d\mathcal R_\Gamma(\Gamma)=\{0\},
    \)
    or, equivalently, the active-constraint perturbation
    matrix has full column rank:
    \(
        \operatorname{rank}(M_\Gamma)=D_\Gamma.
    \)
\end{enumerate}

Moreover, whenever the first two conditions hold, we also have that
\(
    \dim\mathcal C_\Gamma=D_\Gamma
\)
and
\(
    \dim\mathcal C_{\Gamma,F}
    =
    D_\Gamma-\operatorname{rank}(M_\Gamma),
\)
where \(\mathcal C_{\Gamma,F}\) denotes the minimal face
of \(\Lambda_F\) containing \(\Gamma\).
\end{corollary}

The differential characterization makes explicit the
intrinsic nature of the rank condition, which is independent
of the choice of basis of \(\mathcal T_\Gamma\) and, in
particular, of the reference actions used in the elementary
local kernel contrasts. More specifically, extremality requires the derivative to be
nonzero along every nonzero two-sided direction.
Unlike in a general nonlinear setting, the affineness
of the constraint functionals on the minimal face ensures
that this first-order information completely determines
the local two-sided geometry of the constrained flow set. Thus, an extreme feasible flow is uniquely determined
within its minimal attainable face by its active
constraint equalities.
For \(D_\Gamma=0\), we adopt the convention that
\(M_\Gamma\) has zero columns and rank zero.

Henceforth, we return to the fixed extreme optimal flow
\(\Gamma^\star\) and replace \(\pi^\star\) by the equivalent
Markov policy furnished by Theorem~\ref{thm:global_randomization},
retaining the same notation. This representative preserves
the induced flow \(\Gamma^\star\), the essential randomization
degree \(D\) and the set of randomized state--time atoms
\(\mathcal Z^\star\). In particular, \(\pi_t^\star(\cdot\mid s)\) is a Dirac measure
at every state--time pair \((t,s)\notin\mathcal Z^\star\). While \(|\mathcal Z^\star|\) counts
the number of randomized state--time atoms, \(D\) counts
the sum of their local simplex dimensions, i.e., the amount of extra actions taken from determinism. Furthermore, by
Corollary~\ref{cor:extreme-feasible-rank},
\(
    D
    =
    \dim\mathcal T^\star
    =
    \dim\mathcal C^\star
    =
    \operatorname{rank}(M_{\Gamma^\star})
    \leq a^\star
    \leq m.
\)

The following immediate corollary recovers the classical purification result of \citet[Corollary~6.2]{FeinbergNonatomicTotalRewards2002}, establishing that the class of deterministic Markov policies is sufficient under nonatomic dynamics, which is now a direct consequence of essential randomization only occurring at state--time atoms.

\begin{corollary}
\label{cor:nonatomic_deterministic}
Suppose that the initial distribution \(p_{\mathrm{init}}\) is nonatomic and that,
for every \(t\in\N_0\) and every \((s,a)\in K_t\), the transition
probability \(p_t(\cdot\mid s,a)\) is nonatomic. Then there exists an
optimal deterministic Markov policy.
\end{corollary}

\subsection{The Randomization Simplotope and the Sufficiency of Simple Policies}

By the preceding results and our subsequent
choice of \(\pi^\star\), only finitely many state-time pairs
can be genuinely randomized. Set \(|\mathcal Z^\star|:=L\) and assume \(L>0\), i.e. \(D>0\), or, otherwise, \(\pi^\star\) will just be a Markov deterministic policy. Let us then enumerate the randomized state--time pairs as
\(
z_\ell:=(t_\ell,s_\ell),
\,
\ell=1,\ldots,L.
\)
For each \(\ell\), we can then write
\(
r_\ell
:=r_{t_\ell}(s_\ell)
=
\left|
\operatorname{supp}
\pi_{t_\ell}^\star(\cdot\mid s_\ell)
\right|
\)
and choose distinct actions
\(a_{\ell,1},\ldots,a_{\ell,r_\ell}\)
such that
\[
\pi_{t_\ell}^\star(\cdot\mid s_\ell)
=
\sum_{k=1}^{r_\ell}
p_{\ell,k}\delta_{a_{\ell,k}}:=p_\ell\in \mathcal P(\mathsf A_{t_\ell}),
\]
where
\(
p_{\ell,k}>0
\text{ and }
\sum_{k=1}^{r_\ell}p_{\ell,k}=1.
\)

Define the local probability simplex
\(
    \Delta_\ell
    :=
    \operatorname{conv}
    \left\{
        \delta_{a_{\ell,1}},
        \ldots,
        \delta_{a_{\ell,r_\ell}}
    \right\}.
\)
As seen in Lemma~\ref{lem:atom_dimension}, its vertices
\(
\delta_{a_{\ell,1}},\ldots,\delta_{a_{\ell,r_\ell}}
\)
are affinely independent and hence form an affine basis of \(\operatorname{aff}(\Delta_\ell).\) In particular, let us denote them as \(x^\ell_k:=\delta_{a_{\ell,k}}, k=1,\ldots,r_\ell.\)
Then,
\(
p_\ell
    =
    \sum_{k=1}^{r_\ell}p_{\ell,k}x_k^\ell
    \in\operatorname{relint}\Delta_\ell
\)
and
\(
(p_{\ell,1},\ldots,p_{\ell,r_\ell})
\)
is the unique vector of barycentric coordinates of \(p_\ell\) with respect to said basis or barycentric frame. We define the \emph{randomization polytope} of the optimal policy
\(\pi^\star\) or, generally, of the induced extreme optimal flow \(\Gamma^\star\) as

\[
P
:=
\prod_{\ell=1}^{L}
\Delta_\ell.
\]
Being a Cartesian product of simplices, one for each
randomized state--time atom, \(P\) is called a \emph{simplotope}.
The optimal randomization pattern is represented by the point
\(x^\star := (p_1,\ldots,p_{L})\in \operatorname{relint} P.\)
Moreover, the dimension of a simplotope is the sum
of the dimensions of each factor (i.e., the dimensions of their affine hulls). Hence
\[
\dim P
=
\sum_{\ell=1}^{L}
\dim \operatorname{aff}(\Delta_\ell)
=
\sum_{\ell=1}^{L}(r_\ell-1) = D \le a^\star\le m.
\]

The \emph{one-skeleton} of \(P\) is the graph
\(
    G(P)
    :=
    \bigl(
        \operatorname{vert}(P),\mathcal E(P)
    \bigr),
\)
where \(\operatorname{vert}(P)\) are the vertices of \(P\) and such that, for any two vertices \(u,v\in\operatorname{vert}(P)\),
\[
    \{u,v\}\in\mathcal E(P)
    \quad\Longleftrightarrow\quad
    \operatorname{conv}\{u,v\}
    \text{ is an edge, i.e., a one-dimensional face, of }P.
\]
Thus two vertices of \(P\) are said to be \emph{adjacent} precisely when they are
joined by an edge of \(P\). Recall that a sequence of distinct vertices
\(
    v_0,v_1,\ldots,v_{k-1}
\)
is called a \emph{simple path} if
\(
    \{v_{j-1},v_j\}\in\mathcal E(P),
    \text{ for all }
    j=1,\ldots,k-1.
\)
We call a simplex a \emph{path simplex of \(P\)} if it
is the convex hull of a simple path in \(G(P)\).

Every vertex of
\(
    P
    =
    \prod_{\ell=1}^{L}
    \Delta_\ell
\)
consists of one vertex from each simplex factor and therefore selects
one supported action at every randomized state--time pair.
More specifically, let
\(
    v
    =
    (v_1,\ldots,v_{L})
    \in\operatorname{vert}(P),
\)
where
\(
    v_\ell=x^\ell_{k_\ell}
\)
for a given 
\(
    k_\ell\in\{1,\ldots,r_\ell\}
\)
such that \(v\) selects the action
\(
    a_{\ell,k_\ell}
\)
at the randomized state--time pair \(z_\ell\), for each \(\ell=1,\ldots,L.\)

Associate to \(v\) the deterministic Markov policy identified by the family of measurable selectors \(f^v=(f^v_t)_{t\in\N_0}\) defined as
follows: For each \(t\in\N_0\), define the finite set of randomized states
\(
    B_t
    :=
    \{s\in\mathsf S_t:(t,s)=z_\ell
    \text{ for some }\ell\}.
\)
Since
\(\pi_t^\star(\cdot\mid s)\) is a Dirac measure for every \(s\notin B_t\),
there exists a measurable (and admissible) map
\(
    g_t:\mathsf S_t\setminus B_t\to\mathsf A_t
\)
such that
\(
    \pi_t^\star(\cdot\mid s)
    =
    \delta_{g_t(s)},
    \text{ for all } s\notin B_t.
\)
We can now define
\[
    f_t^v(s)
    :=
    \begin{cases}
        g_t(s),
        & s\notin B_t,\\[1mm]
        a_{\ell,k_\ell},
        & s=s_\ell\in B_t
    \end{cases}
\]
Each \(B_t\) is finite and all the selected actions
are admissible, making these modifications preserve measurability
and admissibility. Thus, \(\delta_{f^v}\) is a deterministic
Markov policy.

The key connection between the geometry of \(P\) and the
representation of \(\pi^\star\) is that any expression of \(x^\star\) as a convex combination of vertices of \(P\) can be identified with
a behavioral mixture of the corresponding deterministic
Markov policies associated with those vertices and with the same previous weights, which are therefore shared across all state--time pairs as a consequence of the simplotope structure of \(P\).

\begin{proposition}[Geometric Decomposition of the Optimal Policy]
\label{prop:constant_kernel_decomposition}
Suppose that we have
\(
    x^\star
    =
    \sum_{j=1}^{N}\lambda_jv^j,
\)
where \(v^j\in\operatorname{vert}(P)\),
\(\lambda_j\geq0\) and \(\sum_{j=1}^{N}\lambda_j=1\).
Then, for every \(\ell=1,\ldots,L\) and
\(k=1,\ldots,r_\ell\),
\(
    p_{\ell,k}
    =
    \sum_{\{j:v_\ell^j=x_k^\ell\}}\lambda_j.
\)
Moreover,
\[
    \pi_t^\star(\cdot\mid s)
    =
    \sum_{j=1}^{N}
    \lambda_j\delta_{f_t^{v^j}(s)},
    \qquad
    \forall t\in\N_0,\quad\forall s\in\mathsf S_t.
\]
\end{proposition}

The randomization pattern of the optimal Markov policy
\(\pi^\star\) inducing the extreme optimal flow
\(\Gamma^\star\) has thus been identified with a point
\(x^\star\) in the relative interior of the
finite-dimensional randomization simplotope \(P\).
By Theorem~\ref{thm:global_randomization}, the dimension
of this simplotope coincides with both the essential
randomization degree and the dimension of the minimal
face of the attainable-flow set containing
\(\Gamma^\star\), that is,
\(
    \dim P
    =
    D
    =
    \dim\mathcal T^\star
    =
    \dim\mathcal C^\star
    \leq a^\star
    \leq m.
\)

Since \(P\) is a polytope,
\(
    P=\operatorname{conv}(\operatorname{vert}(P)),
\)
and hence Carath\'eodory's Theorem \citep[Theorem~17.1]{rockafellar1997convex} already ensures that \(x^\star\) admits a convex representation in terms of
at most \(D+1\) vertices of \(P\).
By Proposition~\ref{prop:constant_kernel_decomposition},
this yields an optimal behavioral mixture of at
most \(D+1\) deterministic Markov policies.
However, Carath\'eodory's theorem imposes no adjacency
relationship between the selected vertices in \(G(P)\) or, equivalently, between the corresponding deterministic Markov policies, recovering the terminology introduced in Subsection~\ref{subsec:model}. We seek a stronger representation by identifying a
full-dimensional path simplex of \(P\) containing
\(x^\star\), such that consecutive vertices differ in exactly one simplex factor or, in other words, such that the deterministic Markov policies in this representation satisfy the simplicity property, yielding an optimal simple policy.

In order to achieve such a representation, we exploit the simplotope structure of \(P\) through the classical staircase
triangulation, constructed below. For a fixed ordering
\(x_1^\ell,\ldots,x_{r_\ell}^\ell\) of the vertices of each
simplex factor, the order-preserving interleavings of the
corresponding elementary moves determine full-dimensional
staircase simplices, which together form a \emph{staircase triangulation}
of \(P\); see
\citet[Section~2]{iimura:murota:tamura:12} and
\citet[Remark~6.2.17 and Theorem~6.2.18]{deloera:rambau:santos:10}.
Each maximal staircase simplex is a path simplex with \(D+1\) vertices. We state the construction explicitly
because it not only identifies a staircase simplex
containing \(x^\star\), but also provides its barycentric
coordinates and will later allow us to reveal the degeneracies that may arise
in the resulting policy representation.

For each simplex factor, \(\ell=1,\ldots,L\), and given the barycentric coordinates of \(p_\ell\), define the cumulative
thresholds
\[
    C_{\ell,0}:=0,
    \qquad
    C_{\ell,k}
    :=
    \sum_{h=1}^k p_{\ell,h},
    \quad
    k=1,\ldots,r_\ell.
\]
Thus
\(
    0=C_{\ell,0}
    <
    C_{\ell,1}
    <
    \cdots
    <
    C_{\ell,r_\ell}=1
    \text{ and }
    C_{\ell,k}-C_{\ell,k-1}
    =
    p_{\ell,k}.
\)
These cumulative probabilities provide a convenient geometric
representation of each \(p_\ell\). The intervals
\(
    [C_{\ell,k-1},C_{\ell,k}),
    \text{ }
    k=1,\ldots,r_\ell,
\)
partition \([0,1)\) and the interval associated with
\(x_k^\ell\) has length \(p_{\ell,k}\). Thus the barycentric
coordinates of \(p_\ell\) can be viewed as the lengths of consecutive
intervals associated with the vertices
\(
    x_1^\ell,\ldots,x_{r_\ell}^\ell.
\)

The nontrivial cumulative thresholds of the \(\ell\)-th factor are
\(
    C_{\ell,1},\ldots,C_{\ell,r_\ell-1}.
\)
There are \(r_\ell-1\) such thresholds, corresponding to the
successive elementary moves
\[
    x_1^\ell
    \longrightarrow
    x_2^\ell
    \longrightarrow
    \cdots
    \longrightarrow
    x_{r_\ell}^\ell.
\]
Across all factors, there are therefore exactly
\(
    \sum_{\ell=1}^{L}(r_\ell-1)
    =
    D
\)
nontrivial thresholds.

We merge these local thresholds into a single ordered list. Let
\(
    (\ell_1,k_1),\ldots,(\ell_D,k_D)
\)
be an enumeration of the corresponding index pairs such that
\(
    C_{\ell_1,k_1}
    \leq
    C_{\ell_2,k_2}
    \leq
    \cdots
    \leq
    C_{\ell_D,k_D},
\)
where ties are broken arbitrarily, and set
\[
    c_0:=0,
    \qquad
    c_j:=C_{\ell_j,k_j},
    \quad j=1,\ldots,D,
    \qquad
    c_{D+1}:=1.
\]
The label \((\ell_j,k_j)\) records which simplex factor and which
elementary move or local transition correspond to the threshold \(c_j\).
This nondecreasing sequence preserves the local orders and determines a staircase through the vertices of
\(P\) in the following way: start from
\(
    v^0
    :=
    (x_1^1,\ldots,x_1^L),
\)
and, for \(j=1,\ldots,D\), obtain \(v^j\) from \(v^{j-1}\) by
replacing its \(\ell_j\)-th component
\[
    x_{k_j}^{\ell_j}
    \quad\text{by}\quad
    x_{k_j+1}^{\ell_j},
\]
while leaving all other components unchanged. Thus the thresholds
from the different simplex factors are crossed one at a time.
Finally, define the
coefficients
\[
    \lambda_j
    :=
    c_{j+1}-c_j,
    \qquad
    j=0,\ldots,D.
\]
Geometrically, each \(\lambda_j\) is the length of the
interval between two consecutive global thresholds.
The following theorem establishes that the resulting
staircase is a path simplex containing \(x^\star\) and
that these interval lengths are precisely the barycentric
coordinates of \(x^\star\) in that simplex.

\begin{theorem}[Explicit Staircase Representation]
\label{thm:staircase}
The vertices \(v^0,\ldots,v^D\) defined in the staircase construction form a
simple path in \(G(P)\), generating the full-dimensional
path simplex
\(
    \Sigma:=\operatorname{conv}\{v^0,\ldots,v^D\},
    \text{ such that } \dim\Sigma=\dim P=D\leq a^\star \leq m.
\)

Moreover, \(x^\star\in\Sigma\) and its barycentric
coordinates are given by the coefficients \(\lambda_0,\ldots,\lambda_D\) also defined in the staircase construction, so that
\[
    x^\star
    =
    \sum_{j=0}^{D}\lambda_jv^j,
    \qquad
    \lambda_j\geq0,
    \qquad
    \sum_{j=0}^{D}\lambda_j=1.
\]
\end{theorem}

\begin{remark}[Other Maximal Staircase Simplices]
\label{rem:other-staircase-simplices}
The nondecreasing ordering of the cumulative thresholds,
\(
    C_{\ell_1,k_1}
    \leq
    \cdots
    \leq
    C_{\ell_D,k_D},
\)
is required to ensure that the constructed simplex contains
\(x^\star\) and to identify its barycentric coordinates.
The geometric part of the proof of
Theorem~\ref{thm:staircase}, however, applies to any
order-preserving interleaving of the local chains.

Thus, every such interleaving determines a maximal
staircase simplex associated with the fixed local vertex
orders, although not every such simplex contains
\(x^\star\).
\end{remark}

If cumulative thresholds belonging to different factors
coincide, the tie-breaking order selects one of several
maximal staircase simplices containing \(x^\star\). The intermediate vertices introduced when crossing the
tied thresholds receive zero barycentric coefficients. Thus, although \(x^\star\in\operatorname{relint}P\),
it may lie on an internal face of the staircase triangulation.

Combining the last two results, we immediately get the desired simple
policy-level representation.

\begin{corollary}[Sufficiency of Simple Policies]
\label{cor:adjacent_policy}
The chosen optimal Markov policy \(\pi^\star\) inducing the extreme optimal flow \(\Gamma^\star\) is a simple policy
of order \(D\leq a^\star\leq m\). 
More precisely, there exist deterministic Markov policies
\(
    \pi^j=\delta_{f^j}, \text{ }
    j=0,\ldots, D,
\)
and weights
\(
    \lambda_0,\ldots,\lambda_D\geq0, \text{ }
    \sum_{j=0}^{D}\lambda_j=1,
\)
such that
\[
    \pi_t^\star(\cdot\mid s)
    =
    \sum_{j=0}^{D}
    \lambda_j\delta_{f_t^j(s)},
    \qquad
    \forall s\in\mathsf S_t,\quad \forall t\in\N_0,
\]
and consecutive deterministic policies \(\pi^{j}\) and \(\pi^{j+1}\) are adjacent, differing in
their selected action at exactly one randomized state--time atom.
\end{corollary}

The staircase representation obtained in
Theorem~\ref{thm:staircase}, and thus the simple policy representation given by Corollary~\ref{cor:adjacent_policy}, is degenerate whenever some of its
barycentric coefficients vanish, or, equivalently, whenever
two cumulative thresholds coincide. We now characterize this
degeneracy geometrically and investigate its dependence on the
chosen local vertex orderings.

To formulate this
independently of \(x^\star\), for
\(
    x=(q_1,\ldots,q_L)\in\operatorname{relint}P
\)
write
\[
    q_\ell
    =
    \sum_{j=1}^{r_\ell}
    \beta_{\ell,j}(x)x_j^\ell
\]
where \(\beta_{\ell,j}(x), \text{ } j=1,\ldots,r_\ell\), are the barycentric coordinates of \(q_\ell\) with respect to the
vertices of \(\Delta_\ell\).

For a collection of local permutations
\(
    \sigma=(\sigma_1,\ldots,\sigma_L)
    \in
    \mathfrak S
    :=
    \prod_{\ell=1}^L\mathfrak S_{r_\ell},
\)
where \(\mathfrak S_{r_\ell}\) denotes the set of all permutations of
\(\{1,\ldots,r_\ell\}\), fix the local ordering
\(
    x_{\sigma_\ell(1)}^\ell,\ldots,
    x_{\sigma_\ell(r_\ell)}^\ell
\)
of the vertices of the \(\ell\)-th simplex factor and define its cumulative
thresholds by
\[
    C_{\ell,k}^\sigma(x)
    :=
    \sum_{j=1}^k
    \beta_{\ell,\sigma_\ell(j)}(x),
    \qquad
    1\leq k\leq r_\ell-1.
\]
The functions \(C_{\ell,k}^\sigma\) are affine on \(P\).

The \emph{staircase degeneracy locus} associated with the
local vertex orderings \(\sigma\) is
\[
    \mathfrak D_P^\sigma
    :=
    \bigcup_{\substack{1\leq\ell<\ell'\leq L\\
                       1\leq k<r_\ell\\
                       1\leq h<r_{\ell'}}}
    \left\{
        x\in\operatorname{relint}P:
        C_{\ell,k}^\sigma(x)
        =
        C_{\ell',h}^\sigma(x)
    \right\}.
\]
Thresholds belonging to the same simplex factor cannot coincide
in \(\operatorname{relint}P\), since all barycentric coordinates
are strictly positive. Thus \(\mathfrak D_P^\sigma\) captures
precisely the threshold collisions in the staircase construction
associated with \(\sigma\).

Each equality
\(
    C_{\ell,k}^\sigma(x)
    =
    C_{\ell',h}^\sigma(x)
\),
with \(\ell\neq\ell'\), defines a proper affine hyperplane
in \(\operatorname{aff}(P)\).
Consequently, \(\mathfrak D_P^\sigma\) is a finite union of
hyperplane sections of \(\operatorname{relint}P\) and therefore
has empty relative interior in \(P\) and zero \(D\)-dimensional
Lebesgue measure in \(\operatorname{aff}(P)\).

Geometrically, \(\mathfrak D_P^\sigma\) consists precisely of
the points of \(\operatorname{relint}P\) lying on faces shared
by distinct maximal simplices of the corresponding staircase
triangulation. Indeed, a collision between cumulative thresholds
allows the corresponding inter-factor moves to be interchanged,
while the intermediate staircase vertices carry zero barycentric
weight.

However, the preceding degeneracy notion depends on the
chosen local vertex orderings. A point lying on a common face
of two maximal simplices of one staircase triangulation may
nevertheless lie in the relative interior of a full-dimensional
path simplex obtained from another choice of local orderings.
In this case, the vanishing barycentric coefficients can be
avoided without sacrificing the simplicity property.

To distinguish degeneracy arising from a particular staircase
construction from that inherent to the randomization point \(x\) itself,
let
\(
    \mathscr A_D(P)
\)
denote the family of all full-dimensional path simplices
of \(P\). Define the \emph{essential degeneracy locus} by
\[
    \mathcal E_P
    :=
    \operatorname{relint}P
    \setminus
    \bigcup_{\Sigma\in\mathscr A_D(P)}
    \operatorname{relint}\Sigma.
\]
Thus, \(x\in\mathcal E_P\) precisely when \(x\) does not admit
a strictly positive convex representation with respect to the
vertices of any full-dimensional path simplex of \(P\).

To characterize essential degeneracy in terms of cumulative
threshold collisions, we first establish that every
full-dimensional path simplex can be obtained through a
staircase construction for a suitable choice of local vertex
orderings. Consequently, essential degeneracy amounts to
the impossibility of avoiding threshold collisions under
any such choice.

\begin{theorem}[Path Simplices and Essential Degeneracy]
\label{prop:minimal_paths_are_staircases}
Every member of \(\mathscr A_D(P)\) is a maximal simplex of
a staircase triangulation associated with a suitable ordering
of the vertices in each simplex factor. It also follows that
\[
    \mathcal E_P
    =
    \bigcap_{\sigma\in\mathfrak S}
    \mathfrak D_P^\sigma.
\]
\end{theorem}

\begin{figure}[h]
    \centering
    \begin{minipage}[t]{0.48\textwidth}
        \centering
        \includegraphics[width=\linewidth]{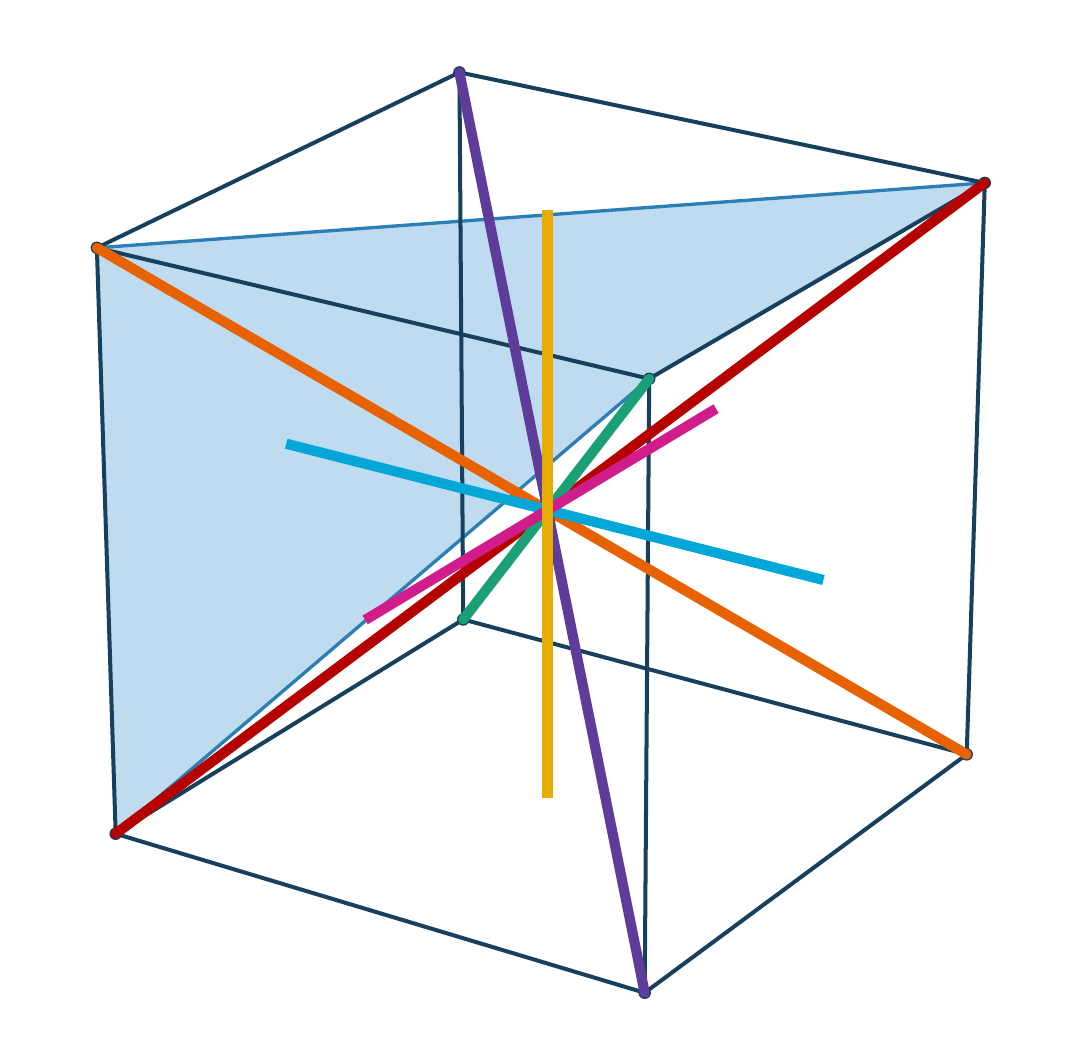}\\[-1mm]
        \textbf{(a)} \(P=\Delta_1^3\)
    \end{minipage}
    \hfill
    \begin{minipage}[t]{0.48\textwidth}
        \centering
        \includegraphics[width=\linewidth]{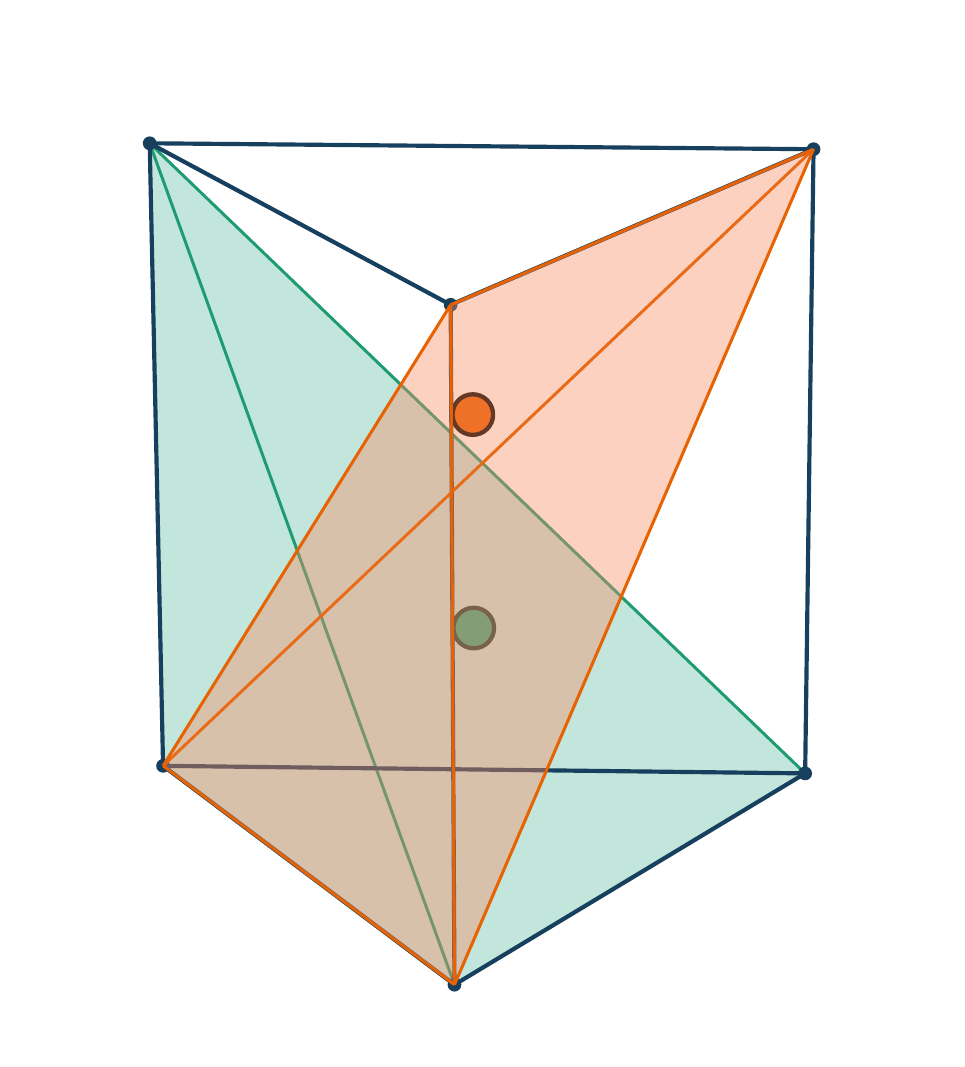}\\[-1mm]
        \textbf{(b)} \(P=\Delta_2\times\Delta_1\)
    \end{minipage}

    \caption{
    Staircase geometry and essential degeneracy in two
    three-dimensional randomization polytopes (the hyperplane
    sections comprising the staircase degeneracy loci
    \(\mathfrak D_P^\sigma\) are omitted for clarity). In (a),
    \(P=\Delta_1^3\), one maximal staircase simplex is displayed
    together with the essential degeneracy locus \(\mathcal E_P\),
    consisting of the three line segments
    joining opposite face centers and the four body diagonals,
    restricted to \(\operatorname{relint}P\). In (b), \(P=\Delta_2\times\Delta_1\), two maximal staircase
    simplices, one of each possible type, are displayed together
    with \(\mathcal E_P\), consisting of the two trisection
    points of the centroidal axis.
}
    \label{fig:degeneracy}
\end{figure}

Since every \(\mathfrak D_P^\sigma\) is a finite union of proper
affine hyperplane sections of \(P\), Theorem \ref{prop:minimal_paths_are_staircases} immediately
implies that \(\mathcal E_P\) also has empty interior relative
to \(P\) and zero \(D\)-dimensional Lebesgue measure in
\(\operatorname{aff}(P)\).

Therefore, staircase degeneracy is a lower-dimensional phenomenon
within the randomization simplotope \(P\), while essential
degeneracy requires this phenomenon to persist under every
possible choice of local vertex orderings. In particular,
for almost every randomization point in \(P\), there exists
a simple policy representation of order \(D\) with strictly
positive mixing weights.
This geometric nongenericity need not, however, translate
directly into nongenericity with respect to the underlying
CMDP data as far as we know: structural relations among the rewards, transitions
and active constraints may force entire families of problem
instances to produce optimal randomization patterns lying in these
exceptional sets.

Finally, Figure~\ref{fig:degeneracy} illustrates the
finite-randomization geometry developed throughout this
subsection for two three-dimensional randomization polytopes,
together with their essential degeneracy loci and representative
maximal staircase simplices. A detailed geometric description
is provided in Appendix~\ref{app:three_dimensional_degeneracy}.
Furthermore, Appendix~\ref{app:numerical-staircase-separation}
presents a complete CMDP example in which the selected extreme
optimal flow is induced by a Markov policy whose randomization
point is one of the essentially degenerate points of
\(\Delta_1^3\).

\subsection{Minimum-Ratio Splitting and the Sufficiency of Simple Policy Mixtures}
\label{subsec:flow-pivot-comparison}

Recall that, by Theorem~\ref{thm:global_randomization}, we have
chosen an optimal Markov policy \(\pi^\star\) inducing the extreme
optimal flow \(\Gamma^\star\) whose kernels are Dirac measures
at every state--time pair outside the finite set of randomized
state--time atoms \(\mathcal Z^\star\). By uniqueness of
disintegration, any other Markov policy inducing
\(\Gamma^\star\) agrees with \(\pi^\star\)
\(\mu_t^\star\)-almost everywhere at every time \(t\in\N_0\).
Exploiting this finite randomization structure,
Corollary~\ref{cor:adjacent_policy} established that
\(\pi^\star\) is a simple policy of order
\(D\), its essential randomization degree.
However, the resulting behavioral mixture representation
does not, in general, translate into a corresponding convex
decomposition of \(\Gamma^\star\) in terms of the flows
induced by the same deterministic Markov policies. Indeed,
the policy-to-flow mapping is not affine, since the state
marginals themselves depend on the preceding policy kernels.

We now exploit the same finite essential randomization
structure to obtain an analogous representation at the
flow level and thereby establish the sufficiency of simple
policy mixtures at the strategic-measure level. In order to achieve this, we adapt the minimum-ratio
splitting argument of
\citet[Lemmas~6.2--6.3 and Theorem~6.1]{FeinbergRothblum2012}
directly to our nonstationary standard Borel setting.
This allows us to interpret the splitting construction
in terms of the randomization geometry developed in the
preceding subsection and subsequently compare the resulting optimal simple
representations.

For each \(z_\ell=(t_\ell,s_\ell)\in\mathcal Z^\star\), write
\(
    \mathcal A^\star(z_\ell)
    :=\{a_{\ell,1},\ldots,a_{\ell,r_\ell}\}
    =\operatorname{supp}\pi_{t_\ell}^\star(\cdot\mid s_\ell).
\)
We call a Markov policy \(\pi\) a
\emph{residual policy relative to \(\pi^\star\)} if
\(
    \mathcal A_\pi(z_\ell)
    :=
    \operatorname{supp}
    \pi_{t_\ell}(\cdot\mid s_\ell)
    \subseteq
    \mathcal A^\star(z_\ell)
\)
for every \(z_\ell\in\mathcal Z^\star\), such that
\[
    \pi_t(\cdot\mid s)
    =
    \pi_t^\star(\cdot\mid s),
    \ \forall(t,s)\notin\mathcal Z^\star\quad \text{and}\quad  |\mathcal A_\pi(z_\ell)|\geq2
    \ \Longrightarrow \
    \mu_{t_\ell}^\pi(\{s_\ell\})>0.
\]
We denote by
\(
    \mathcal Z_\pi
    :=
    \{
        z\in\mathcal Z^\star:
        |\mathcal A_\pi(z)|\geq2
    \}
\)
the set of remaining or active randomized state--time atoms.
By definition of a residual policy, its essential randomization
degree reduces to
\(
    d_{\rm rnd}(\pi)
    =
    \sum_{z\in\mathcal Z^\star}
    \bigl(|\mathcal A_\pi(z)|-1\bigr).
\)
In particular, the kernels of \(\pi\) are Dirac measures
at every state--time pair outside \(\mathcal Z_\pi\).

A \emph{deterministic restriction} of a residual policy \(\pi\) is
a deterministic Markov policy \(\delta_f\in\Pi_M\) satisfying that
\[
    (\delta_f)_t(\cdot\mid s)
    =
    \pi_t(\cdot\mid s)
    \text{ for }(t,s)\notin\mathcal Z_\pi \quad\text{and}\quad
    f_t(s)\in\mathcal A_\pi(t,s) \text{ for }(t,s)\in\mathcal Z_\pi.
\]
Such a restriction always exists: outside the finite set
\(\mathcal Z_\pi\), the kernels of \(\pi\) are already
Dirac measures, while selecting one supported action at each
remaining randomized state--time atom requires only finitely
many point modifications of measurable selectors.

The splitting construction starts from \(\pi^\star\) and repeatedly
extracts the flow of an available deterministic restriction. More precisely, let
\(\pi\) be a residual policy and let \(\delta_f\) be one of its
deterministic restrictions. We seek the largest coefficient
\(\alpha>0\) for which
\(
    \Gamma^\pi-\alpha\Gamma^f
\)
remains nonnegative and, after normalization, is again an attainable residual
flow.

The relevant bound is determined locally at the state--action atoms
selected by \(f\). For \(z=(t,s)\), write
\(
    q^f(z):=\mu_t^f(\{s\}),
\)
which is precisely the mass that the deterministic flow
\(\Gamma^f\) assigns to the corresponding singleton
\(\{s\}\times\{f_t(s)\}\). Whenever \(z\in\mathcal Z_\pi\) and
\(q^f(z)>0\), define
\[
    \rho_z(\pi,f)
    :=
    \frac{
        \gamma_t^\pi(\{s\}\times\{f_t(s)\})
    }{
        q^f(z)
    }
    =
    \frac{\mu_t^\pi(\{s\})}
         {\mu_t^f(\{s\})}
    \pi_t(\{f_t(s)\}\mid s).
\]

Thus \(\rho_z(\pi,f)\) is the largest multiple of \(\Gamma^f\) that
can be removed before the selected state--action mass at \(z\)
vanishes. The second expression separates the local action probability
from the reachability correction
\[
    \frac{\mu_t^\pi(\{s\})}{\mu_t^f(\{s\})},
\]
which accounts for the fact that earlier deterministic choices may
change the probability of reaching \(s\). The minimum of these ratios therefore determines the first
selected state--action mass to be exhausted as we increase
the amount of flow being subtracted.
The key observation is that controlling nonnegativity at
these finitely many randomized state--time atoms suffices
to guarantee nonnegativity of the entire residual flow,
by virtue of the flow balance equations.
The following lemma establishes that subtracting exactly
this amount and normalizing yields another attainable
flow induced by a residual policy with a strictly smaller
essential randomization degree.

\begin{lemma}[Minimum-Ratio Flow Splitting]
\label{lem:nonstat-residual-pivot}
Let \(\pi\) be a residual policy relative
to \(\pi^\star\) with \(d_{\rm rnd}(\pi)>0\) and let \(\delta_f\) be a deterministic restriction of \(\pi\). Define
\[
    \alpha
    :=\min_{\substack{z\in \mathcal Z_\pi\\q^f(z)>0}}\rho_z(\pi,f),
    \qquad
    G
    :=\{z\in \mathcal Z_\pi:q^f(z)>0,\ \rho_z(\pi,f)=\alpha\}.
\]
Then \(\alpha\) is well defined, \(0<\alpha<1\), \(G\neq\varnothing\) and
\(
    \overline\Gamma
    :=\frac{\Gamma^\pi-\alpha\Gamma^f}{1-\alpha}
\)
belongs to \(\Lambda\). 

Moreover, \(\overline\Gamma\) is induced by a Markov policy
\(\overline\pi\) which is again a residual policy relative
to \(\pi^\star\) and satisfies, for every
\(z=(t,s)\in\mathcal Z^\star\),
\[
    \mathcal A_{\overline\pi}(z)
    =
    \begin{cases}
        \mathcal A_\pi(z)\setminus\{f_t(s)\},
            & z\in G,\\
        \mathcal A_\pi(z),
            & z\notin G.
    \end{cases}
\]
Consequently,
\(
    d_{\rm rnd}(\overline\pi)
    =
    d_{\rm rnd}(\pi)-|G|.
\)
\end{lemma}

Lemma~\ref{lem:nonstat-residual-pivot} can now be applied
iteratively. Starting from \(\pi^0=\pi^\star\), we choose
a deterministic restriction, extract the largest admissible
multiple of its induced flow, normalize the remainder and
repeat. At every such iteration, at least one supported
action is eliminated, strictly decreasing the essential
randomization degree. The procedure therefore terminates
after finitely many iterations.

A single splitting iteration may exhaust the selected
state--action masses at several randomized state--time
atoms simultaneously. By retaining the selected actions
at all other state--time pairs, consecutive deterministic
restrictions differ precisely at those atoms.
Such simultaneous changes can be refined into elementary
one-factor moves by inserting intermediate deterministic
restrictions with zero mixing weights. The resulting
sequence consists of exactly \(D+1\) deterministic
restrictions satisfying the simplicity property.

As the procedure successively eliminates supported actions
without ever selecting them again, it also induces a local
vertex ordering in each simplex factor of \(P\).
The following theorem establishes the flow-level
counterpart of the staircase representation obtained in
the preceding subsection.

\begin{theorem}[Simple Flow Mixture]
\label{thm:weak-exact-nonstationary-flow}
There exist \(D+1\) distinct deterministic restrictions
\(
    \delta_{f^0},\ldots,\delta_{f^D}
\)
of \(\pi^\star\) and coefficients
\(\beta_0,\ldots,\beta_D\geq0\), with
\(\sum_{j=0}^D\beta_j=1\), such that
\[
    \Gamma^\star
    =
    \sum_{j=0}^D
    \beta_j\Gamma^{f^j}.
\]
Moreover, if \(v^j\in\operatorname{vert}(P)\) denotes the
vertex of the randomization polytope \(P\) corresponding to
\(\delta_{f^j}\), then
\(
    v^0-v^1-\cdots-v^D
\)
forms a simple path in \(G(P)\) whose convex hull is a
maximal staircase simplex of \(P\), for the local vertex
orderings induced by the splitting construction.
In particular, consecutive deterministic restrictions
\(\delta_{f^{j-1}}\) and \(\delta_{f^j}\) differ in their
selected action at exactly one randomized state--time
atom of \(\mathcal Z^\star\).
\end{theorem}

\begin{remark}[Degeneracy in the Splitting Construction]
\label{rem:flow-splitting-degeneracy}
A splitting iteration \(n\) is said to be \emph{degenerate}
if the set \(G_n\) of minimizers contains more than one
randomized state--time atom.
If \(|G_n|=1\), the iteration already corresponds to one
elementary move in the one-skeleton of \(P\).
If \(|G_n|>1\), several supported actions are eliminated
simultaneously, and \(|G_n|-1\) intermediate deterministic
restrictions with zero mixing weights are introduced to
refine the simultaneous change into elementary moves.
Consequently, if the splitting procedure terminates
after \(N\) iterations, its refined representation
contains exactly
\[
    D-N
    =
    \sum_{n=0}^{N-1}(|G_n|-1)
\]
zero-weight deterministic restrictions.

Unlike the staircase degeneracy studied in the preceding
subsection, degeneracy in the splitting construction
depends not only on local action probabilities but also
on the state marginals of the residual policies and their
deterministic restrictions, through the reachability
correction appearing in the minimum ratios.
At the earliest active randomized time, these state
marginals coincide and the correction disappears, whereas
at later times they may differ.
\end{remark}

The geometry behind the minimum-ratio splitting construction is particularly
transparent. Write \(
    \overline{\Gamma}^n:=\Gamma^{\pi^n}
\) and 
\(
    H^n:=\Gamma^{h^n}
\)
so that every genuine splitting iteration, \(n=0,\ldots,N-1\), satisfies
\(
    \overline{\Gamma}^n
    =
    \alpha_n H^n
    +(1-\alpha_n)\overline{\Gamma}^{n+1},
    \text{ where }
    0<\alpha_n<1.
\)
Since \(\overline{\Gamma}^0=\Gamma^\star\) and
\(\mathcal C^\star\) is the minimal face of \(\Lambda\)
containing \(\Gamma^\star\), it follows recursively that
\(\overline{\Gamma}^{n+1},H^n
\in\mathcal C^\star\) at every iteration.
Define the \emph{splitting direction}
\(
    V^n:=\overline{\Gamma}^{n+1}-H^n.
\)
The preceding identity yields
\[
    \overline{\Gamma}^{n+1}-\overline{\Gamma}^n
    =
    \frac{\alpha_n}{1-\alpha_n}
    \left(
        \overline{\Gamma}^n-H^n
    \right),
    \quad
    \overline{\Gamma}^{n+1}
    =
    \overline{\Gamma}^n+\alpha_nV^n,
    \quad
    H^n
    =
    \overline{\Gamma}^n-(1-\alpha_n)V^n.
\]
Thus, the new residual flow is obtained by moving from
\(\overline{\Gamma}^n\) along the direction pointing away
from the flow \(H^n\) of the selected deterministic
restriction. The coefficients \(\alpha_n\) and \(1-\alpha_n\) are
the maximal forward and backward step lengths, respectively,
along this direction within \(\Lambda\). Indeed, at any
atom in \(G_n\), the state--action mass corresponding to
the selected action vanishes at the forward endpoint
\(\overline{\Gamma}^{n+1}\), while the mass corresponding
to any other supported action vanishes at the backward
endpoint \(H^n\). Nonnegativity of the state--action
marginals therefore prevents extending the attainable
segment beyond either endpoint.

Since both endpoints belong to \(\mathcal C^\star\), it follows that
\(
    V^n
    \in
    \operatorname{span}(\mathcal C^\star-\Gamma^\star)
    =
    \mathcal T^\star.
\)
In fact, we can explicitly identify admissible step lengths
along this two-sided perturbation direction through the original extreme optimal
flow \(\Gamma^\star\). Recall from the proof of Theorem \ref{thm:weak-exact-nonstationary-flow} that
\[
    \Gamma^\star
    =
    \sum_{r=0}^{n-1}\omega_r H^r
    +
    w_n\overline{\Gamma}^n,
    \qquad
    \omega_r=w_r\alpha_r, \,\forall r<N,
    \qquad
    \omega_N=w_N,
    \qquad
    w_n=\prod_{r=0}^{n-1}(1-\alpha_r).
\]
Substituting the preceding two identities yields
\[
    \Gamma^\star
    -
    w_n(1-\alpha_n)V^n
    =
    \sum_{r=0}^{n-1}\omega_rH^r
    +
    w_nH^n \ \ \text{ and } \ \ \Gamma^\star
    +
    w_n\alpha_nV^n
    =
    \sum_{r=0}^{n-1}\omega_rH^r
    +
    w_n\overline{\Gamma}^{n+1}.
\]
Both right-hand sides belong to \(\mathcal C^\star\).
Hence the splitting direction \(V^n\) is a two-sided perturbation direction through
\(\Gamma^\star\), with admissible backward and forward
step lengths
\(
    w_n(1-\alpha_n)=w_{n+1}
\)
and
\(
    w_n\alpha_n=\omega_n,
\)
respectively. Thus, the preceding splitting iterations
determine the remaining scale \(w_n\), while the current
minimum ratio divides this scale into the extracted
weight \(\omega_n\) and the remaining residual weight
\(w_{n+1}\).

There is a further useful interpretation of the same
direction. Define the scaled splitting direction
\(
    E^n:=w_n(\overline{\Gamma}^n-H^n).
\)
Since
\(
    \overline{\Gamma}^n-H^n=(1-\alpha_n)V^n,
\)
we have
\(
    E^n=w_{n+1}V^n.
\)
Thus, \(E^n\) is simply the splitting direction scaled
by the remaining residual weight. Moreover,
\(
    E^n
    =
    \Gamma^\star-H^n
    -
    \sum_{r=0}^{n-1}
    \omega_r(H^r-H^n).
\)
After the complete splitting,
\(
    E^n
    =
    \sum_{r=n+1}^{N}
    \omega_r(H^r-H^n).
\)
Hence, up to the positive scaling factor \(w_{n+1}\),
the splitting direction \(V^n\) is the weighted sum of
the directions from \(H^n\) towards the deterministic
flows that will subsequently be extracted, including
the terminal deterministic flow.

The same splitting iteration admits a local interpretation
in terms of the probability simplices. For an active atom
\(z=(t,s)\in\mathcal Z_{\pi^n}\), let
\(
    a_z:=h_t^n(s)
\)
and
\(
    p_n(z):=\pi_t^n(\{a_z\}\mid s).
\)
Disintegrating the residual flow identity at \(z\) gives
\[
    \pi_t^n(\cdot\mid s)
    =
    \vartheta_n(z)\delta_{a_z}
    +
    \bigl(1-\vartheta_n(z)\bigr)
    \pi_t^{n+1}(\cdot\mid s),
\]
where
\(
    \vartheta_n(z)
    :=
    \alpha_n
    \frac{\mu_t^{h^n}(\{s\})}
         {\mu_t^{\pi^n}(\{s\})}.
\)
In particular,
\(
    \vartheta_n(z)
    =
    \begin{cases}
        \dfrac{\alpha_n}{\rho_z(\pi^n,h^n)}p_n(z),
        & q^{h^n}(z)>0,\\[3mm]
        0,
        & q^{h^n}(z)=0.
    \end{cases}
\)
By the definition of \(\alpha_n\), we have
\(
    0\leq\vartheta_n(z)\leq p_n(z)<1.
\)

Solving the preceding identity for the increment gives
\[
    \pi_t^{n+1}(\cdot\mid s)
    -
    \pi_t^n(\cdot\mid s)
    =
    \frac{\vartheta_n(z)}
         {1-\vartheta_n(z)}
    \left(
        \pi_t^n(\cdot\mid s)
        -
        \delta_{a_z}
    \right).
\]
Thus, a single splitting iteration at the flow level
induces simultaneous local movements within the probability
simplices associated with the active atoms. Each movement
is directed away from the selected vertex \(\delta_{a_z}\),
with a displacement determined by the local coefficient
\(\vartheta_n(z)\).

If \(z\in G_n\), then
\(
    \vartheta_n(z)=p_n(z)
\)
and the coordinate corresponding to the selected action
is exhausted, since
\(
    \pi_t^{n+1}(\{a_z\}\mid s)-p_n(z)
    =
    \frac{p_n(z)}{1-p_n(z)}
    \bigl(p_n(z)-1\bigr)
    =
    -p_n(z).
\)
Otherwise, \(\vartheta_n(z)<p_n(z)\) and the selected
action remains in the support.

Geometrically, \(G_n\) therefore identifies precisely
those active simplex factors in which the current action
distribution reaches the relative boundary of the face
determined by its remaining support. At every such factor,
the dimension of this face decreases by one.
The minimum-ratio splitting construction then
successively reduces the total dimension of the remaining
randomization geometry until all residual action
distributions are Dirac measures.

Finally, by lifting the preceding flow-level representation to the space
of strategic measures, we obtain the following immediate corollary.

\begin{corollary}[Sufficiency of Simple Policy Mixtures]
\label{cor:adjacent-flow-mixture}
There exists an optimal simple \(D\)-deterministic policy, where \(D\leq a^\star \leq m\) is its essential randomization degree.
\end{corollary}

We have obtained two representations of the optimal
randomization structure in terms of deterministic Markov
policies, both of order \(D\) and satisfying
the simplicity property. The first, given by
Corollary~\ref{cor:adjacent_policy}, represents the optimal
Markov policy \(\pi^\star\) as a behavioral mixture of
deterministic restrictions corresponding to the vertices
of a staircase simplex containing the optimal randomization pattern \(x^\star\). The second,
obtained through the minimum-ratio splitting construction
of Theorem~\ref{thm:weak-exact-nonstationary-flow}, gives
a simple flow-level mixture
which, by Corollary~\ref{cor:adjacent-flow-mixture}, yields a simple policy mixture at the strategic-measure level with the same deterministic restrictions and mixing weights. Since the
state--action marginals of the latter coincide
with those induced by \(\pi^\star\), by uniqueness of
disintegration, their conditional action distributions
given the current state agree
\(\mu_t^\star\)-almost everywhere and, in particular,
at every randomized state--time atom
\(z=(t,s)\in\mathcal Z^\star\), where
\(\mu_t^\star(\{s\})>0\). Thus, both representations
induce the same randomization pattern \(x^\star\).
However, although both constructions give rise to maximal staircase
simplices of the same randomization simplotope \(P\), these
simplices and their associated mixing weights need not
coincide. It is therefore natural to investigate how the
two representations are related and, in particular, how
the dynamics enter this relationship between those different levels of randomization.

First, consider the representation of the optimal flow given above,
\(
    \Gamma^\star
    =
    \sum_{i=0}^{D}\beta_i\Gamma^{f^i},
\)
and let
\(
    v^0-v^1-\cdots-v^D
\)
be the corresponding simple path in \(G(P)\).
Suppose that the \(j\)-th edge changes the selected action
at the randomized state--time atom
\(z_{\ell_j}=(t_{\ell_j},s_{\ell_j})\).
Let \(\mathfrak B_j\) denote the set of actions preceding
the newly selected action in the local action ordering of that atom.
By construction,
\(
    f_{t_{\ell_j}}^i(s_{\ell_j})\in\mathfrak B_j
    \text{ if and only if }
    i<j.
\)
Consequently, the corresponding cumulative threshold
\(
    \theta_j
    :=
    \pi_{t_{\ell_j}}^\star
    (\mathfrak B_j\mid s_{\ell_j})
\)
can be recovered directly from the flow coefficients and
the state marginal masses of the deterministic restrictions:
\[
    \theta_j
    =
    \frac{
        \displaystyle\sum_{i=0}^{j-1}
        \beta_i q^{f^i}(z_{\ell_j})
    }{
        \displaystyle\sum_{i=0}^{D}
        \beta_i q^{f^i}(z_{\ell_j})
    }
    =
    \frac{
        \displaystyle\sum_{i=0}^{j-1}
        \beta_i q^{f^i}(z_{\ell_j})
    }{
        \mu_{t_{\ell_j}}^\star(\{s_{\ell_j}\})
    }.
\]
Indeed, this follows by evaluating the flow decomposition
on \(\{s_{\ell_j}\}\times\mathfrak B_j\) and dividing by
the corresponding state marginal mass.

The numbers \(\theta_j\), \(j=1,\ldots,D\), are precisely
the nontrivial cumulative thresholds of \(x^\star\) for
the local vertex orderings induced by the flow splitting.
Sorting them in nondecreasing order therefore determines
a corresponding staircase simplex containing \(x^\star\).
Writing the resulting ordered thresholds as
\(
    0=c_0\leq c_1\leq\cdots\leq c_D\leq c_{D+1}=1,
\)
the weights of the associated behavioral mixture are
given by
\(
    \lambda_j=c_{j+1}-c_j,
    \, j=0,\ldots,D.
\)

In particular, the staircase simplex generated by the
flow splitting construction contains \(x^\star\) if and only if
\(
    \theta_1\leq\theta_2\leq\cdots\leq\theta_D.
\)
Indeed, if \(x^\star\) belongs to this simplex with
barycentric coordinates \(\lambda_0,\ldots,\lambda_D\),
then
\(
    \theta_j=\sum_{i=0}^{j-1}\lambda_i
\)
by the construction of the underlying path.
If the thresholds are already in nondecreasing
order, Theorem~\ref{thm:staircase} gives a barycentric
representation of \(x^\star\) in precisely this simplex,
with a compatible tie-breaking order.

Conversely, any prescribed staircase representation of
\(x^\star\) can be used to determine the local action
orderings of a flow-splitting run. Starting from the first
action in each local ordering, whenever an atom belongs
to the set \(G_n\) of minimizers, we select the next
remaining action in its local ordering. The splitting
procedure therefore follows the same local vertex chains.
Their global interleaving, however, is determined by the
minimum flow ratios rather than by the cumulative action
probabilities. Consequently, the staircase simplex
generated by the flow splitting need not coincide with
the one prescribed at the policy level. In fact,
Appendix~\ref{app:numerical-staircase-separation} provides
an example in which no choice of staircase representation
at the policy level can coincide with a staircase
representation generated by the flow splitting.

The preceding correspondence reveals that the fundamental
difference between the two representations lies in
reachability. In general, the behavioral mixing weights alone
do not determine the flow or strategic mixing weights, since the latter
also depend on the state marginals induced by the
deterministic restrictions. Both representations are minimal in order under the
simplicity property. Indeed, any such representation of
\(\pi^\star\) at the policy level or of \(\Gamma^\star\)
at the flow level must account for all \(r_\ell\) supported
actions at each randomized state--time atom \(z_\ell\),
requiring at least \(r_\ell-1\) successive action changes
at that atom. Since consecutive deterministic policies
differ at exactly one state--time pair, the order of
either representation must be at least
\(
    \sum_{\ell=1}^{L}(r_\ell-1)=D.
\)
Thus, although both representations exploit the same
finite-dimensional randomization geometry and attain
the same minimal order, they capture distinct aspects
of the optimal randomization structure: the local action
distributions and the state--action flows generated
through the dynamics, respectively.

\section{Conclusions}

We have developed a convex analytic theory for nonstationary CMDPs with Borel
state and action spaces under the ETR criteria.
The direct treatment of the nonstationary setting is motivated by
the limitations of classical stationary reductions, which, under
our model assumptions, do not in general recover the absorption
or transience properties underlying much of the existing
convex analytic literature. By working with state--action
marginal flows rather than occupation measures, we have been
able to establish the compactness, convexity and extreme-point
properties necessary for the analysis without imposing such
restrictions, while retaining the classical semicontinuity,
compactness and reward-convergence conditions of the general
MDP literature.

Central to our approach is the perturbation theory developed
around extreme feasible flows. By characterizing the propagation
of local kernel perturbations through the nonstationary dynamics
and identifying the space of two-sided perturbation directions
with the direction space of the corresponding minimal face of
the attainable-flow set, we have uncovered a finite-dimensional
geometric structure within an otherwise infinite-dimensional
control problem. In particular, extremality bounds the
dimension of this minimal face by the number of active
constraints.

This geometric restriction has allowed us to establish the atomic
nature of the randomization that suffices for optimality and
extend classical finite-randomization results to the general
nonstationary Borel setting under the ETR criteria. An optimal Markov policy can therefore be chosen to randomize only at
finitely many state--time atoms, with the total number of
supported actions in excess of determinism bounded by the
number of active constraints. This is where the notion of an essential
randomization degree emerges naturally as an intrinsic
property of the induced flow, quantifying this amount of
randomization and determining the dimension of the associated
randomization simplotope. The sufficiency of deterministic
Markov policies in nonatomic models, a purification outcome frequently sought in the literature, is then recovered as
an immediate consequence of this more general structural
characterization.

Beyond extending existing results to this setting, the
geometry developed in this work has led to two complementary
simple optimal representations in terms of deterministic
Markov policies. The first, obtained through the staircase
triangulation of the randomization simplotope, represents
an optimal Markov policy itself as a constant-weight convex combination, which we called behavioral mixture, of adjacent deterministic policies.
To the best of our knowledge, the sufficiency of such
simple policies has not previously been established,
even in the stationary setting. The second, obtained by
adapting the minimum-ratio splitting construction directly
to the nonstationary flow space, extends classical results
on the sufficiency of simple policy mixtures to the present
framework with the ETR criteria. Both representations attain the minimum possible
order under the simplicity property for the policy and
flow they represent, as determined by their common essential
randomization degree or, equivalently, by the dimension of
the corresponding minimal face of the attainable-flow set. Their comparison further reveals how
reachability distinguishes randomization at the policy and
strategic-measure levels, giving rise to potentially
incompatible staircase simplices and different notions of
degeneracy despite their common combinatorial geometry.

The scope of these results also extends beyond fully
observable models. Through the classical belief-state
reduction, the structural characterizations established
in this work yield analogous simple representations in
terms of deterministic belief-state policies for
nonstationary constrained partially observable Markov
decision processes whenever the resulting belief-state
model satisfies our assumptions.

More broadly, the central message of this work is that,
under an appropriate measure-theoretic formulation,
optimal randomization in constrained stochastic control admits
a precise geometric characterization. Even within a
potentially infinite-dimensional decision problem, the
constraints give rise to a low-dimensional coordination
problem among deterministic decisions, whose dimension
is controlled by the number of active constraints rather than by the complexity of the
underlying state and action spaces.
While randomization remains a powerful instrument in
the search for optimal policies, understanding the
structural limits of the randomization that suffices
for optimality provides a new perspective on how this
search can be conducted. By establishing these limits
and characterizing the geometry underlying both levels of meaningful randomization, this work lays the foundations for
new approaches to constrained stochastic control that
exploit the flexibility of randomized policies during exploration and optimization while taking advantage of the intrinsic
geometric structure of optimal solutions.


\acks{This work was supported in part by grants PID2023-153301NA-I00, PID2023-147145NB-I00, RYC2021-033549-I and CEX2021-001195-M funded by MCIN/AEI/10.13039/501100011033. Additional support
was provided through the Joan Or\'o FI Predoctoral
Program of the Department of Research and Universities
of the Generalitat de Catalunya (grant reference:
2026 FI-1 00627), co-financed by the European Social
Fund Plus.}


\newpage

\appendix

\section{The Expected Total Reward Criterion}

\label{app:etr-construction}
In this appendix, we justify the construction of the
expected cumulative reward and ETR functionals introduced
in Subsection~\ref{subsec:total-reward}, together with
their main properties under
Condition~\eqref{eq:general-convergence}.

Fix \(n=0,\ldots,m\). For integers \(0\leq k\leq T<\infty\) and
\(\omega=(s_0,a_0,s_1,a_1,\ldots)\in\Omega\), recall the definition of the
partial cumulative reward
\[
    \overline r_{k,T}^{\,n}(\omega)
    :=
    \left(\sum_{t=k}^{T}r_t^n(S_t,A_t)\right)(\omega)
    =
    \sum_{t=k}^{T}r_t^n(s_t,a_t)\in\R_-,
\]
and its positive and negative accumulations
\(
    \alpha_{k,T}^n(\omega)
    :=
    \sum_{t=k}^{T}\bigl(r_t^n(s_t,a_t)\bigr)^+\in[0,\infty)
\) and 
\(
    \beta_{k,T}^n(\omega)
    :=
    \sum_{t=k}^{T}\bigl(r_t^n(s_t,a_t)\bigr)^-\in[0,\infty],
\)
respectively and stage-wise.
These are extended-real random variables and
\(
    \overline r_{k,T}^{\,n}
    =
    \alpha_{k,T}^n
    -
    \beta_{k,T}^n,
\)
where the right-hand side is well defined because the rewards \(r^n_t\) are bounded above and thus
\(\alpha_{k,T}^n<\infty\). For \(T<k\), set \(\overline r_{k,T}^{\,n}:=0\).

For the infinite tail, set
\(
    \alpha_{k,\infty}^n
    :=
    \sum_{t=k}^{\infty}
    \bigl(r_t^n(S_t,A_t)\bigr)^+
    \text{ and }
    \beta_{k,\infty}^n
    :=
    \sum_{t=k}^{\infty}
    \bigl(r_t^n(S_t,A_t)\bigr)^-.
\)
Both are \([0,\infty]\)-valued random variables, being monotone
limits of their finite partial sums.

In order for the cumulative rewards and their expectation to be well defined in the extended-real sense when the time horizon \(T\) is infinite, we imposed the following General Convergence condition:
\begin{equation}
\tag{GC}
    \mathbb E^\pi
    \left[
        \alpha_{0,\infty}^n
    \right]
    <\infty,
    \qquad
    \forall \pi\in\Pi.
\end{equation}
Since a nonnegative random variable with finite expectation is finite
almost surely, condition~\eqref{eq:general-convergence} implies that
\(
    \alpha_{k,\infty}^n<\infty
    \
    P^\pi\text{-a.s.}
\)
for every \(k\in\N_0\) and \(\pi\in\Pi\).

Let
\(
    B_k^n
    :=
    \left\{
        \omega\in\Omega:
        \alpha_{k,\infty}^n(\omega)<\infty
    \right\}.
\)
Then \(B_k^n\) is measurable and
\(P^\pi(B_k^n)=1\) for every policy \(\pi\). We may now define on the whole
trajectory space
\[
    \overline r_{k,\infty}^{\,n}
    :=
    \begin{cases}
        \alpha_{k,\infty}^n
        -
        \beta_{k,\infty}^n,
        & \omega\in B_k^n,\\[1mm]
        0,
        & \omega\in \Omega \setminus B_k^n.
    \end{cases}
\]
Thus
\(
    \overline r_{k,\infty}^{\,n}:
    \Omega\longrightarrow\R_{-}
\)
is an extended-real random variable, independent of
the policy, and
\(
    \overline r_{k,T}^{\,n}
    \longrightarrow
    \overline r_{k,\infty}^{\,n}
    \
    P^\pi\text{-a.s.}
\)
for every \(\pi\) as \(T \longrightarrow \infty\). Indeed, on \(B_k^n\),
\(\alpha_{k,T}^n\) converges to a finite limit, whereas
\(\beta_{k,T}^n\) increases to a value in
\([0,\infty]\). Hence their difference converges in
\(\R_{-}\).

Fix \(k\in\N_0\) and \(T\) such that
\(k\leq T \leq \infty\). For a given \(P\in\mathcal D\), since \(P=P^\pi\) for some \(\pi\in\Pi\), we can define
\[
    \widehat R_{k,T}^n(P)
    :=
    \int_\Omega
        \overline r_{k,T}^{\,n}\,P(d\omega),
    \qquad
    \overline R_{k,T}^{\,n}(\pi)
    :=
    \widehat R_{k,T}^n(P^\pi)
    =
    \mathbb E^\pi
    \left[
        \overline r_{k,T}^{\,n}
    \right].
\]
For these functionals to be well defined, we need \(\overline r_{k,T}^{\,n}\) to be quasi-integrable. That is, either \(\mathbb E^\pi
    \left[
        \overline r_{k,T}^{\,n,+}
    \right] < \infty\) or \(\mathbb E^\pi
    \left[
        \overline r_{k,T}^{\,n,-}
    \right] < \infty\),
where \(\overline r_{k,T}^{\,n,+}:=\left(\overline r_{k,T}^{\,n}\right)^+\) and \(\overline r_{k,T}^{\,n,-}:=\left(\overline r_{k,T}^{\,n}\right)^-\). In that case, \(\mathbb E^\pi
    \left[
        \overline r_{k,T}^{\,n}
    \right] = \mathbb E^\pi
    \left[
        \overline r_{k,T}^{\,n,+}
    \right] - \mathbb E^\pi
    \left[
        \overline r_{k,T}^{\,n,-}
    \right]\).

By the Monotone Convergence Theorem \citep[Theorem~1.26]{rudin:87} and the General Convergence condition,
\[
    \sum_{t=k}^{\infty} \mathbb E^\pi \left[ r_t^{n,+} \right]
    =
    \mathbb E^\pi \left[ \alpha_{k,\infty}^n \right] 
    \leq
    \mathbb E^\pi \left[ \alpha_{0,\infty}^n \right] 
    <\infty.
\]

The rest of the construction is already covered in
\citet[Appendix~2, Theorem~A3]{hindererFoundationsNonstationaryDynamic1970}. Hinderer's implication (iv) gives us, for either a finite or infinite time horizon \(T\),
\[
    \mathbb E^\pi \left[ \overline r_{k,T}^{\,n, +} \right] \leq
    \sum_{t=k}^{T} \mathbb E^\pi \left[ r_t^{n,+} \right]
    =
    \mathbb E^\pi \left[ \alpha_{k,T}^n \right] 
    \leq
    \mathbb E^\pi \left[ \alpha_{0,\infty}^n \right] 
    <\infty.
\]
Thus \(\overline r_{k,T}^{\,n}\) is quasi-integrable, \(\widehat R_{k,T}^n\) and \(\overline R_{k,T}^{\,n}\) being therefore well defined. Moreover, Hinderer's implications (i) and (iii) trivially yield the following equation:
\[
    \mathbb E^\pi
    \left[
        \overline r_{k,T}^{\,n}
    \right]
    =
    \sum_{t=k}^{T}
    \mathbb E^\pi
    \left[
        r_t^n
    \right]
    =
    \sum_{t=k}^{T}
    \mathbb E^\pi
    \left[
        r_t^{n,+}
    \right]
    -
    \sum_{t=k}^{T}
    \mathbb E^\pi
    \left[
        r_t^{n,-}
    \right] = \mathbb E^\pi \left[ \alpha_{k,T}^n \right] - \mathbb E^\pi \left[ \beta_{k,T}^n \right].
\]

Therefore,
\(
    \widehat R_{k,T}^n:
    \mathcal D\longrightarrow\R_-
\)
is affine in the extended-real sense since it is the difference
of two nonnegative linear integral functionals. In particular, \(\widehat R_{k,\infty}^n(P)
    =
    \lim_{T\to\infty}
    \widehat R_{k,T}^n(P)\) 
and
\(\overline R_{k,\infty}^{\,n}(\pi)
    =
    \lim_{T\to\infty}
    \overline R_{k,T}^{\,n}(\pi).\)

We can now equivalently express the preceding cumulative rewards in terms of the state--action marginal flows. For a given \(P=P^\pi \in \mathcal D\), recall that \(
    \gamma_t^P
    =
    (S_t,A_t)_\# P,
    \ \forall t\in\mathbb N_0.
\)
Hence, by the change-of-variable formula for pushforward measures
\citep[Theorem~3.6.1]{bogachev:07}, every measurable function \(g\) that is integrable with respect to \(\gamma_t^P\) satisfies
\[
    \int_{\mathsf S_t\times\mathsf A_t}
        g(s,a)\,\gamma_t^P(ds,da)
    =
    \int_{\Omega}
        g(S_t,A_t)\,P(d\omega).
\]
In particular, condition \eqref{eq:general-convergence}  implies that \(r_t^{n,+}\) is integrable for every \(t\), and therefore
\[
    \int_{K_t}
        r_t^{n,+}(s,a)\,\gamma_t^P(ds,da)
    =
    \mathbb E^{\pi}
    \left[
        r_t^{n,+}(S_t,A_t)
    \right]<\infty.
\]
For the negative part, which need not be integrable, applying the same identity to the bounded truncations
\(
r_t^{n,-}\wedge j:=\min\{r_t^{n,-},j\}
\)
and then using monotone convergence yields
\[
    \int_{K_t}
        r_t^{n,-}(s,a)\,\gamma_t^P(ds,da)
    =
    \mathbb E^{\pi}
    \left[
        r_t^{n,-}(S_t,A_t)
    \right]
    \in[0,\infty].
\]

Accordingly, for an attainable flow
\(
\Gamma=(\gamma_t)_{t\in\N_0}\in\Lambda
\)
we can define
\[
    R_{k,T}^n(\Gamma)
    :=
    \sum_{t=k}^{T}
        \int_{K_t} r_t^{n,+}\,d\gamma_t
    -
    \sum_{t=k}^{T}
        \int_{K_t} r_t^{n,-}\,d\gamma_t .
\]
This extended-real difference is well defined. Indeed, if
\(
\Gamma=\Gamma^P
\)
for some \(P=P^\pi \in \mathcal D\), then it is immediate, from the preceding identities and condition \eqref{eq:general-convergence}, to see that
\[
    \sum_{t=k}^{T}
        \int_{K_t}r_t^{n,+}\,d\gamma_t
    =
    \sum_{t=k}^{T}
        \mathbb E^\pi
        \left[
            r_t^{n,+}(S_t,A_t)
        \right]
    =
    \mathbb E^\pi
    \left[
        \alpha_{k,T}^n
    \right]
    <\infty.
\]
Consequently,
\(
    R_{k,T}^n(\Gamma)\in\mathbb R_-
\)
for every \(\Gamma\in\Lambda\).

Furthermore, let
\(
    \Phi:
    \mathcal D
    \longrightarrow
    \prod_{t\in\N_0}
    \mathcal P(\mathsf S_t\times\mathsf A_t),
\) defined as 
\(
    \Phi(P)
    :=
    \Gamma^P,
\)
denote the projection from the space of strategic measures to the space of state--action marginal flows so that \(\Phi(\mathcal D) = \Lambda\). Since we proved that
\(
    \widehat R_{k,T}^n(P)
    =
    \mathbb E^\pi
    \left[
        \alpha_{k,T}^n
    \right]
    -
    \mathbb E^\pi
    \left[
        \beta_{k,T}^n
    \right]
\)
for every
\(P=P^\pi\in\mathcal D\),
it follows that
\[
        \widehat R_{k,T}^n
        =
        R_{k,T}^n\circ\Phi,
        \qquad
        0\leq k\leq T\leq\infty,
\]

Hence the expected reward over any finite or infinite tail depends on a strategic measure only through its sequence of state--action marginals. To prove that \(R_{k,T}^n\) is affine in the extended-real sense, let
\(\Gamma_1,\Gamma_2\in\Lambda\), choose
\(P_1,P_2\in\mathcal D\) with
\(\Phi(P_j)=\Gamma_j\), and let \(0<\lambda<1\). Since \(\Phi\) is trivially
affine,
\(
    \Phi\bigl(\lambda P_1+(1-\lambda)P_2\bigr)
    =
    \lambda\Gamma_1+(1-\lambda)\Gamma_2.
\)
Therefore
\[
    R_{k,T}^n\bigl(
        \lambda\Gamma_1+(1-\lambda)\Gamma_2
    \bigr)
    =
    \widehat R_{k,T}^n
    \bigl(
        \lambda P_1+(1-\lambda)P_2
    \bigr)
    =
    \lambda R_{k,T}^n(\Gamma_1)
    +(1-\lambda)R_{k,T}^n(\Gamma_2).
\]

In particular, the Expected Total Reward criteria are well defined as
\[
    \overline R^{\,n}
    :=
    \overline R_{0,\infty}^{\,n},
    \quad
    \widehat R^n := \widehat R_{0,\infty}^n,
    \quad
    R^n := R_{0,\infty}^n,
\]
where the same \(n\)-th objective is formulated in \(\Pi\), \(\mathcal D\) or \(\Lambda\), respectively. Condition~\eqref{eq:general-convergence} does already imply uniform boundedness of the positive part of the ETRs. Namely, 
\(
    \sup_{\pi\in\Pi}\overline R^{\,n,+}(\pi)<\infty,
\)
where \(\overline R^{\,n,+}(\pi)
    :=
    \E^\pi\left[
        (\overline r_{0,\infty}^{\,n})^+
    \right].\)
The proof is brief and an analogue of the classical argument of \citet[Theorem~2.3]{walStochasticDynamicProgramming1984}. 

Indeed, suppose otherwise. Then there exists a sequence
\(\{\pi^k\}_{k\in \N}\subset\Pi\) such that
\(
    \overline R^{\,n,+}(\pi^k)\geq 2^k,
    \, \forall k\in \N.
\)
Let \(P^k:=P^{\pi^k}\in\mathcal D\) and consider the probability measure defined on \(\mathcal D\) as
\(
    \xi
    :=
    \sum_{k=1}^{\infty}2^{-k}\delta_{P^k}.
\)
By the barycentric closure of the set of strategic measures established in Subsection \ref{subsec:model}, its barycenter
\[
    P_\xi(E)
    :=
    \int_{\mathcal D}P(E)\,\xi(dP)
    =
    \sum_{k=1}^{\infty}2^{-k}P^k(E),
    \qquad \forall E\in\mathcal F,
\]
belongs to \(\mathcal D\) and hence \(P_\xi=P^\pi\) for some \(\pi\in\Pi\).

We next extend the preceding identity from measurable sets to nonnegative
measurable functions. If
\(
g=\sum_{j=1}^J a_j\mathbf 1_{E_j},
a_j\geq0,
\)
then
\[
\int_\Omega g\,dP_\xi
=
\sum_{j=1}^J a_jP_\xi(E_j)
=
\sum_{j=1}^J a_j
\sum_{k=1}^{\infty}2^{-k}P^k(E_j)
\
=
\sum_{k=1}^{\infty}2^{-k}
\int_\Omega g\,dP^k.
\]
Now let \(g:\Omega\to[0,\infty]\) be measurable and choose nonnegative
simple functions \(g_\ell\uparrow g\). By the Monotone Convergence Theorem,
\[
\int_\Omega g_\ell\,dP_\xi
\uparrow
\int_\Omega g\,dP_\xi \quad \text{and} \quad
\int_\Omega g_\ell\,dP^k
\uparrow
\int_\Omega g\,dP^k, \,\forall k\in\N.
\]
That is, defining
\(
h_\ell(k)
:=
\int_\Omega g_\ell\,dP^k,
\)
we have \(h_\ell(k)\uparrow h(k)\), where
\(
h(k):=\int_\Omega g\,dP^k.
\)
Applying monotone convergence once more to the discrete
probability measure on \(\mathbb N\) assigning mass \(2^{-k}\) to \(k\) and the fact that the functions \(g_\ell\) are nonnegative simple functions
for which we proved the desired identity, we have that
\[
\int_\Omega g\,dP_\xi
=
\lim_{\ell\to\infty}
\sum_{k=1}^{\infty}2^{-k}h_\ell(k) =
\sum_{k=1}^{\infty}2^{-k}h(k) =
\sum_{k=1}^{\infty}2^{-k}
\int_\Omega g\,dP^k
\]
for every nonnegative measurable \(g\). 
Taking
\(
g=\overline r_{0,\infty}^{\,n,+}
\)
therefore yields
\[
\overline R^{\,n,+}(\pi)
=
\sum_{k=1}^{\infty}
2^{-k}\overline R^{\,n,+}(\pi^k)
\geq
\sum_{k=1}^{\infty}1
=
+\infty,
\]
which we proved to be false for any policy given Condition~\eqref{eq:general-convergence}, arriving at a contradiction.

Consequently, since
\(
    \overline R^{\,n}
    =
    \overline R^{\,n,+}-\overline R^{\,n,-}
    \leq
    \overline R^{\,n,+},
\)
we also have
\[
    \sup_{\Gamma\in\Lambda}R^n(\Gamma)
    =
    \sup_{P\in\mathcal D}\widehat R^n(P)
    =
    \sup_{\pi\in\Pi}\overline R^{\,n}(\pi)
    \leq
    \sup_{\pi\in\Pi}\overline R^{\,n,+}(\pi)
    <\infty.
\]

\section{The \(w\)-, \(s\)-, \(ws\)- and \(ws^\infty\)- Topologies}
\label{app:topologies}

Recall that, by convention, every standard Borel space \(X\) is regarded
as a Borel subset of a Polish space, endowed with the induced metrizable
topology and its corresponding Borel \(\sigma\)-algebra. We write
\(C_b(X)\) for the bounded continuous real-valued functions on \(X\) and
\(B_b(X)\) for the bounded Borel measurable real-valued functions on \(X\).

The \(w\)-topology on \(\mathcal P(X)\) is the ordinary weak topology,
namely the coarsest topology rendering
\(\mu\mapsto\int_X f\,d\mu\) continuous for every \(f\in C_b(X)\).
Thus \(\mu_\alpha\to\mu\) in the \(w\)-topology, also denoted by
\(\mu_\alpha\Rightarrow\mu\), if and only if
\(\int f\,d\mu_\alpha\to\int f\,d\mu\) for every \(f\in C_b(X)\).

The \(s\)-topology on \(\mathcal P(X)\) is the topology of setwise
convergence, namely the coarsest topology rendering
\(\mu\mapsto\int_X f\,d\mu\) continuous for every \(f\in B_b(X)\).
Equivalently, \(\mu_\alpha\to\mu\) in the \(s\)-topology if and only if
\(\mu_\alpha(B)\to\mu(B)\) for every \(B\in\mathcal B(X)\). Since
\(C_b(X)\subseteq B_b(X)\), the \(s\)-topology is in general finer than
the \(w\)-topology.

For standard Borel spaces \(S\) and \(A\), let
\(\mathcal Q(S\times A)\) denote the class of bounded Borel measurable
functions \(f:S\times A\to\mathbb R\) such that
\(a\mapsto f(s,a)\) is continuous for every fixed \(s\in S\).
Following \citet[Section~3]{schal:75}, the \(ws\)-topology, or
\emph{weak-strong topology}, on \(\mathcal P(S\times A)\) is the
coarsest topology rendering \(\mu\mapsto\int f\,d\mu\) continuous for
every \(f\in\mathcal Q(S\times A)\). Thus the state coordinate is treated
measurably, whereas the action coordinate is treated continuously.
Equivalently, it is generated by the maps
\(\mu\mapsto\int_{B\times A}c(a)\,\mu(ds,da)\), where
\(B\in\mathcal B(S)\) and \(c\in C_b(A)\).

The corresponding topology on \(\mathcal P(\Omega)\)
is Sch\"al's \(ws^\infty\)-topology. It is generated by the integral functionals associated with bounded Borel
measurable cylinder functions which, for fixed state
coordinates, are continuous in their action coordinates.

\section{Classical Regimes, Absorption and Stationary Reductions}
\label{app:transformation}

In this appendix, we relate Conditions~\eqref{eq:general-convergence}
and~\ref{cond:C} to the classical total-reward regimes and to the
absorption assumptions used in the stationary convex analytic
literature. We then examine several standard stationary reductions and
show why, under our hypotheses alone, these transformations do not in
general yield an absorbing stationary model with bounded-above
one-stage rewards while preserving the original stagewise performance
criteria.

\subsection{Classical Regimes and Reward-Convergence Conditions}

To situate our convergence assumptions within the classical
MDP regimes, consider the stronger
positive-tail condition discussed in
\citet[Section~2]{schalConditionsOptimalityDynamic1975},
originally introduced by
\citet{hindererFoundationsNonstationaryDynamic1970}:
\begin{equation}
\tag{$C^+$}
\label{eq:positive-tail-convergence}
    \sup_{\pi\in\Pi}\E^\pi[\alpha_{N+1,\infty}^n]
    \longrightarrow 0
    \quad\text{as }N\to\infty,
    \qquad \forall n=0,\ldots,m.
\end{equation}
Following the former discussion and under our stagewise reward uniform upper-boundedness assumption,
Condition~\eqref{eq:positive-tail-convergence} implies both
Conditions~\eqref{eq:general-convergence} and~\ref{cond:C},
coinciding with the latter in the case of nonnegative rewards.

A particularly convenient sufficient condition for
\eqref{eq:positive-tail-convergence} is that the rewards
are \emph{essentially negative}, i.e., for each criterion
\(n\), there exists a deterministic summable upper envelope
\[
    r_t^n(s,a)\leq c_t^n,
    \qquad c_t^n\geq0,
    \qquad \sum_{t=0}^{\infty}c_t^n<\infty.
\]
This setting encompasses the negative, discounted
(with uniformly bounded-above undiscounted rewards)
and finite-horizon regimes. Moreover, such criteria
can be reduced to the negative case by subtracting
\(c_t^n\) from the corresponding one-stage rewards
and adjusting the constraint thresholds accordingly;
see \citet[Condition~5.3 and Corollary~5.1]{FeinbergNonatomicTotalRewards2002}.

Our framework does not require either the existence of
a summable upper envelope or the stronger condition
\eqref{eq:positive-tail-convergence}. In particular,
Condition~\ref{cond:C} allows for cancellations between
positive and negative reward contributions, rather than
requiring uniform convergence of the positive reward
tails themselves. To illustrate this,
consider a model in which an initial action selects
\(j\in\N\), generating \(j\) consecutive reward pairs
\((1/j,-1/j)\) from time \(2j\) onward, with zero
rewards otherwise. The total positive reward is one,
so Condition~\eqref{eq:general-convergence} holds.
Moreover,
\[
    0\leq z_N^n
    \leq \sup_{j:\,4j-1>N}\frac1j
    \longrightarrow0,
    \qquad
    \sup_{\pi\in\Pi}
    \E^\pi[\alpha_{N+1,\infty}^n]=1.
\]
This example can also be realized under
Condition~\ref{cond:W} by encoding the initial choice
in the compact action space
\(\{0\}\cup\{1/j:j\in\N\}\), retaining the chosen
value as the state and assigning identically zero
rewards to the initial action zero. At each fixed time,
the reward is nonzero at only finitely many isolated
states and is therefore continuous.

Thus, Conditions~\eqref{eq:general-convergence}
and~\ref{cond:C} provide a common framework encompassing
the classical reward-convergence regimes while allowing more general
signed reward structures. As discussed next, this
generality is particularly relevant when examining their
relationship with absorption and the possibility of
stationary reductions. In particular, let us now compare the preceding reward-convergence conditions with the
occupation-time assumptions used in the stationary absorbing
literature. 

Consider a stationary MDP with state space
\(X\sqcup\{\partial\}\), where \(\partial\) is an absorbing state with
a singleton admissible action set and zero rewards for all criteria.
For a fixed initial distribution, write
\(
    T_\partial:=\inf\{t\in\N_0:S_t=\partial\}
\),
with the convention \(\inf\varnothing=+\infty\). We say that the model is absorbing if
\(
    \sup_{\pi\in\Pi}\E^\pi[T_\partial]<\infty
\)
and uniformly absorbing if, in addition,
\(
\label{eq:uniform-absorption}
    \sup_{\pi\in\Pi}\E^\pi
    \left[\sum_{t=N}^{\infty}\mathbf 1_{\{t<T_\partial\}}\right]
    \longrightarrow0
    \text{ as } N\to\infty.
\)
Thus absorption bounds the expected lifetime uniformly over policies,
whereas uniform absorption also controls the tails of this lifetime.
These are distinct requirements; see
\citet[Example~3.13]{feinbergSufficiencyDeterministicPolicies2019}.

Suppose that the stationary reward \(r^n\) is bounded above,
\(c^{n,+}:=\sup_{(s,a)}(r^n(s,a))^+<\infty\), where the last supremum is
restricted to admissible state--action pairs. Since rewards vanish
at \(\partial\), we have that
\(
    \E^\pi[\alpha_{0,\infty}^n]
    \leq c^{n,+}\E^\pi[T_\partial].
\)
In particular, absorption implies
Condition~\eqref{eq:general-convergence}. If the model is uniformly
absorbing, then additionally
\[
    \sup_{\pi\in\Pi}\E^\pi[\alpha_{N+1,\infty}^n]
    \leq c^{n,+}\sup_{\pi\in\Pi}\E^\pi
    \left[\sum_{t=N+1}^{\infty}\mathbf 1_{\{t<T_\partial\}}\right]
    \longrightarrow0.
\]
Consequently, for bounded-above rewards,
\[
\begin{aligned}
    \text{Absorption}
    &\quad\Longrightarrow\quad \text{(GC)}, \qquad
    \text{Uniform absorption}
    &\quad\Longrightarrow\quad (C^+)
    \quad\Longrightarrow\quad \text{(GC) and (C)}.
\end{aligned}
\]
Absorption alone does not ensure Condition~\ref{cond:C}, as one can see revisiting the
counterexample in \citet[Example~6.8]{feinbergTotalRewardCriteria2002}.
The converse implications do not hold: for example, an infinite-lifetime
process with identically zero rewards satisfies both of our convergence
conditions. More generally, these conditions control rewards rather
than the expected occupation time of the process. We next examine
whether the latter can nevertheless be made finite by a suitable
stationary reduction.

\subsection{Stationary Reductions and Their Limitations}

\paragraph{Time augmentation.}
Following \citet[Section~8]{schalConditionsOptimalityDynamic1975},
we may embed the nonstationary model into a stationary one with
state and action spaces
\[
    \widehat{\mathsf S}:=\bigsqcup_{t\in\N_0}
    (\{t\}\times\mathsf S_t),
    \qquad
    \widehat{\mathsf A}:=\bigsqcup_{t\in\N_0}
    (\{t\}\times\mathsf A_t).
\]
At state \((t,s)\), the admissible actions are
\(\{t\}\times\Psi_t(s)\). The initial distribution is the image of
\(p_{\mathrm{init}}\) under \(s\mapsto(0,s)\), and the stationary
transition kernel and reward functions are given by
\[
    \widehat p(\{t+1\}\times B\mid(t,s),(t,a))
    =p_t(B\mid s,a),
    \qquad
    \widehat r^n((t,s),(t,a))=r_t^n(s,a),
\]
for \(B\in\mathcal B(\mathsf S_{t+1})\).
The admissible policies correspond to those of the original model
on the reachable histories, with stationary (respectively,
deterministic stationary) policies corresponding to Markov
(respectively, deterministic Markov) policies. All stagewise
performance criteria are preserved.

Time augmentation alone does not provide absorption. Indeed, the
augmented process visits a new time layer at every epoch, so its
undiscounted occupation measure is
\[
    M^\pi:=\sum_{t=0}^{\infty}(\iota_t)_\#\gamma_t^\pi,
    \qquad
    \iota_t(s,a):=((t,s),(t,a)),
\]
where \((\iota_t)_\#\gamma_t^\pi\) denotes the image measure under
\(\iota_t\). Each layer has unit mass, and hence \(M^\pi\) is
\(\sigma\)-finite but has infinite total mass. Although individual
augmented states are visited at most once, this does not imply
finite total occupation time.
In contrast to finite occupation measures, the state--action marginal
flow \(\Gamma^\pi\) retains these layers as a sequence of probability
measures, which is precisely the strength of the representation used in our analysis.

\paragraph{The Hoffman--Veinott transformation.}
A different route to a discounted stationary model is the
Hoffman--Veinott positive-similarity transformation, as developed in
\citet{FeinbergHuang2019,FeinbergHuang2018}. The total-cost reduction
requires, in particular, a weighted finite-potential condition: there
must exist a finite-valued function \(V\geq1\) and \(L<\infty\) such
that
\(
    \sum_{j=0}^{\infty}Q_\varphi^jV(x)\leq LV(x)
\)
for every initial state \(x\) and deterministic stationary policy
\(\varphi\), where \(Q_\varphi\) denotes the induced transition
operator on the original, noncemetery state space. Additional
regularity and weighted reward (or cost) bounds are imposed in
these reduction results.

Under the corresponding hypotheses, a positive function \(v\) with
\(V\leq v\leq LV\) can be used to divide the one-stage criteria by
\(v(x)\) and rescale the transition kernel by
\(v(y)/(\widetilde\beta v(x))\), for a suitable discount factor
\(\widetilde\beta\in(0,1)\), assigning the remaining probability mass
to an additional absorbing state. The original and transformed
performance functions are related through the corresponding positive
scaling at the initial state.

The finite-potential condition, however, cannot hold for
the model obtained by bare time augmentation, since no
probability mass leaves the augmented state space.
Indeed, its induced transition operator satisfies
\(
    \widehat Q_\varphi^j\mathbf 1(x)=1
\)
for every \(j\in\N_0\). Consequently, for any \(V\geq1\),
\(
    \sum_{j=0}^{\infty}\widehat Q_\varphi^jV(x)
    =+\infty.
\)
Thus, the Hoffman--Veinott transformation is not directly
applicable to the time-augmented model.

\paragraph{Artificial killing.}
Another possibility is to introduce a cemetery state explicitly.
The interpretation of discounting as random killing is discussed by
\citet{Shwartz2001}; for a state--action dependent version, see
\citet[Section~5.2]{JassoFuentesPrietoRumeau2024}. In our setting,
a policy-independent time-dependent killing mechanism can be defined
using a sequence \(1=q_0\geq q_1\geq\cdots>0\), where \(q_t\) is
the probability of remaining unabsorbed at time \(t\). Let
\(\rho_t:=q_{t+1}/q_t\). Suppressing the time tag of the action,
the killed transition kernel is given by
\[
    p^{(1)}(\{t+1\}\times B\mid(t,s),a)
    =\rho_t p_t(B\mid s,a),
    \qquad
    p^{(1)}(\{\partial\}\mid(t,s),a)=1-\rho_t.
\]
The cemetery state is absorbing and carries zero rewards. Because the
killing mechanism is independent of the policy,
\(P_{(1)}^\pi(T_\partial>t)=q_t\) for every corresponding policy.
In particular,
\(
    \sum_{t=0}^{\infty}q_t<\infty
\)
ensures uniform absorption, since the expected remaining lifetime at
time \(N\), uniformly over policies, is \(\sum_{t=N}^{\infty}q_t\).

To preserve the original undiscounted reward criteria, we compensate
for the lost probability mass by defining, at noncemetery states,
\(
    r_{(1)}^n((t,s),a):=\frac{r_t^n(s,a)}{q_t}.
\)
Indeed, the law of each original finite history, restricted to
survival until time \(t\), is multiplied by \(q_t\). Consequently,
\[
    \E_{(1)}^\pi
    \left[\mathbf 1_{\{t<T_\partial\}}
    r_{(1)}^n((t,S_t),A_t)\right]
    =\E^\pi[r_t^n(S_t,A_t)],
\]
where the integrand on the left is defined as zero after absorption.
The same identities hold for the positive and negative reward parts,
so the ETR criteria are preserved under
Condition~\eqref{eq:general-convergence}. However, summability of
\((q_t)\) forces \(q_t\to0\), and the compensated rewards need no
longer be uniformly bounded above over the augmented state--action
space. A sufficient condition for this bound to survive is the
existence of such a summable survival sequence dominating the positive
stagewise reward bounds up to a constant. For example, with
\(q_t=\beta^t\), a discounted criterion with uniformly bounded-above
undiscounted rewards admits precisely this reduction.

\paragraph{Weighted-norm transformations.}
The loss of reward boundedness might suggest applying a further
weighted-norm transformation to the killed model. For real-valued
rewards, the construction in
\citet[Section~10]{feinbergSufficiencyDeterministicPolicies2019}
assumes a positive finite-valued measurable function \(\omega\) on
the noncemetery state space \(X\) satisfying
\[
    \sup_{(x,a)}\frac{1}{\omega(x)}
    \int_X\omega(y)p^{(1)}(dy\mid x,a)\leq1,
    \quad
    L_\omega:=\int_X\omega\,dp_{\mathrm{init}}^{(1)}<\infty,
    \quad
    \sup_{(x,a)}\frac{|r_{(1)}^n(x,a)|}{\omega(x)}<\infty,
\]
for each \(n=0,\ldots,m,\) where the suprema are taken over admissible pairs on \(X\), and the
initial distribution is concentrated on \(X\). The transformed model
is defined on \(X\) by
\[
    p^{(2)}(dy\mid x,a)
    =\frac{\omega(y)}{\omega(x)}p^{(1)}(dy\mid x,a),
    \qquad
    p_{\mathrm{init}}^{(2)}(dx)
    =\frac{\omega(x)}{L_\omega}p_{\mathrm{init}}^{(1)}(dx),
\]
with the remaining transition mass assigned to \(\partial\) and
\(
    r_{(2)}^n(x,a)=\frac{L_\omega}{\omega(x)}r_{(1)}^n(x,a).
\)

This preserves the stagewise expected rewards of the corresponding
policies and makes the one-stage rewards bounded. Crucially,
the first and third inequalities from above do not
ensure uniform absorption of the new model: the sufficiency result
in \citet[Corollary~10.1]{feinbergSufficiencyDeterministicPolicies2019}
requires uniform absorption of the transformed kernel as a separate
hypothesis.
The following counterexample shows that this additional requirement
cannot in general be recovered from our convergence assumptions,
even by composing artificial killing and weighted-norm transformations.

\subsection{An Obstruction to Bounded-Reward Absorbing Reductions}

We now show that the limitations of the preceding
transformations are not specific to a particular choice
of survival probabilities or weight function. To this end,
we consider reductions that preserve the temporal decision
structure and every expected stage-reward contribution.
More precisely, we require that whenever two original
policies agree before time \(t\), their transformed
counterparts also agree before time \(t\). This requirement
is satisfied by the policy correspondences in the
transformations discussed above.

We claim that there exists a nonstationary MDP with
uniformly bounded rewards satisfying
Conditions~\eqref{eq:general-convergence}, \ref{cond:W},
\ref{cond:S}, \ref{cond:C} and~\ref{cond:F} for which
no such reduction yields an absorbing MDP with uniformly
bounded-above one-stage rewards. In particular, composing
time augmentation, artificial killing with local reward
compensation and weighted-norm transformations does not
in general yield such a model.

Let \((b_t)_{t\in\N_0}\) be any positive sequence such that
\(
    b_t\longrightarrow0,
    \, \sum_{t=0}^{\infty}b_t=+\infty,
\)
for instance \(b_t=1/(t+1)\). Consider the two-state model with
\(\mathsf S_t=\{s,d\}\) at every time and initial distribution
\(p_{\mathrm{init}}=\delta_s\). At \(s\), the action
\(\mathsf{wait}\) yields zero reward and leaves the state unchanged,
whereas \(\mathsf{collect}\) yields reward
\(r_t^0(s,\mathsf{collect})=b_t\) and moves the process permanently
to the zero-reward state \(d\). All other rewards are zero. The
constraint set may be taken to be empty or arbitrary vacuous
constraints may be added.

All state and action spaces are finite with the discrete topology,
so Conditions~\ref{cond:W} and~\ref{cond:S} hold. Every trajectory
collects at most once and \(\sup_t b_t<\infty\), which immediately gives 
\(
    \sup_{\pi\in\Pi}\E^\pi[\alpha_{0,\infty}^0]
    \leq\sup_{t\in\N_0} b_t<\infty.
\)
In particular, Condition~\eqref{eq:general-convergence} holds.
Moreover, since any reward \(b_t\) can be obtained by waiting until
epoch \(t\) and then collecting, we have
\(
    z_N^0=\sup_{t>N}b_t\longrightarrow0.
\)
Thus Condition~\ref{cond:C} holds. In fact, so does the stronger
positive-tail condition \eqref{eq:positive-tail-convergence}. The always-wait policy is feasible with
ETR zero, so Condition~\ref{cond:F} also holds.

For \(t\in\N_0\), denote by \(\pi^{(t)}\) the deterministic Markov
policy that waits until epoch \(t\) and then collects and by
\(\pi^{(\infty)}\) the policy that always waits. Suppose that a
reduction satisfying the stated requirements exists, with transformed
reward \(\widetilde r^0\) bounded above by \(C<\infty\) and a
zero-reward absorbing state \(\partial\). Let \(\widetilde\pi^{(t)}\)
and \(\widetilde\pi^{(\infty)}\) be the corresponding policies.
Since the original policies agree before time \(t\), their
transformed counterparts induce the same state distribution at that
time. In particular, writing \(\widetilde P\) for the transformed
strategic measures,
\(
    \widetilde P^{\widetilde\pi^{(t)}}(T_\partial>t)
    =\widetilde P^{\widetilde\pi^{(\infty)}}(T_\partial>t).
\)
Stagewise preservation and boundedness of the transformed rewards give
\(
    b_t
    =\widetilde\E^{\widetilde\pi^{(t)}}
       [\widetilde r^0(S_t,A_t)]
    \leq C\,\widetilde P^{\widetilde\pi^{(t)}}(T_\partial>t)
     = C\,\widetilde P^{\widetilde\pi^{(\infty)}}(T_\partial>t).
\)
Here \(C>0\) necessarily, since \(b_t>0\). Consequently,
\[
    \widetilde\E^{\widetilde\pi^{(\infty)}}[T_\partial]
    =\sum_{t=0}^{\infty}
        \widetilde P^{\widetilde\pi^{(\infty)}}(T_\partial>t)
    \geq\frac1C\sum_{t=0}^{\infty}b_t=+\infty.
\]
This contradicts absorption and hence also uniform absorption.
The particular transformations mentioned in the statement preserve
expected stage rewards and retain the original decision rules on
surviving histories, so they fall within the scope of the preceding
argument.

The obstruction is also transparent in the composition
of the killing and weighted-norm transformations.
Setting \(u_t:=q_t\omega(t,s)\), the weighted transition
inequality implies \(u_{t+1}\leq u_t\) along the
always-wait policy. 
The final collect reward and
survival probability are
\[
    r_{(2)}^0((t,s),\mathsf{collect})
    =
    \frac{b_tu_0}{u_t},
    \qquad
    P_{(2)}^{\pi^{(\infty)}}(T_\partial>t)
    =
    \frac{u_t}{u_0},
\]
respectively. Boundedness of the former by \(C\) implies
\(u_t/u_0\geq b_t/C\), making the expected lifetime
infinite. Thus, recovering reward boundedness through
the second transformation necessarily undoes enough
of the artificial killing to destroy absorption.

The example isolates the distinction between reward
convergence and occupation-time convergence.
While Conditions~\eqref{eq:general-convergence}
and~\ref{cond:C} control the rewards actually collected
along trajectories and their expected tails, they do
not require summability of the rewards available at
different future epochs. A stagewise reward-preserving
absorbing reduction with bounded-above rewards, however,
would require a summable amount of surviving occupation
mass to dominate these rewards.

The previous result does not rule out the existence, as far as we know, of
reductions that change the temporal decision structure or redistribute
rewards across time while preserving only total performance vectors.
It does establish that the standard reductions examined above do not
in general recover the bounded-reward absorbing or uniformly absorbing
frameworks used in the stationary literature under our hypotheses. In particular,
time augmentation yields a stationary formulation but not finite
occupation measures and the subsequent transformations require additional assumptions
not supplied by our reward-convergence conditions. This provides one of the main
motivations for developing the convex analytic theory
directly in the nonstationary flow space, rather than
relying on finite occupation measures.
\section{Three-dimensional Randomization Polytopes}
\label{app:three_dimensional_degeneracy}

We now explicitly characterize the essential degeneracy locus \(\mathcal E_P\) for both nontrivial three-dimensional randomization polytopes illustrated in Figure~\ref{fig:degeneracy}. Points in each simplex factor will be identified with their vectors of barycentric coordinates.

First, consider the cube
\(
    P=\Delta_1^3.
\)
We can write
\[
    x
    =
    \bigl(
        (p_{1,1},p_{1,2}),
        (p_{2,1},p_{2,2}),
        (p_{3,1},p_{3,2})
    \bigr)
    \in\operatorname{relint}P,
\]
where
\(
    p_{\ell,1},p_{\ell,2}>0,
    \,
    p_{\ell,1}+p_{\ell,2}=1,
    \,
    \ell=1,2,3.
\)
We assert that
\[
\begin{aligned}
    \mathcal E_P
    ={}&
    \bigcup_{1\leq i<j\leq3}
    \left\{
        x\in\relint P:
        p_{i,1}=p_{i,2}=\frac12,\;
        p_{j,1}=p_{j,2}=\frac12
    \right\}\\
    &\cup
    \left\{
        x\in\relint P:
        \left|p_{1,1}-\frac12\right|
        =
        \left|p_{2,1}-\frac12\right|
        =
        \left|p_{3,1}-\frac12\right|
    \right\}.
\end{aligned}
\]

\begin{proof}
For a given simplex factor \(\ell\), the unique
nontrivial cumulative threshold is either \(p_{\ell,1}\) or
\(p_{\ell,2}\), according to the chosen local ordering. Since \(p_{\ell,1}+p_{\ell,2}=1\), the two possible thresholds are
symmetric about \(1/2\). Hence, setting
\[
    \rho_\ell
    :=
    \frac12|p_{\ell,1}-p_{\ell,2}|
    =
    \left|p_{\ell,1}-\frac12\right|
    =
    \left|p_{\ell,2}-\frac12\right|,
\]
we have
\[
    \{p_{\ell,1},p_{\ell,2}\}
    =
    \left\{
        \frac12-\rho_\ell,\frac12+\rho_\ell
    \right\}.
\]

Thus, as the local orderings vary, the three nontrivial thresholds have the
form
\[
    \frac12+\varepsilon_\ell \rho_\ell,
    \qquad
    \varepsilon_\ell\in\{-1,1\},
    \qquad
    \ell=1,2,3.
\]
By Theorem~\ref{prop:minimal_paths_are_staircases},
\(
    \mathcal E_P
    =
    \bigcap_{\sigma\in\mathfrak S}\mathfrak D_P^\sigma.
\)
Hence \(x\) is essentially degenerate precisely when every
choice of signs produces a collision between two of these
thresholds.

This occurs if two of the \(\rho_\ell\)'s vanish, or if
\(
    \rho_1=\rho_2=\rho_3.
\)
Indeed, in the first case two thresholds are always \(1/2\), while in
the second case three thresholds are chosen from only the two values
\[
    \frac12-\rho_1,
    \qquad
    \frac12+\rho_1.
\]

Conversely, suppose that neither condition holds.
If the three \(\rho_\ell\)'s are pairwise distinct, taking
all signs positive yields three distinct thresholds.
Otherwise, exactly two of the \(\rho_\ell\)'s coincide at
a strictly positive value. Assigning opposite signs to
these two produces distinct thresholds, neither of which
can coincide with the third threshold, since the remaining
\(\rho_\ell\) has a different value.
Hence some choice of local vertex orderings yields no
threshold collision, so \(x\notin\mathcal E_P\).

This establishes the stated characterization. Geometrically,
\(\mathcal E_P\) is the union of the three line segments
joining opposite face centers and the four body diagonals,
restricted to \(\operatorname{relint}P\).
\end{proof}

For the triangular prism
\(
    P=\Delta_2\times\Delta_1,
\)
write
\(
    x
    =
    \bigl(
        (p_1,p_2,p_3),
        (q_1,q_2)
    \bigr)
    \in\operatorname{relint}P,
\)
where
\(
    p_i>0,
    \,
    \sum_{i=1}^3p_i=1,
    \,
    q_1,q_2>0,
    \,
    q_1+q_2=1.
\)
Then
\[
    \mathcal E_P
    =
    \left\{
        \left(
            \left(\frac13,\frac13,\frac13\right),
            \left(\frac13,\frac23\right)
        \right),
        \left(
            \left(\frac13,\frac13,\frac13\right),
            \left(\frac23,\frac13\right)
        \right)
    \right\}.
\]

\begin{proof}
For an ordering \((i,j,k)\) of the vertices of the triangular factor,
its two nontrivial cumulative thresholds are
\[
    p_i,
    \qquad
    p_i+p_j=1-p_k.
\]
For the interval factor, the unique nontrivial threshold is either
\(q_1\) or \(q_2\).

Fix one of these two values and denote it by \(q\). A collision with
the triangular factor occurs for every ordering precisely when
\[
    q=p_i
    \quad\text{or}\quad
    q=1-p_k
    \qquad
    \text{for every }i\neq k.
\]
If \(p_i=q\) for every \(i\in\{1,2,3\}\), then necessarily
\(
    p_1=p_2=p_3=q=\frac13.
\)
Otherwise, choose an index \(i\) such that \(p_i\neq q\).
The preceding condition forces
\(
    p_k=1-q,
    \,
    \forall k\neq i.
\)

If \(q=1/2\), the other two coordinates already sum to one,
contradicting \(p_i>0\). Thus \(q\neq1/2\) and either of
the other two coordinates differs from \(q\).
Applying the same condition with such an index in place
of \(i\) gives \(p_i=1-q\). Consequently,
\(
    p_1=p_2=p_3=1-q=\frac13,
\)
and hence \(q=2/3\).

Conversely, if \(p_1=p_2=p_3=1/3\), the two nontrivial
thresholds of the triangular factor are always \(1/3\)
and \(2/3\), independently of the local vertex ordering.
Therefore, a collision is unavoidable for every ordering
of the triangular factor if and only if
\[
    (p_1,p_2,p_3)
    =
    \left(\frac13,\frac13,\frac13\right)
    \quad\text{and}\quad
    q\in\left\{\frac13,\frac23\right\}.
\]

Requiring this condition to hold for both possible interval
thresholds, and recalling that \(q_1+q_2=1\), we obtain
\[
    (q_1,q_2)
    =
    \left(\frac13,\frac23\right)
    \quad\text{or}\quad
    \left(\frac23,\frac13\right).
\]
This establishes the stated characterization, showing that
\(\mathcal E_P\) consists of the two trisection points of
the centroidal line segment joining the centers of the
two triangular faces.
\end{proof}

\section{A CMDP Example: Degeneracy and Incompatibility of Policy and
Flow-Splitting Staircase Simplices}
\label{app:numerical-staircase-separation}

We construct a nonstationary Borel CMDP for which every
extreme optimal flow exhibits the same essentially
degenerate randomization pattern. Moreover, although both
simple representations established in this work exist,
no maximal staircase simplex generated by the minimum-ratio
splitting construction contains the optimal randomization
point \(x^\star\), regardless of the initial deterministic
restriction.

\subsection{Model Formulation}

Consider a three-stage decision process with state spaces
\[
    \mathsf S_0=\{s_0\},
    \qquad
    \mathsf S_t=\{s_t\}\sqcup B_t,
    \quad t=1,2,
\]
where \(B_t=[0,1]\), endowed with Lebesgue probability
measure \(\nu_t\). Let \(\mathsf A_t=[0,1]\) for
\(t=0,1,2\), with all actions admissible.
The initial state distribution is
\(p_{\mathrm{init}}=\delta_{s_0}\).
For \(t=0,1\), define the transition kernels by
\(
    p_t(\cdot\mid y,a)
    =
    \xi_t(y,a)\delta_{s_{t+1}}
    +
    \bigl(1-\xi_t(y,a)\bigr)\nu_{t+1},
\)
where
\[
    \xi_0(s_0,a)=\frac15+\frac25a,
    \qquad
    \xi_1(y,a)=
    \begin{cases}
        \dfrac14+\dfrac12a, & y=s_1,\\[3mm]
        \dfrac12, & y\in B_1.
    \end{cases}
\]
From time \(3\) onward, the process remains in a
costless absorbing state \(\partial\) with a singleton
action space. In particular,
\(p_t(\cdot\mid y,a)=\delta_{\partial}\) for every
\(t\geq2\).
The main objective rewards are
\[
    r_t^0(y,a)=\mathbf 1_{\{s_t\}}(y)a^2,
    \qquad t=0,1,2.
\]
We impose three lower-bound constraints with threshold
zero, given by
\[
    r_t^{t+1}(y,a)
    =
    c_t-\mathbf 1_{\{s_t\}}(y)a,
    \qquad t=0,1,2,
\]
where
\(
    (c_0,c_1,c_2)
    =
    \left(\frac13,\frac16,\frac14\right),
\)
and all remaining constraint rewards are zero.
Equivalently, the constraints require
\[
    \E^\pi\left[
        \mathbf 1_{\{s_t\}}(S_t)A_t
    \right]
    \leq c_t,
    \qquad t=0,1,2.
\]

Endowing the state spaces with the disjoint-union
topology, all reward functions are bounded and
continuous, the action correspondences are compact
and continuous and the transition kernels are weakly
continuous. Hence Condition~\ref{cond:W} holds.
Conditions~\eqref{eq:general-convergence} and
\ref{cond:C} hold trivially because rewards vanish
after time \(2\), while Condition~\ref{cond:F} follows,
for instance, by choosing action zero everywhere.

\subsection{Simple Behavioral and Policy Mixtures}

Since \(a^2\leq a\) for every \(a\in[0,1]\), every
feasible policy \(\pi\in F\) satisfies
\[
    \overline R^{\,0}(\pi)
    =
    \sum_{t=0}^{2}
    \E^\pi\left[
        \mathbf 1_{\{s_t\}}(S_t)A_t^2
    \right]
    \leq
    \sum_{t=0}^{2}
    \E^\pi\left[
        \mathbf 1_{\{s_t\}}(S_t)A_t
    \right]
    \leq
    \sum_{t=0}^{2}c_t
    =
    \frac34.
\]
Equality requires all three constraints to be active
and the conditional action distributions at
\(s_0,s_1,s_2\) to be supported on \(\{0,1\}\). By the flow balance equations, these conditions determine
the state marginal masses at the three distinguished
states:
\[
    \mu_0^\star(\{s_0\})=1,
    \quad
    \mu_1^\star(\{s_1\})
    =
    \frac15+\frac25c_0
    =
    \frac13,
    \quad
    \mu_2^\star(\{s_2\})
    =
    \frac14\mu_1^\star(\{s_1\})
    +
    \frac12c_1
    +
    \frac12\bigl(1-\mu_1^\star(\{s_1\})\bigr)
    =\frac12.
\]
Therefore, the optimal conditional action
probabilities are necessarily
\[
    \pi_0^\star(\{1\}\mid s_0)=\frac13,
    \qquad
    \pi_1^\star(\{1\}\mid s_1)=\frac12,
    \qquad
    \pi_2^\star(\{1\}\mid s_2)=\frac12.
\]
A Markov policy satisfying these identities, with action
distributions supported on \(\{0,1\}\) at \(s_0,s_1,s_2\)
and arbitrary kernels on \(B_1\) and \(B_2\), attains the
upper bound \(3/4\) and is therefore optimal.

The only freedom in the optimal flow set lies in the
conditional action distributions on the nonatomic
components \(B_1\) and \(B_2\), whose state marginals
are fixed and whose actions affect neither the rewards
nor the subsequent state marginals. Every optimal flow
has essential randomization degree three, with randomized
state--time atoms \(z_t:=(t,s_t)\), \(t=0,1,2\).

Consider an optimal flow \(\Gamma\) whose inducing Markov
policy \(\pi\) has Dirac kernels almost everywhere on
\(B_1\) and \(B_2\). To verify its extremality, let us
compute the active-constraint perturbation matrix.

For \(b=(b_0,b_1,b_2)\in[0,1]^3\), let \(\pi^b\)
coincide with \(\pi\) outside the three randomized
state--time atoms and satisfy
\(
    \pi_t^b(\cdot\mid s_t)
    =
    (1-b_t)\delta_0+b_t\delta_1,
    \,\forall t=0,1,2.
\)
The optimal randomization pattern corresponds to
\(b^\star=(1/3,1/2,1/2)\). Choosing action \(0\) as
the reference action at each atom, the elementary
local kernel perturbations of
Lemma~\ref{lem:atom_dimension} are
\[
    q_t(da\mid y)
    :=
    \mathbf 1_{\{s_t\}}(y)
    (\delta_1-\delta_0)(da),
    \qquad t=0,1,2.
\]
Thus, perturbing the kernel in direction \(q_t\)
amounts to varying \(b_t\) while keeping the other
coordinates fixed.
Writing \(Q_t(b):=\mu_t^{\pi^b}(\{s_t\})\), the flow
balance equations yield
\[
    Q_0(b)=1,
    \qquad
    Q_1(b)=\frac15+\frac25b_0,
    \qquad
    Q_2(b)
    =
    \frac12+
    Q_1(b)\left(\frac12b_1-\frac14\right).
\]
Consequently, the three constraint performances
are given by
\[
    R^{t+1}(\Gamma^{\pi^b})
    =
    c_t-Q_t(b)b_t,
    \qquad t=0,1,2.
\]
Since varying each \(b_t\) generates the corresponding
two-sided perturbation direction, the active-constraint
perturbation matrix is obtained by differentiating these
performances at \(b^\star\):
\[
    M_\Gamma
    =
    \left(
        \left.
        \frac{\partial R^n(\Gamma^{\pi^b})}
             {\partial b_t}
        \right|_{b=b^\star}
    \right)_{\substack{n=1,2,3\\t=0,1,2}}
    =
    \begin{pmatrix}
        -1 & 0 & 0\\
        -1/5 & -1/3 & 0\\
        0 & -1/12 & -1/2
    \end{pmatrix}.
\]
This matrix has full column rank. Hence, by
Corollary~\ref{cor:extreme-feasible-rank}, \(\Gamma\)
is an extreme feasible flow. Conversely, the same
corollary requires every extreme optimal flow to have
Dirac kernels almost everywhere on \(B_1\) and \(B_2\).
Since the optimal flow set is a face of \(\Lambda_F\),
this characterizes its extreme points.

Fix any such extreme optimal flow \(\Gamma^\star\)
and choose an inducing Markov policy \(\pi^\star\)
whose kernels are Dirac measures everywhere outside
\(
    \mathcal Z^\star=\{z_0,z_1,z_2\}.
\)
Its essential randomization degree is
\(D=3=a^\star=m\) and its randomization simplotope
and optimal randomization pattern are, under the
identification of each simplex factor with \([0,1]\),
\[
    P\simeq[0,1]^3,
    \qquad
    x^\star=
    \left(\frac13,\frac12,\frac12\right).
\]
Similarly, we identify each deterministic restriction \(\delta_f\) of
\(\pi^\star\) with the triple of binary actions
\(
    (f_0(s_0),f_1(s_1),f_2(s_2))\in\{0,1\}^3
\),
since all such restrictions agree with \(\pi^\star\)
outside \(\mathcal Z^\star\).

For the local action order \(0<1\) in each factor,
the cumulative thresholds of \(x^\star\) are
\(
    \frac23,\, \frac12 \text{ and }\frac12,
\)
in that order.
The two latter thresholds remain equal under every
choice of local action orderings. Consequently,
\(x^\star\in\mathcal E_P\).

Breaking the tie by changing the action at \(z_1\)
before that at \(z_2\), the staircase construction
of Theorem~\ref{thm:staircase} gives the simple path
\(
    (0,0,0)
    \longrightarrow
    (0,1,0)
    \longrightarrow
    (0,1,1)
    \longrightarrow
    (1,1,1),
\)
with barycentric coordinates
\(
    (\lambda_0,\lambda_1,\lambda_2,\lambda_3)
    =
    \left(\frac12,0,\frac16,\frac13\right).
\)
The corresponding deterministic restrictions thus yield the following representation of \(\pi^\star\) as a simple policy of order \(3\):
\[\pi^\star
    =
    \frac12\delta_{f^0}
    +
    \frac16\delta_{f^2}
    +
    \frac13\delta_{f^3}.\]
Let us now compute the minimum-ratio flow-splitting algorithm. For any deterministic restriction \(h=(u,v,w)\),
the balance equations give
\[
\begin{aligned}
    q^h(z_0)=1, \qquad
    q^h(z_1)=\frac15+\frac25u, \qquad
    q^h(z_2)=
    \frac12+
    q^h(z_1)\left(\frac12v-\frac14\right).
\end{aligned}
\]
\begin{table}[htbp]
    \centering
    \begin{tabular}{c|cc}
        & \(a=0\) & \(a=1\)\\
        \hline
        \(z_0\) & \(2/3\) & \(1/3\)\\
        \(z_1\) & \(1/6\) & \(1/6\)\\
        \(z_2\) & \(1/4\) & \(1/4\)
    \end{tabular}
    \caption{State--action masses of \(\Gamma^\star\)
    at the randomized state-time atoms.}
    \label{tab:example-state-action-masses}
\end{table}

Given the state-action masses from Table~\ref{tab:example-state-action-masses} and starting from the deterministic restriction
\(h^0=(0,0,0)\), the initial ratios are
\[
    \rho_{z_0}=\frac23,
    \qquad
    \rho_{z_1}
    =
    \frac{1/6}{1/5}
    =
    \frac56,
    \qquad
    \rho_{z_2}
    =
    \frac{1/4}{9/20}
    =
    \frac59.
\]
Hence \(\alpha_0=5/9\), \(G_0=\{z_2\}\), and the
next deterministic restriction is \(h^1=(0,0,1)\),
with remaining residual weight \(w_1=4/9\).

For convenience, we compute the subsequent ratios
using the unnormalized residual flows
\(w_n\Gamma^{\pi^n}\).
The corresponding ratios are
\(w_n\rho_z(\pi^n,h^n)\), whose minimum is the
extracted mixing weight \(w_n\alpha_n\).
In particular, multiplying by \(w_n>0\) does not
affect the set of minimizers.

At the second iteration, changing the selected action
at \(z_2\) leaves the state marginal masses at the
remaining randomized atoms unchanged. Their unnormalized
ratios are therefore obtained by subtracting the
previously extracted weight from their initial ratios:
\[
    w_1\rho_{z_0}(\pi^1,h^1)
    =
    \frac23-\frac59
    =
    \frac19,
    \qquad
    w_1\rho_{z_1}(\pi^1,h^1)
    =
    \frac56-\frac59
    =
    \frac5{18}.
\]
Hence \(w_1\alpha_1=1/9\), \(G_1=\{z_0\}\), and the
next deterministic restriction is \(h^2=(1,0,1)\).

At the third iteration, only \(z_1\) remains active. Using
\(
    w_2\Gamma^{\pi^2}
    =
    \Gamma^\star
    -\frac59\Gamma^{h^0}
    -\frac19\Gamma^{h^1},
\)
we obtain
\[
    w_2\rho_{z_1}(\pi^2,h^2)
    =
    \frac{
        \frac16-
        \left(\frac59+\frac19\right)\frac15
    }{
        \frac35
    }
    =
    \frac1{18},
\]
where the denominator reflects the change in
reachability caused by changing the selected action
at \(z_0\).
The successive iterations are summarized in Table~\ref{tab:example-flow-splitting}.

\begin{table}[htbp]
    \centering
    \begin{tabular}{cc|ccc|c}
        \(n\) & \(h^n\)
        & \(w_n\rho_{z_0}\)
        & \(w_n\rho_{z_1}\)
        & \(w_n\rho_{z_2}\)
        & \(w_n\alpha_n\)\\
        \hline
        0 & \((0,0,0)\)
          & \(2/3\) & \(5/6\) & \(5/9\) & \(5/9\)\\
        1 & \((0,0,1)\)
          & \(1/9\) & \(5/18\) & -- & \(1/9\)\\
        2 & \((1,0,1)\)
          & -- & \(1/18\) & -- & \(1/18\)
    \end{tabular}
    \caption{Successive iterations of the minimum-ratio
    splitting construction starting from \(h^0=(0,0,0)\).
    Dashes indicate atoms that are no longer active.}
    \label{tab:example-flow-splitting}
\end{table}
The terminal deterministic restriction is
\(h^3=(1,1,1)\), with remaining weight \(5/18\).
Consequently, we obtain the simple flow-level representation
\[
    \Gamma^\star
    =
    \frac59\Gamma^{h^0}
    +
    \frac19\Gamma^{h^1}
    +
    \frac1{18}\Gamma^{h^2}
    +
    \frac5{18}\Gamma^{h^3},
\]
which, by Corollary~\ref{cor:adjacent-flow-mixture},
yields an optimal simple \(3\)-deterministic policy
with the same deterministic restrictions and mixing
weights.

\subsection{Incompatibility of the Staircase Simplices}

We now show that the discrepancy between the preceding
staircase simplices cannot be resolved by choosing
different local action orderings or a different initial
deterministic restriction.

At the behavioral level, the cumulative thresholds
of \(x^\star\) at \(z_1\) and \(z_2\) are both \(1/2\),
regardless of their local action orderings, whereas
the threshold at \(z_0\) is either \(2/3\) or \(1/3\).
Consequently, every staircase simplex containing
\(x^\star\) corresponds to an interleaving in which
the action at \(z_0\) changes either first or last.

Consider now an arbitrary initial deterministic
restriction \(h^0=(u,v,w)\) for the minimum-ratio
splitting construction.
Since the two supported actions at each of \(z_1\)
and \(z_2\) have equal state--action masses under
\(\Gamma^\star\), their initial ratios depend only
on the corresponding state marginal masses.

If \(u=0\), then \(q^{h^0}(z_1)=1/5\) and
\(q^{h^0}(z_2)\in\{9/20,11/20\}\).
Hence the initial ratios satisfy
\[
    \rho_{z_2}
    \leq\frac59
    <
    \rho_{z_0}=\frac23
    <
    \rho_{z_1}=\frac56.
\]
The first splitting iteration therefore eliminates
the selected action at \(z_2\).
Since changing this action does not affect the state
marginal masses at \(z_0\) and \(z_1\), their
unnormalized ratios decrease by the same extracted
weight and preserve their ordering.
The resulting interleaving is thus necessarily
\(z_2\longrightarrow z_0\longrightarrow z_1\).

If \(u=1\), then \(q^{h^0}(z_1)=3/5\) and
\(q^{h^0}(z_2)\in\{7/20,13/20\}\).
The initial ratios therefore satisfy
\[
    \rho_{z_1}=\frac5{18}
    <
    \rho_{z_0}=\frac13
    <
    \frac5{13}\leq\rho_{z_2}.
\]
The first splitting iteration eliminates the selected
action at \(z_1\), extracting weight \(5/18\).

Unlike in the previous case, this change affects the
state marginal mass at the remaining active atom
\(z_2\). However, as long as the initial action at
\(z_0\) remains selected, the total extracted weight
cannot exceed \(1/3\), and the state marginal mass
at \(z_2\) cannot exceed \(13/20\).
Thus, by the time the selected action at \(z_0\)
is exhausted, the total state--action mass extracted
from the selected action at \(z_2\) is at most
\(
    \frac13\frac{13}{20}
    =
    \frac{13}{60}
    <
    \frac14.
\)
Since its original state--action mass is \(1/4\),
the selected action at \(z_2\) cannot be exhausted
before or simultaneously with that at \(z_0\).
The resulting interleaving is therefore necessarily
\(z_1\longrightarrow z_0\longrightarrow z_2\).

\begin{table}[htbp]
    \centering
    \renewcommand{\arraystretch}{1.4}
    \begin{tabular}{c|c|c}
        \(u\)
        & Behavioral interleavings
        & Flow-splitting interleavings\\
        \hline
        \(0\)
        &
        \(\begin{gathered}
            z_1\to z_2\to z_0\\
            z_2\to z_1\to z_0
        \end{gathered}\)
        &
        \(z_2\to z_0\to z_1\)
        \\
        \hline
        \(1\)
        &
        \(\begin{gathered}
            z_0\to z_1\to z_2\\
            z_0\to z_2\to z_1
        \end{gathered}\)
        &
        \(z_1\to z_0\to z_2\)
    \end{tabular}
    \caption{Possible interleavings of the local action
    changes in the behavioral staircase and minimum-ratio
    splitting constructions, according to the initially
    selected action \(u\) at \(z_0\).}
    \label{tab:example-staircase-incompatibility}
\end{table}
The possible interleavings at both randomization levels are therefore showcased in Table~\ref{tab:example-staircase-incompatibility}. In particular, the minimum-ratio splitting construction
always changes the selected action at \(z_0\) in its
second iteration, whereas the behavioral staircase
construction never does so.
Consequently, no maximal staircase simplex generated
by the minimum-ratio splitting construction contains
\(x^\star\), regardless of the initial deterministic
restriction or local action orderings.

This example also illustrates the distinction between
degeneracy at the two levels: every behavioral staircase
representation of \(x^\star\) contains a zero mixing
weight, whereas every execution of the minimum-ratio
splitting construction consists of three nondegenerate
splitting iterations and yields strictly positive
mixing weights.

\section{Proofs}

\subsection{Proof of Lemma~\ref{lem:flow-projection} ---
Continuity of the Projection Map and Upper Semicontinuity of the ETR in the Flow Space}

\begin{proof}
Fix \(t\in\N_0\) and let us consider each coordinate map
\(P\mapsto\gamma_t^P\). Moreover, let \(P_\alpha\Rightarrow P\) in
\(\mathcal D\) and
\(f\in C_b(\mathsf S_t\times\mathsf A_t)\). Since
\(
    \omega\longmapsto f(s_t,a_t)
\)
is a bounded continuous cylinder function on \(\Omega\),
\[
    \int f\,d\gamma_t^{P_\alpha}
    =
    \int_\Omega f(s_t,a_t)\,dP_\alpha
    \longrightarrow
    \int_\Omega f(s_t,a_t)\,dP
    =
    \int f\,d\gamma_t^P.
\]
Thus
\(
    \gamma_t^{P_\alpha}
    \longrightarrow
    \gamma_t^P
\)
in
\(
    \sigma\!\left(
        \mathcal M(\mathsf S_t\times\mathsf A_t),
        C_b(\mathsf S_t\times\mathsf A_t)
    \right)
\)
for every \(t\). By the definition of the product topology,
\(
    \Phi(P_\alpha)\longrightarrow\Phi(P)
\)
in \(E\), equivalently in the product weak topology on the codomain of
\(\Phi\). Hence \(\Phi\) is continuous.

It remains to prove the upper semicontinuity of \(R^n\). For \(a\in\mathbb R\), set the upper level set
\(
    D_a
    :=
    \{P\in\mathcal D:
      \widehat R^n(P)\geq a\}.
\)
Since \(\widehat R^n\) is weakly upper semicontinuous, \(D_a\) is
closed in the compact set \(\mathcal D\), hence compact. Continuity of \(\Phi\) implies that \(\Phi(D_a)\) is compact in \(E\).
Since \(E\) is Hausdorff, \(\Phi(D_a)\) is closed in \(E\), and hence
also closed in the subspace \(\Lambda\). Finally,
\(
    \Phi(D_a)
    =
    \{\Gamma\in\Lambda:
      R^n(\Gamma)\geq a\}
\)
because
\(
    \widehat R^n=R^n\circ\Phi
\)
and
\(
    \Lambda=\Phi(\mathcal D)
\).
Thus every upper level set of \(R^n\) at a finite level
\(a\in\mathbb R\) is closed in \(\Lambda\), proving upper
semicontinuity.
\end{proof}

\subsection{Proof of Proposition~\ref{prop:optimal-extreme-flow} ---
Existence of an Extreme Optimal Flow}

\begin{proof}
For every \(n=1,\ldots,m\), upper semicontinuity of \(R^n\) implies
that
\[
    \{\Gamma\in\Lambda:R^n(\Gamma)\geq d_n\}
\]
is closed in \(\Lambda\). Hence \(\Lambda_F\) is closed in the compact
set \(\Lambda\), and therefore compact.

It is also convex. Indeed, if
\(\Gamma_1,\Gamma_2\in\Lambda_F\) and \(0<\lambda<1\), then feasibility
and \(d_n\in\mathbb R\) imply
\(
    R^n(\Gamma_j)\in\mathbb R
\)
for \(j=1,2\). Extended affineness therefore gives
\[
    R^n\bigl(
        \lambda\Gamma_1+(1-\lambda)\Gamma_2
    \bigr)
    =
    \lambda R^n(\Gamma_1)
    +(1-\lambda)R^n(\Gamma_2)
    \geq d_n.
\]

Since we proved that, given Conditions \eqref{eq:general-convergence} and \ref{cond:F},
\(
    \sup_{\Gamma\in\Lambda_F}R^0(\Gamma)\in\R
\)
and \(R^0\) is upper semicontinuous on the compact set
\(\Lambda_F\), the latter attains its supremum. Write
\[
    M
    :=
    \max_{\Gamma\in\Lambda_F}R^0(\Gamma)
    \in\mathbb R
\]
and define
\(
    \mathcal O
    :=
    \{\Gamma\in\Lambda_F:R^0(\Gamma)=M\}.
\)
Since \(M\) is maximal,
\(
    \mathcal O
    =
    \{\Gamma\in\Lambda_F:R^0(\Gamma)\geq M\}
\)
and upper semicontinuity implies that \(\mathcal O\) is closed in
\(\Lambda_F\), hence compact.

Moreover, \(\mathcal O\) is a face of \(\Lambda_F\). Indeed, suppose
\(
    \Gamma
    =
    \lambda\Gamma_1+(1-\lambda)\Gamma_2
    \in\mathcal O,
\)
where
\(\Gamma_1,\Gamma_2\in\Lambda_F\) and \(0<\lambda<1\). Then, since \(R^0\) is affine in the extended-real sense,
\[
    M
    =
    \lambda R^0(\Gamma_1)
    +(1-\lambda)R^0(\Gamma_2).
\]
However, \(M\in\mathbb R\) and \(R^0\) never takes the value \(+\infty\),
neither term can equal \(-\infty\). Both are therefore real and, by
optimality, at most \(M\). The equality consequently forces
\[
    R^0(\Gamma_1)=R^0(\Gamma_2)=M.
\]
Thus
\(
    \Gamma_1,\Gamma_2\in\mathcal O
\).

Therefore \(\mathcal O\) is a nonempty compact convex subset of a
Hausdorff locally convex space. By the Krein--Milman Theorem
\citep[Theorem~7.68]{aliprantis:border:06},
\(\mathcal O\) has an extreme point \(\Gamma^\star\). Since
\(\mathcal O\) is a face of \(\Lambda_F\), every extreme point of
\(\mathcal O\) is extreme in \(\Lambda_F\). Hence
\(
    \Gamma^\star\in\operatorname{ext}(\Lambda_F)
\)
and \(R^0(\Gamma^\star)=M=\max_{\Gamma\in\Lambda_F}R^0(\Gamma)\).
\end{proof}

\subsection{Proof of Proposition~\ref{prop:dubins-flow} ---
\nameref{prop:dubins-flow}}

\begin{proof}
Recall the ambient real vector space
\(
    E
    =
    \prod_{t\in\N_0}
    \mathcal M(\mathsf S_t\times\mathsf A_t)
\)
. Since \(\Lambda\) is a
compact subset of the Hausdorff locally convex topology of \(E\), it is
linearly closed and linearly bounded. Indeed, its intersection with
every affine line is compact, hence closed and bounded in that line.
Thus, \(\Lambda\) satisfies the hypotheses of Dubins' Theorem.

Let \(\mathcal C^\star\) denote the smallest face of \(\Lambda\)
containing \(\Gamma^\star\). We can write
\[
    \mathcal C^\star
    =
    \left\{
        \Gamma\in\Lambda:
        \Gamma^\star
        =
        \lambda\Gamma+(1-\lambda)\widetilde\Gamma
        \text{ for some }
        \widetilde\Gamma\in\Lambda,\ \lambda\in(0,1)
    \right\}
    \cup\{\Gamma^\star\}
\]
since every face containing \(\Gamma^\star\) must contain any endpoint
of a nontrivial segment of \(\Lambda\) whose relative interior contains
\(\Gamma^\star\), and the set above is itself a face.

We first observe that every constraint \(R^n\),
\(n=1,\ldots,m\), is finite-valued on \(\mathcal C^\star\). Since
\(\Gamma^\star\in\Lambda_F\),
\(R^n(\Gamma^\star)\geq d_n>-\infty\), while, by the General Convergence condition \eqref{eq:general-convergence},
\(R^n\) never takes the
value \(+\infty\). Hence
\(R^n(\Gamma^\star)\in\mathbb R\). Now let
\(\Gamma\in\mathcal C^\star\), \(\Gamma\neq\Gamma^\star\). By the
preceding characterization, there exist
\(\widetilde\Gamma\in\Lambda\) and \(\lambda\in(0,1)\) such that
\(
    \Gamma^\star
    =
    \lambda\Gamma+(1-\lambda)\widetilde\Gamma.
\)
If \(R^n(\Gamma)=-\infty\), extended affineness and the fact that
\(R^n\) never takes \(+\infty\) would give
\(R^n(\Gamma^\star)=-\infty\), a contradiction. Therefore
\(R^n(\Gamma)\in\mathbb R\). Thus \(R^n|_{\mathcal C^\star}\) is an
ordinary real-valued affine function.

Set
\(
    \mathcal V^\star:=\operatorname{span}(\mathcal C^\star-\Gamma^\star)
\).
Since \(R^n|_{\mathcal C^\star}\) is real-valued and affine, it induces
a real-valued linear functional
\(\ell_n:\mathcal V^\star\to\mathbb R\) satisfying
\(
    R^n(\Gamma)-R^n(\Gamma^\star)
    =
    \ell_n(\Gamma-\Gamma^\star),
    \forall
    \Gamma\in\mathcal C^\star.
\)
This is the usual algebraic extension of an affine function to the
affine hull of a convex set. Now, let us consider only the active constraints 
\(
    I_0^\star
    :=
    \{n\in I^\star:\ell_n\neq0\}.
\)
For each \(n\in I_0^\star\), we extend \(\ell_n\) algebraically from
\(\mathcal V^\star\) to a real-valued linear functional
\(\bar\ell_n:E\to\mathbb R\), and define
\[
    H_n
    :=
    \{\Gamma\in E:
      \bar\ell_n(\Gamma-\Gamma^\star)=0\}.
\]
Since \(\bar\ell_n\neq0\), each $H_n$ is an affine hyperplane
of $E$.
Set
\(
    K^\star
    :=
    \Lambda\cap\bigcap_{n\in I_0^\star}H_n.
\)
We claim that \(\Gamma^\star\in\operatorname{ext}(K^\star)\).

Suppose otherwise. By the midpoint characterization of extreme points (\(K^\star\) being convex),
there exist distinct \(\Gamma^1,\Gamma^2\in K^\star\) such that
\(
    \Gamma^\star=\frac12(\Gamma^1+\Gamma^2)
\).
Since \(\mathcal C^\star\) is a face of \(\Lambda\) containing
\(\Gamma^\star\), this implies
\(\Gamma^1,\Gamma^2\in\mathcal C^\star\). Writing
\(v:=\frac12(\Gamma^1-\Gamma^2)\ne0\), we have
\(\Gamma^1=\Gamma^\star+v\) and
\(\Gamma^2=\Gamma^\star-v\).

For \(n\in I_0^\star\), membership of \(\Gamma^1,\Gamma^2\) in \(H_n\)
gives \(\ell_n(v)=0\). If
\(n\in I^\star\setminus I_0^\star\), then \(\ell_n=0\) on
\(\mathcal V^\star\), so again \(\ell_n(v)=0\). Consequently, every active
constraint remains an equality along the whole segment:
\(
    R^n(\Gamma^\star+\delta v)
    =
    R^n(\Gamma^\star)
    =
    d_n,
    \forall
    n\in I^\star, \delta\in[-1,1].
\)

Now let \(n\notin I^\star\). Then
\(R^n(\Gamma^\star)>d_n\). Since \(R^n\) is real-valued and affine on
\(\mathcal C^\star\),
\[
    R^n(\Gamma^\star\pm\delta v)
    =
    R^n(\Gamma^\star)\pm\delta\ell_n(v).
\]
There are only finitely many inactive constraints, so we may choose
\(0<\delta<1\) sufficiently small that
\(
    \delta|\ell_n(v)|
    <
    R^n(\Gamma^\star)-d_n
\)
for every inactive \(n\) with \(\ell_n(v)\neq0\). Thus
\(R^n(\Gamma^\star\pm\delta v)>d_n\) for every inactive constraint.
Since \(\Gamma^\star\pm\delta v\) lie on the segment
\([\Gamma^2,\Gamma^1]\subseteq\Lambda\), it follows that
\(
    \Gamma^\star+\delta v,\;
    \Gamma^\star-\delta v
    \in\Lambda_F.
\)
They are distinct and have midpoint \(\Gamma^\star\), contradicting
\(\Gamma^\star\in\operatorname{ext}(\Lambda_F)\). Hence
\(\Gamma^\star\in\operatorname{ext}(K^\star)\).

The set \(K^\star\) is the intersection of \(\Lambda\) with
\(|I_0^\star|\) affine hyperplanes. Dubins' theorem therefore yields
extreme points
\(\Gamma^0,\ldots,\Gamma^q\in\operatorname{ext}(\Lambda)\) and
coefficients \(\alpha_j\geq0\), \(\sum_{j=0}^q\alpha_j=1\), such that
\[
    \Gamma^\star
    =
    \sum_{j=0}^q\alpha_j\Gamma^j,
    \qquad
    q\leq|I_0^\star|
    \leq a^\star
    \leq m.
\]
\end{proof}

\subsection{Proof of Proposition~\ref{prop:flow-characterization} ---
\nameref{prop:flow-characterization}}

\begin{proof}
Suppose first that \(\Gamma=\Gamma^\pi\) for some policy
\(\pi\in\Pi\), so that
\(\gamma_t=P^\pi\circ(S_t,A_t)^{-1}\) and
\(\mu_t=P^\pi\circ S_t^{-1}\).
Since the initial distribution under \(P^\pi\) is \(p_{\mathrm{init}}\), we have that
\(\mu_0=p_{\mathrm{init}}\). Now fix \(t\in\N_0\) and
\(C\in\mathcal B(\mathsf S_{t+1})\). By definition of the state marginal,
\(
    \mu_{t+1}(C)
    =
    P^\pi(S_{t+1}\in C).
\)
Moreover, using the defining conditional transition law of the strategic measure,
\[
    P^\pi(S_{t+1}\in C
    \mid
    \mathcal H_t\vee\sigma(A_t))
    =
    p_t(C\mid S_t,A_t)
    \qquad P^\pi\text{-a.s.}
\]
we get
\(
    \mu_{t+1}(C) =
    \int_\Omega
        p_t(C\mid S_t(\omega),A_t(\omega))
        \,P^\pi(d\omega) =
    \int_{K_t}
        p_t(C\mid s,a)\,
        \gamma_t(ds,da),
\)
where the last equality follows from the definition of \(\gamma_t\). Thus, every
policy-induced flow satisfies the stated equations.

Conversely, suppose that
\(\Gamma=(\gamma_t)_{t\geq0}\in\prod_{t\geq0}\mathcal P(\mathsf S_t\times\mathsf A_t)\), with
\(\gamma_t\in\mathcal P(K_t)\), satisfies the stated flow equations and let
\(\mu_t\) be the \(\mathsf S_t\)-marginal of \(\gamma_t\). Since
\(\mathsf S_t\) and \(\mathsf A_t\) are standard Borel spaces, the
Disintegration Theorem \cite[Corollary~10.4.15]{bogachev:07} yields a
signed kernel \(\varphi_t(da\mid s)\), probability-valued for
\(\mu_t\)-almost every \(s\in\mathsf S_t\), such that
\[
    \gamma_t(ds,da)
    =
    \mu_t(ds)\varphi_t(da\mid s).
\]

Moreover, because
\(\gamma_t(K_t)=1\), we also have
\(
    \varphi_t(\Psi_t(s)\mid s)=1
\)
for \(\mu_t\)-almost every \(s\in\mathsf S_t\). Using a measurable
selector of \(\Psi_t\), redefine \(\varphi_t\) on the corresponding
\(\mu_t\)-null set so that it is a stochastic kernel and is admissible
for every state. Then
\(
    \varphi=(\varphi_t)_{t\geq0}
\)
is a randomized Markov policy. It only remains to show that \(\Gamma^\varphi=\Gamma\). 

At time \(t=0\),
\(\mu_0^\varphi=p_{\mathrm{init}}=\mu_0\), and therefore
\[
    \gamma_0^\varphi(ds,da)
    =
    \mu_0^\varphi(ds)\varphi_0(da\mid s)
    =
    \mu_0(ds)\varphi_0(da\mid s)
    =
    \gamma_0(ds,da).
\]

Assume now that \(\gamma_t^\varphi=\gamma_t\) for some \(t\in\N_0\). For
every \(C\in\mathcal B(\mathsf S_{t+1})\),
\[
    \mu_{t+1}^\varphi(C)
    =
    \int_{K_t}
        p_t(C\mid s,a)\,
        \gamma_t^\varphi(ds,da) 
    =
    \int_{K_t}
        p_t(C\mid s,a)\,
        \gamma_t(ds,da) 
    =
    \mu_{t+1}(C),
\]
where the first equality is an application of the implication established
above for policy-induced flows, and the last equality is precisely the
balance equation satisfied by \(\Gamma\). Hence
\(\mu_{t+1}^\varphi=\mu_{t+1}\), and therefore
\[
    \gamma_{t+1}^\varphi(ds,da)
    =
    \mu_{t+1}^\varphi(ds)\varphi_{t+1}(da\mid s)
    =
    \mu_{t+1}(ds)\varphi_{t+1}(da\mid s)
    =
    \gamma_{t+1}(ds,da).
\]
By induction, \(\gamma_t^\varphi=\gamma_t\) for every \(t\in\N_0\). Thus
\(\Gamma=\Gamma^\varphi\), proving that \(\Gamma\) is induced by an
admissible randomized Markov policy.
\end{proof}

\subsection{Proof of Proposition~\ref{prop:extreme-flow-deterministic} ---
\nameref{prop:extreme-flow-deterministic}}

\begin{proof}
Let \(\Gamma=(\gamma_t)_{t\geq0}\in\operatorname{ext}(\Lambda)\), and let
\(\mu_t\) be the \(\mathsf S_t\)-marginal of \(\gamma_t\). Since
\(\mathsf S_t\) and \(\mathsf A_t\) are standard Borel, we can summon Proposition \ref{prop:flow-characterization} to claim the existence of a randomized Markov policy \(\varphi=(\varphi_t)_{t\in\N_0}\in\Pi\) such that \(\Gamma=\Gamma^{\varphi}\)
and \(\gamma_t(ds,da)=\mu_t(ds)\varphi_t(da\mid s)\). 

We claim that \(\varphi_t(\cdot\mid s)\) is Dirac for
\(\mu_t\)-almost every \(s\), for every \(t\in\N_0\). Suppose otherwise for
some given time \(t\). Since \(\mathsf A_t\) is standard Borel, there exists a
countable family
\((B_n)_{n\in\N}\subseteq\mathcal B(\mathsf A_t)\)
such that every non-Dirac probability measure assigns
a value strictly between \(0\) and \(1\) to at least one
\(B_n\). By countability, there exists a member \(B\)
of this family such that
\(
    D:=\{s\in\mathsf S_t:0<\varphi_t(B\mid s)<1\}
\)
has positive \(\mu_t\)-measure.

Define \(q(s):=\varphi_t(B\mid s)\) and
\(h(s,a):=\mathbf 1_B(a)-q(s)\). Then \(h\) is measurable,
\(|h|\leq1\), and
\(\int_{\mathsf A_t} h(s,a)\,\varphi_t(da\mid s)=0\). Therefore
\(
    \varphi_t^\pm(da\mid s)
    :=
    (1\pm h(s,a))\varphi_t(da\mid s)
\)
are stochastic kernels supported on \(\Psi_t(s)\), with
\(\varphi_t=\frac12(\varphi_t^++\varphi_t^-)\). Moreover, for
\(s\in D\),
\[
    \varphi_t^+(B\mid s)-\varphi_t^-(B\mid s)
    =
    2q(s)(1-q(s))>0.
\]

Let \(\varphi^\pm\) be the Markov policies obtained from \(\varphi\) by
replacing only \(\varphi_t\) by \(\varphi_t^\pm\), and let
\(\Gamma^\pm=(\gamma_r^\pm)_{r\geq0}\) be their induced (perturbed) flows. Since the three
policies coincide before time \(t\), their time-\(t\) state marginal is
\(\mu_t\), and hence
\(\gamma_t=\frac12(\gamma_t^++\gamma_t^-)\). Applying the balance
equation gives
\(\mu_{t+1}=\frac12(\mu_{t+1}^++\mu_{t+1}^-)\), and since the policies
coincide again from time \(t+1\) onward, induction yields
\(\Gamma=\frac12(\Gamma^++\Gamma^-)\).

On the other hand,
\[
    \gamma_t^+(D\times B)-\gamma_t^-(D\times B)
    =
    2\int_D q(s)(1-q(s))\,\mu_t(ds)>0,
\]
so \(\Gamma^+\neq\Gamma^-\), contradicting
\(\Gamma\in\operatorname{ext}(\Lambda)\). Thus
\(\varphi_t(\cdot\mid s)\) is Dirac for \(\mu_t\)-almost every \(s\)
and every \(t\in\N_0\).

Hence, for each \(t\), there exists a measurable map \(f_t\) such that
\(\varphi_t(\cdot\mid s)=\delta_{f_t(s)}\) for \(\mu_t\)-almost every
\(s\). Extending \(f_t\) on the remaining \(\mu_t\)-null set by an
admissible measurable selector of \(\Psi_t\), we obtain a deterministic
Markov policy \(\pi=(\delta_{f_t})_{t\in\N_0}\). Since
\(\delta_{f_t(s)}=\varphi_t(\cdot\mid s)\) \(\mu_t\)-almost everywhere,
\(\pi\) trivially induces the same flow \(\Gamma\).

Conversely, suppose that \(\Gamma^\pi=(\gamma_t^\pi)_{t\geq0}\) is induced by a deterministic Markov policy \(\pi=(\delta_{f_t})_{t\geq0}\), and that \(\Gamma^\pi=\theta\Gamma^1+(1-\theta)\Gamma^2\), where \(\Gamma^1,\Gamma^2\in\Lambda\) and \(0<\theta<1\). Let \(\gamma_t^i(ds,da)=\mu_t^i(ds)\pi_t^i(da\mid s)\), \(i=1,2\), be disintegrations of the corresponding flows. Since every attainable flow has initial state marginal \(p_{\mathrm{init}}\),
\[
p_{\mathrm{init}}(ds)\delta_{f_0(s)}(da)
=\theta p_{\mathrm{init}}(ds)\pi_0^1(da\mid s)+(1-\theta)p_{\mathrm{init}}(ds)\pi_0^2(da\mid s).
\]
By uniqueness of disintegration (we have two disintegrating kernels of the same measure with respect to
\(p_{\mathrm{init}}\)), \(\delta_{f_0(s)}=\theta\pi_0^1(\cdot\mid s)+(1-\theta)\pi_0^2(\cdot\mid s)\) for \(p_{\mathrm{init}}\)-a.e. \(s\). Since Dirac measures are extreme in the set of probability measures, \(\pi_0^1(\cdot\mid s)=\pi_0^2(\cdot\mid s)=\delta_{f_0(s)}\) for \(p_{\mathrm{init}}\)-a.e. \(s\), and therefore \(\gamma_0^1=\gamma_0^2=\gamma_0^f\). The balance equation then gives \(\mu_1^1=\mu_1^2=\mu_1^f\). Inductively, \(\gamma_t^1=\gamma_t^2=\gamma_t^f\) for every \(t\in\N_0\), and hence \(\Gamma^1=\Gamma^2=\Gamma^\pi\). Thus \(\Gamma^\pi\in\operatorname{ext}(\Lambda)\).
\end{proof}

\subsection{Proof of Theorem~\ref{cor:finite_statewise_randomization} ---
\nameref{cor:finite_statewise_randomization}}

\begin{proof}
We know that
\(\Gamma^\star=\sum_{j=0}^q\alpha_j\Gamma^j\) for some
\(q\leq a^\star\leq m\), where
\(\Gamma^j\in\operatorname{ext}(\Lambda)\),
\(\alpha_j>0\), and \(\sum_{j=0}^q\alpha_j=1\).
Moreover, each
\(\Gamma^j\) is induced by a deterministic Markov policy \(\delta_{f^j}\) such that
\[\gamma_t^j(ds,da)=\mu_t^j(ds)\delta_{f_t^j(s)}(da), \forall t\in\N_0, j=0\cdots q.\]

Since the decomposition of \(\Gamma^\star\) holds coordinatewise, let us fix \(t\in\N_0\). We write
\(\gamma_t^\star=\sum_{j=0}^q\alpha_j\gamma_t^j\). Taking state
marginals gives
\(\mu_t^\star=\sum_{j=0}^q\alpha_j\mu_t^j\). Since every
\(\alpha_j>0\) (we discard all null components), we have \(\mu_t^j\ll\mu_t^\star\) for every \(j\). Thus, the Radon--Nikodym Theorem
\citep[Theorem~6.9]{rudin:87} yields a measurable derivative
\(
    \rho_{j,t}:=d\mu_t^j/d\mu_t^\star
\), defined \(\mu_t^\star\)-a.e.
Then, for every Borel set \(C\subseteq\mathsf S_t\),
\(
    \mu_t^\star(C)
    =
    \int_C
    \sum_{j=0}^q\alpha_j\rho_{j,t}(s)\,
    \mu_t^\star(ds),
\)
and therefore
\(\sum_{j=0}^q\alpha_j\rho_{j,t}(s)=1\)
for \(\mu_t^\star\)-a.e. \(s\).

Define
\(
    \beta_{j,t}:=\alpha_j\rho_{j,t}
\).
Then \(\beta_{j,t}\geq0\) and
\(\sum_{j=0}^q\beta_{j,t}=1\) \(\mu_t^\star\)-a.e. Moreover, using the usual Radon--Nikodym shorthand
\(\mu_t^j(ds)=\rho_{j,t}(s)\mu_t^\star(ds)\) we already introduced,
\[
    \gamma_t^\star(ds,da)
    =
    \sum_{j=0}^q
    \alpha_j\mu_t^j(ds)\delta_{f_t^j(s)}(da) 
    =
    \mu_t^\star(ds)
    \sum_{j=0}^q
    \beta_{j,t}(s)\delta_{f_t^j(s)}(da),
\]
Since \(\pi^\star\) induces \(\Gamma^\star\), we also have
\(\gamma_t^\star(ds,da)=\mu_t^\star(ds)\pi_t^\star(da\mid s)\).
Thus these are two disintegrations of the same measure with respect to
the same state marginal \(\mu_t^\star\). By uniqueness of
disintegration,
\[
    \pi_t^\star(\cdot\mid s)
    =
    \sum_{j=0}^q
    \beta_{j,t}(s)\delta_{f_t^j(s)}
    \qquad
    \mu_t^\star\text{-a.e. }s.
\]
Hence
\(
    \operatorname{supp}\pi_t^\star(\cdot\mid s)
    \subseteq
    \{f_t^0(s),\ldots,f_t^q(s)\}
\)
for \(\mu_t^\star\)-a.e. \(s\), and therefore we proved that

\[
    |\operatorname{supp}\pi_t^\star(\cdot\mid s)|
    \leq q+1\leq a^\star+1\leq m+1
    \quad \mu_t^\star\text{-a.e. }s \text{ for every } t\in\N_0.
\]
\end{proof}

\subsection{Proof of Lemma~\ref{lem:affine_perturbation} ---
\nameref{lem:affine_perturbation}}

\begin{proof}
For every \(u<t\), the perturbed and original policies coincide up to time
\(u\). Hence
\(\gamma_u^{\pm,\varepsilon} = \gamma_u^\star,\)
so
\((V_{t,q_t})_u=0.\)

At time \(t\), the state marginal is still \(\mu_t^\star\), and therefore
\[
\gamma_t^{\pm,\varepsilon}(ds,da)
=
\mu_t^\star(ds)
\left(
\pi_t^\star(da\mid s)
\pm
\varepsilon q_t(da\mid s)
\right)
=
\gamma_t^\star(ds,da)
\pm
\varepsilon\zeta_t(ds,da).
\]
Thus
\((V_{t,q_t})_t=\zeta_t.\)
Define the local state perturbation of the next state marginal by
\[
\Delta\mu_{t+1}(B)
:=
\int_{K_t}
p_t(B\mid s,a)\,\zeta_t(ds,da).
\]
The balance equation then gives 
\(
\mu_{t+1}^{\pm,\varepsilon}
=
\mu_{t+1}^\star
\pm
\varepsilon\Delta\mu_{t+1}.
\)
At time \(t+1\), the policy kernel is again the fixed kernel
\(\pi_{t+1}^\star\). Hence
\[
\gamma_{t+1}^{\pm,\varepsilon}(ds,da)
=
\mu_{t+1}^{\pm,\varepsilon}(ds)
\pi_{t+1}^\star(da\mid s)
=
\gamma_{t+1}^\star(ds,da)
\pm
\varepsilon
\Delta\mu_{t+1}(ds)
\pi_{t+1}^\star(da\mid s).
\]
This defines \((V_{t,q_t})_{t+1}\).
Applying \(p_{t+1}\) to this local state--action perturbation gives a local state
perturbation \(\Delta\mu_{t+2}\) of the next state marginal, again linearly in
\(\varepsilon\). Since every later policy component is fixed, the same argument
continues recursively.

Therefore, for every \(u\ge t\), there exists a signed measure
\((V_{t,q_t})_u\), independent of \(\varepsilon\), such that
\[
\gamma_u^{\pm,\varepsilon}
=
\gamma_u^\star
\pm
\varepsilon(V_{t,q_t})_u.
\]
Consequently
\(
\Gamma^{\pm,\varepsilon}
=
\Gamma^\star
\pm
\varepsilon V_{t,q_t}.
\)
Since \(q_t\) is nontrivial,
\(\zeta_t\neq0\)
and hence
\(V_{t,q_t}\neq0.\)
\end{proof}

\subsection{Proof of Lemma~\ref{lem:earliest_time} ---
\nameref{lem:earliest_time}}

\begin{proof}
Suppose \(\sum_{i=1}^N c_iV_i=0\) and not all \(c_i\) vanish. Set \(t_0:=\min\{t_i:c_i\neq0\}\). From Lemma~\ref{lem:affine_perturbation}, we know that every two-sided direction originating strictly after \(t_0\) has zero \(t_0\)-component, so the \(t_0\)-component of the preceding equality is \(\sum_{i:t_i=t_0}c_i\zeta_i=0\). By the assumed linear independence of the family of signed measures \((\zeta_i)_{i:t_i=t_0}\), \(c_i=0\) for every \(i\) with \(t_i=t_0\), contradicting the definition of \(t_0\). Hence every \(c_i=0\).
\end{proof}

\subsection{Proof of Lemma~\ref{lem:span-two-sided-directions} ---
The Two-Sided Direction Space}

\begin{proof}
Clearly, \(0\in\mathcal T^\star\). Let
\(V_1,\ldots,V_N\in\mathcal T^\star\) and
\(\alpha_1,\ldots,\alpha_N\in\mathbb R\).
For each \(j=1,\ldots,N\), choose \(\varepsilon_j>0\)
such that \(\Gamma^\star\pm\varepsilon_jV_j\in\Lambda\).

Let \(V=\sum_{j=1}^N\alpha_jV_j\). If \(V=0\), then
\(V\in\mathcal T^\star\). Otherwise, set \(S:=\sum_{j=1}^N|\alpha_j|/\varepsilon_j>0.\) Choose \(0<\delta\leq S^{-1}\) and define \(\theta_j:=\delta|\alpha_j|/\varepsilon_j\), so \(\theta_j\geq0\) and \(\sum_j\theta_j\leq1\). For either sign, each point \(\Gamma^\star\pm\operatorname{sgn}(\alpha_j)\varepsilon_jV_j\) belongs to \(\Lambda\). Hence, by convexity of \(\Lambda\),
\[
    \left(1-\sum_{j=1}^N\theta_j\right)\Gamma^\star
    +
    \sum_{j=1}^N\theta_j
    \left(
        \Gamma^\star
        \pm\operatorname{sgn}(\alpha_j)\varepsilon_jV_j
    \right)
    \in\Lambda.
\]
The left-hand side is exactly \(\Gamma^\star\pm\delta V\). Thus, \(V\in\mathcal T^\star\) and hence \(\mathcal T^\star\)
is a linear subspace of \(E\).
\end{proof}

\subsection{Proof of Theorem~\ref{thm:dimension_bound} ---
\nameref{thm:dimension_bound}}

\begin{proof}
Suppose that \(N>a^\star\) and set \(\mathcal V:=\operatorname{span}\{V_1,\ldots,V_N\}\). For each \(i=1,\ldots,N\), the point \(\Gamma^\star\) lies in the relative interior of the segment joining \(\Gamma^\star-\varepsilon_iV_i\) and \(\Gamma^\star+\varepsilon_iV_i\) for some \(\varepsilon_i>0\). Since \(\mathcal C^\star\) is the minimal face of \(\Lambda\) containing \(\Gamma^\star\), both endpoints belong to \(\mathcal C^\star\). Hence \(V_i\in \mathcal V^\star=\operatorname{span}(\mathcal C^\star-\Gamma^\star)\), so \(\mathcal V\subseteq \mathcal V^\star\).

Recall the real-valued linear functionals
\(\ell_n:\mathcal V^\star\to\mathbb R,\text{ } n=1,\ldots,m,\) constructed in the proof of
Proposition~\ref{prop:dubins-flow}. Define
\[
L:\mathcal V\longrightarrow\mathbb R^{a^\star},
\qquad
L(V):=(\ell_n(V))_{n\in I^\star}.
\]
Because \(\dim\mathcal V=N>a^\star\), rank-nullity gives us a nonzero \(V\in\ker L\). By Lemma~\ref{lem:span-two-sided-directions}, there exists \(\delta>0\) such that \(\Gamma^\star\pm\delta V\in\Lambda\).  Since \(\Gamma^\star\) is their midpoint and \(\mathcal C^\star\) is a face containing \(\Gamma^\star\), both perturbed flows belong to \(\mathcal C^\star\) and, by the defining property of \(\ell_n\), we have
\[
R^n(\Gamma^\star\pm\delta V)
=
R^n(\Gamma^\star)\pm\delta\ell_n(V), \quad \forall n\in I^\star.
\]
For every active constraint \(n\in I^\star\), we have that \(\ell_n(V)=0\). Thus both perturbed flows satisfy \(R^n(\Gamma^\star\pm\delta V)=d_n\). For every inactive constraint, \(R^n(\Gamma^\star)>d_n\). Since there are only finitely many such constraints and each \(\ell_n(V)\) is finite, \(\delta\) may be decreased, if necessary, so that both perturbations continue to satisfy every inactive inequality. Hence \(\Gamma^\star\pm\delta V\in\Lambda_F\). These feasible flows are distinct and have midpoint \(\Gamma^\star\), contradicting \(\Gamma^\star\in\operatorname{ext}(\Lambda_F)\). Therefore \(N\leq a^\star\leq m\).
\end{proof}

\subsection{Proof of Corollary~\ref{cor:two-sided-direction-space} ---
\nameref{cor:two-sided-direction-space}}

\begin{proof}
Let \(V\in\mathcal T^\star\). By definition, there exists
\(\varepsilon>0\) such that
\(\Gamma^\star\pm\varepsilon V\in\Lambda\). Since
\(\mathcal C^\star\) is a face containing \(\Gamma^\star\),
both endpoints belong to \(\mathcal C^\star\). Hence
\(V\in\mathcal V^\star\), and therefore
\(\mathcal T^\star\subseteq\mathcal V^\star\).

Conversely, let \(\Gamma\in\mathcal C^\star\) with
\(\Gamma\neq\Gamma^\star\). By the characterization of the
minimal face used in Proposition~\ref{prop:dubins-flow},
there exist \(\widetilde\Gamma\in\Lambda\) and
\(\lambda\in(0,1)\) such that
\(
    \Gamma^\star
    =
    \lambda\Gamma+(1-\lambda)\widetilde\Gamma.
\)
Setting \(V:=\Gamma-\Gamma^\star\), we have
\[
    \Gamma^\star+V=\Gamma\in\Lambda,
    \qquad
    \Gamma^\star-\frac{\lambda}{1-\lambda}V
    =\widetilde\Gamma\in\Lambda.
\]
By convexity of \(\Lambda\), choosing
\(
    \varepsilon
    :=
    \min\left\{1,\frac{\lambda}{1-\lambda}\right\}
\)
gives \(\Gamma^\star\pm\varepsilon V\in\Lambda\).
Hence \(\Gamma-\Gamma^\star\in\mathcal T^\star\).
Consequently,
\(\mathcal C^\star-\Gamma^\star\subseteq\mathcal T^\star\).
Since \(\mathcal T^\star\) is a linear subspace by
Lemma~\ref{lem:span-two-sided-directions}, we obtain
\(\mathcal V^\star\subseteq\mathcal T^\star\), establishing
the desired equality.

The affine-hull characterization follows immediately, while
Theorem~\ref{thm:dimension_bound} gives
\[
    \dim\mathcal C^\star
    =
    \dim\mathcal V^\star
    =
    \dim\mathcal T^\star
    \leq a^\star\leq m.
\]
\end{proof}

\subsection{Proof of Lemma~\ref{lem:point-atoms} ---
\nameref{lem:point-atoms}}

\begin{proof}
For \(n\in\N\), let
\(
    A_n:=\{x\in X:\mu(\{x\})\geq1/n\}.
\)
Since \(\mu(X)=1\), \(A_n\) contains at most \(n\) points. Hence
\(
    \operatorname{At}(\mu)=\bigcup_{n\in\N}A_n
\)
is at most countable.

Now let \(A\) be a \(\mu\)-atom. Since \(X\) is standard Borel, it can
be endowed with a Polish topology generating its given Borel
\(\sigma\)-algebra.
Define the following finite Borel measure
\(
    \nu(B):=\mu(A\cap B)
\).
By \citet[Theorem~7.1.7]{bogachev:07}, \(\nu\) is Radon.

If \(\mu(\{x\})=0\) for every \(x\in A\), then \(\nu\) vanishes on
every singleton and is, therefore and by definition, diffused. By
\citet[Lemma~7.14.16]{bogachev:07}, every diffused Radon measure is
atomless, contradicting the fact that \(A\) is a \(\nu\)-atom.
Thus some \(x\in A\) satisfies \(\mu(\{x\})>0\). Since \(A\) is a
\(\mu\)-atom, necessarily
\(
    \mu(\{x\})=\mu(A)
\),
and hence
\(
    \mu(A\setminus\{x\})=0.
\)

Therefore every \(\mu\)-atom is concentrated, modulo a null set, at a
point of \(\operatorname{At}(\mu)\). It follows immediately that
\(\mu|_{X\setminus\operatorname{At}(\mu)}\) is nonatomic.
\end{proof}

\subsection{Proof of Theorem~\ref{thm:randomization_atomic} ---
\nameref{thm:randomization_atomic}}

\begin{proof}
Suppose by contradiction that, for some \(t\in\N_0\), genuine randomization occurs on a nonatomic measurable set \(B\subseteq\mathsf S_t\setminus\operatorname{At}(\mu_t^\star)\) with \(\mu_t^\star(B)>0\).
By Theorem~\ref{cor:finite_statewise_randomization},
\[
\pi_t^\star(da\mid s)
=
\sum_{j=0}^k
\beta_{j,t}(s)
\delta_{f_t^j(s)}(da),
\qquad
k\leq a^\star\leq m<\infty,
\]
for \(\mu_t^\star\)-almost every \(s\), where \(\beta_{j,t}\geq0\),
\(\sum_{j=0}^k\beta_{j,t}=1\) \(\mu_t^\star\)-a.e.
Removing from \(B\) the exceptional null set on which this representation may fail, we obtain a measurable set \(B_0\subseteq B\) such that
\(
\mu_t^\star(B_0)>0
\)
and the preceding representation holds for every \(s\in B_0\). Since \(B\) consists of states at which \(\pi_t^\star(\cdot\mid s)\) is non-Dirac, the same is true on \(B_0\).

For every \(i\neq j\), define
\(
B_{ij}
:=
\left\{
s\in B_0:
\beta_{i,t}(s)>0,\;
\beta_{j,t}(s)>0,\;
f_t^i(s)\neq f_t^j(s)
\right\}.
\)
These sets are measurable because the weights \(\beta_{j,t}\) and selectors \(f_t^j\) are measurable and the diagonal of \(\mathsf A_t\times\mathsf A_t\) is Borel.

At every \(s\in B_0\), the measure \(\pi_t^\star(\cdot\mid s)\) is non-Dirac. Hence at least two distinct actions receive positive probability, and therefore there exist indices \(i\neq j\) such that
\[
\beta_{i,t}(s)>0,\qquad
\beta_{j,t}(s)>0,\qquad
f_t^i(s)\neq f_t^j(s).
\]
Consequently,
\(
B_0
=
\bigcup_{i\neq j} B_{ij}.
\)
Since there are only finitely many pairs \((i,j)\) and \(\mu_t^\star(B_0)>0\), at least one of the sets \(B_{ij}\) has positive measure. Fix such a pair and set
\(
B':=B_{ij}.
\)

Thus, the same two deterministic components \(f_t^i\) and \(f_t^j\) are distinct and have positive coefficients throughout \(B'\). Positivity alone is not sufficient for a uniform two-sided perturbation, since the coefficients may approach zero. For \(n\in\N\), let us define
\[
B_n'
:=
\left\{
s\in B':
\beta_{i,t}(s)\geq\frac1n,\;
\beta_{j,t}(s)\geq\frac1n
\right\}.
\]
Since both coefficients are strictly positive at every point of \(B'\), we have that
\(
B'
=
\bigcup_{n\in\N}B_n'.
\)
Therefore, for some \(n\in\N\), the set \(B_n'\) has positive \(\mu_t^\star\)-measure. Fix such an \(n\). Now we can set
\(
G:=B_n',
\)
\(
\eta:=\frac1n,
\)
and note that
\(
\mu_t^\star(G)>0,
\)
and 
\(
\beta_{i,t}(s),\beta_{j,t}(s)\geq\eta
\text{ for every }s\in G.
\)

Because
\(
G\subseteq B\subseteq
\mathsf S_t\setminus\operatorname{At}(\mu_t^\star),
\)
Lemma~\ref{lem:point-atoms} implies that the restriction of \(\mu_t^\star\) to \(G\) is nonatomic. Hence, for every \(N\in\mathbb N\), we can use the fact that there exist pairwise disjoint measurable sets
\(
G_1,\ldots,G_N\subseteq G
\)
such that
\(
\mu_t^\star(G_\ell)>0, \text{ } \forall\ell=1,\ldots,N.
\)

For each \(\ell\), define the signed kernel
\[
q_t^\ell(da\mid s)
:=
\mathbf 1_{G_\ell}(s)
\left[
\delta_{f_t^i(s)}(da)
-
\delta_{f_t^j(s)}(da)
\right].
\]
Outside \(G_\ell\), the perturbation vanishes. On \(G_\ell\), it transfers probability mass between the two distinct admissible actions \(f_t^i(s)\) and \(f_t^j(s)\) for each \(s\in G_\ell\). Since both corresponding coefficients are at least \(\eta\), for every \(0<\varepsilon<\eta\),
\(
\pi_t^\star(\cdot\mid s)
\pm
\varepsilon q_t^\ell(\cdot\mid s)
\)
remains an admissible probability measure for every \(s\). Thus \(q_t^\ell\) is a local kernel perturbation.

Its associated local state--action perturbation is
\[
\zeta_\ell(ds,da)
=
\mathbf 1_{G_\ell}(s)\mu_t^\star(ds)
\left[
\delta_{f_t^i(s)}-\delta_{f_t^j(s)}
\right](da).
\]
Each \(\zeta_\ell\) is nonzero. Indeed, since \(f_t^i(s)\neq f_t^j(s)\) on \(G_\ell\), evaluating \(\zeta_\ell\) on the graph of \(f_t^i\) over \(G_\ell\) gives
\(
\zeta_\ell
\bigl(
\{(s,f_t^i(s)):s\in G_\ell\}
\bigr)
=
\mu_t^\star(G_\ell)>0.
\)

Moreover, \(\zeta_1,\ldots,\zeta_N\) are linearly independent because \(G_1,\ldots,G_N\) are pairwise disjoint. Indeed, if
\(
\sum_{\ell=1}^N c_\ell\zeta_\ell=0,
\)
then restricting this signed measure to \(G_\ell\times\mathsf A_t\), where \(\zeta_\ell\) is concentrated, yields
\(
c_\ell\zeta_\ell=0,
\)
and therefore \(c_\ell=0\) for every \(\ell=1,\ldots,N\).

By Lemma~\ref{lem:affine_perturbation}, these local perturbations generate two-sided perturbation directions
\(
V_1,\ldots,V_N
\)
and, since all of them originate at the same time \(t\), Lemma~\ref{lem:earliest_time} preserves their linear independence. As \(N\) is arbitrary, we may choose \(N>a^\star\), contradicting Theorem~\ref{thm:dimension_bound}.

Therefore genuine randomization cannot occur on a positive-measure subset of
\(
\mathsf S_t\setminus\operatorname{At}(\mu_t^\star).
\)
Hence \(\pi_t^\star(\cdot\mid s)\) is a Dirac measure for \(\mu_t^\star\)-almost every
\(s\notin\operatorname{At}(\mu_t^\star)\).
\end{proof}

\subsection{Proof of Lemma~\ref{lem:atom_dimension} ---
\nameref{lem:atom_dimension}}

\begin{proof}

Set \((t,s)\in\mathcal Z^\star\) and write
\(r:=r_t(s)\). We can then write
\(
    \pi_t^\star(\cdot\mid s)
    =
    \sum_{j=1}^r p_j\delta_{a_j},
\)
where all \(p_j>0\) and \(a_1,\ldots,a_r\) are distinct. The probability measure \(\pi_t^\star(\cdot\mid s)\) lies
in the relative interior of the \((r-1)\)-dimensional
probability simplex
\(
    \Delta:=
    \operatorname{conv}\{\delta_{a_1},\ldots,\delta_{a_r}\},
\)
with barycentric coordinates \((p_1,\ldots,p_r)\).
The direction space of its affine hull consists of
zero-mass signed measures concentrated on
\(\{a_1,\ldots,a_r\}\). Choosing \(a_r\) as a reference
action, a basis of this space is given by the elementary
contrasts
\(
    \delta_{a_j}-\delta_{a_r},
    \, j=1,\ldots,r-1.
\)
Localizing these contrasts at the state \(s\), we can define
\[
    q_{t,s}^j(da\mid x)
    :=
    \mathbf 1_{\{s\}}(x)
    \bigl(
        \delta_{a_j}(da)-\delta_{a_r}(da)
    \bigr),
    \qquad
    j=1,\ldots,r-1.
\]
Given any \(j=1,\ldots,r-1\) and since
\(p_j,p_r>0\), we can choose a sufficiently small \(\varepsilon>0\) such that
\(
    \varepsilon<\min\{p_j,p_r\}
\)
and \(\pi_t^\star\pm\varepsilon q_{t,s}^j\) are still probability measures. Hence every \(q_{t,s}^j\) is a local kernel perturbation where, for each \(j\), the positive sign transfers probability mass from
\(a_r\) to \(a_j\), while the negative sign transfers it back.

The associated time-\(t\) local state--action perturbations are
\[
    \zeta_j
    =
    \mu_t^\star(\{s\})\,
    \delta_s\otimes
    (\delta_{a_j}-\delta_{a_r}),
    \qquad
    j=1,\ldots,r-1.
\]
If
\(
    \sum_{j=1}^{r-1}c_j\zeta_j=0,
\)
then, since \(\mu_t^\star(\{s\})>0\),
\(
    \sum_{j=1}^{r-1}
    c_j(\delta_{a_j}-\delta_{a_r})=0.
\)
Evaluating this signed measure on the singleton \(\{a_j\}\) gives
\(c_j=0\) for every \(j=1,\ldots,r-1\). Therefore
\(\zeta_1,\ldots,\zeta_{r-1}\) are linearly independent.
Lemma~\ref{lem:affine_perturbation} propagates them into two-sided directions and Lemma~\ref{lem:earliest_time} preserves
their linear independence.
\end{proof}

\subsection{Proof of Theorem~\ref{thm:global_randomization} ---
\nameref{thm:global_randomization}}

\begin{proof}
By Theorem~\ref{thm:randomization_atomic},
\(\pi_t^\star(\cdot\mid s)\) is a Dirac measure for
\(\mu_t^\star\)-almost every
\(s\notin\operatorname{At}(\mu_t^\star)\). At every randomized
atomic state--time pair \((t,s)\in\mathcal Z^\star\),
Lemma~\ref{lem:atom_dimension} produces
\(r_t(s)-1\) linearly independent two-sided directions.
Directions associated with distinct state--time atoms at the same time are linearly independent because their originating
local state--action perturbations are concentrated on
pairwise disjoint measurable sets, while
directions arising at distinct times remain independent by
Lemma~\ref{lem:earliest_time}.

Suppose that
\(
    D=d_{\rm rnd}(\pi^\star)>\dim\mathcal T^\star.
\)
Since \(D\) is a countable sum of nonnegative integers, there exists a
finite collection of state--time atoms for which the
corresponding partial sum
\(
    \sum_{(t,s)}
    \bigl(r_t(s)-1\bigr)
\)
is strictly larger than \(\dim\mathcal T^\star\). Applying
Lemma~\ref{lem:atom_dimension} at these finitely many pairs and using
the preceding independence observations produces more than
\(\dim\mathcal T^\star\) linearly independent two-sided perturbation directions through
\(\Gamma^\star\), which is a contradiction and hence
\(
    D\leq \dim\mathcal T^\star.
\)
Moreover, every pair \((t,s)\in\mathcal Z^\star\) contributes
at least one unit to \(D\), since \(r_t(s)-1\geq1\).
Consequently,
\(
    |\mathcal Z^\star|
    \leq D
    \leq \dim\mathcal T^\star
    \leq a^\star
    \leq m.
\)
In particular, \(\mathcal Z^\star\) is finite. 

We now seek to prove the reverse inequality,
\(
    \dim\mathcal T^\star\leq D.
\)
Let \(V=(V_t)_{t\in\N_0}\in\mathcal T^\star\) and denote
by \(\nu_t\) the signed state marginal of \(V_t\).
By definition, there exists \(\varepsilon>0\) such that
\(\Gamma^\star\pm\varepsilon V\in\Lambda\).
In particular,
\(
    \gamma_t^\star\pm\varepsilon V_t\geq0,
    \,\forall t\in\N_0,
\)
which implies
\(
    V_t\ll\gamma_t^\star
\)
and
\(
    \nu_t\ll\mu_t^\star.
\)
Furthermore, subtracting the flow balance equations for
the two perturbed flows yields
\[
    \nu_0=0,
    \qquad
    \nu_{t+1}(C)
    =
    \int_{K_t}p_t(C\mid s,a)\,V_t(ds,da),
    \quad
    C\in\mathcal B(\mathsf S_{t+1}),\ t\in\N_0.
\]

For every \(t\in\N_0\), define the signed measure
\(
    \zeta_t^V(ds,da)
    :=
    V_t(ds,da)
    -
    \nu_t(ds)\pi_t^\star(da\mid s).
\)
Thus, \(\zeta_t^V\) has zero state marginal and captures
the part of \(V_t\) that is not accounted for by the
variation of the state marginal alone.
Since \(V_t\ll\gamma_t^\star\), let
\(g_t:=dV_t/d\gamma_t^\star\) denote the corresponding
Radon--Nikodym derivative. Then,
\(
    V_t(ds,da)
    =
    g_t(s,a)\mu_t^\star(ds)\pi_t^\star(da\mid s).
\)
Taking the state marginal gives
\(
    \nu_t(ds)
    =
    \left(
        \int_{\mathsf A_t}
        g_t(s,b)\pi_t^\star(db\mid s)
    \right)
    \mu_t^\star(ds).
\)
Therefore,
\[
    \zeta_t^V(ds,da)
    =
    \left(
        g_t(s,a)
        -
        \int_{\mathsf A_t}
        g_t(s,b)\pi_t^\star(db\mid s)
    \right)
    \gamma_t^\star(ds,da).
\]
Whenever \(\pi_t^\star(\cdot\mid s)\) is a Dirac measure,
the expression in parentheses vanishes
\(\pi_t^\star(\cdot\mid s)\)-almost everywhere.
Since \(\pi_t^\star\) is deterministic
\(\mu_t^\star\)-almost everywhere outside its randomized
state atoms, \(\zeta_t^V\) is concentrated on the state
fibers corresponding to the pairs
\((t,s)\in\mathcal Z^\star\).

For each \((t,s)\in\mathcal Z^\star\), define
\(
    \mathcal W_{t,s}
    :=
    \left\{
        \eta\in\mathcal M(\mathsf A_t):
        \eta\ll\pi_t^\star(\cdot\mid s),\
        \eta(\mathsf A_t)=0
    \right\}.
\)
This is the direction space of the local probability
simplex at \((t,s)\), and hence
\(
    \dim\mathcal W_{t,s}=r_t(s)-1.
\)
Since \(\zeta_t^V\ll\gamma_t^\star\) and
\(\zeta_t^V\) has zero state marginal, we have
\(
    \zeta_t^V(\{s\}\times\cdot)\in\mathcal W_{t,s}.
\)

Consider the linear mapping
\[
    J:
    \mathcal T^\star
    \longrightarrow
    \bigoplus_{(t,s)\in\mathcal Z^\star}\mathcal W_{t,s},
    \qquad
    J(V)
    :=
    \left(
        \zeta_t^V(\{s\}\times\cdot)
    \right)_{(t,s)\in\mathcal Z^\star}.
\]
We claim that \(J\) is injective.
Indeed, if \(J(V)=0\), the concentration property of
\(\zeta_t^V\) established above implies
\(\zeta_t^V=0\) for every \(t\in\N_0\).
Therefore,
\(
    V_t(ds,da)
    =
    \nu_t(ds)\pi_t^\star(da\mid s),
    \,\forall t\in\N_0.
\)
Since \(\nu_0=0\), we have \(V_0=0\).
The perturbed flow balance equations computed above for the signed state marginals of \(V\) then yield
\(\nu_1=0\), and hence \(V_1=0\).
Proceeding recursively gives \(V_t=0\) for every
\(t\in\N_0\), so that \(V=0\).
By the injectivity of \(J\), it follows that
\[
    \dim\mathcal T^\star
    \leq
    \sum_{(t,s)\in\mathcal Z^\star}
    \dim\mathcal W_{t,s}
    =
    \sum_{(t,s)\in\mathcal Z^\star}
    \bigl(r_t(s)-1\bigr)
    =
    D.
\]
Combining both inequalities with
Corollary~\ref{cor:two-sided-direction-space} gives
\(
    |\mathcal Z^\star|
    \leq D
    =
    \dim\mathcal T^\star
    =
    \dim\mathcal C^\star
    \leq a^\star
    \leq m.
\)
Finally, the \(D\) linearly independent two-sided
directions constructed from the elementary local kernel
perturbations constitute a basis of \(\mathcal T^\star\).

It remains to construct an equivalent Markov policy whose
kernels are Dirac measures at every state--time pair
outside \(\mathcal Z^\star\). For each \(t\in\N_0\), choose a
measurable \(\mu_t^\star\)-null set \(N_t\) such that
\(\pi_t^\star(\cdot\mid s)\) is Dirac for every
\(
    s\notin
    \operatorname{At}(\mu_t^\star)\cup N_t,
\)
and let \(\widetilde f_t\) be an admissible measurable selector of
\(\Psi_t\). Define
\[
    \overline\pi_t^\star(\cdot\mid s)
    :=
    \begin{cases}
        \pi_t^\star(\cdot\mid s),
        & s\notin N_t,\\[1mm]
        \delta_{\widetilde f_t(s)},
        & s\in N_t.
    \end{cases}
\]
Then \(\overline\pi^\star\) is an admissible Markov policy and induces
the same flow as \(\pi^\star\). Indeed, the initial marginal remains
\(p_{\mathrm{init}}=\mu_0^\star\). If the state marginal at time \(t\) is
\(\mu_t^\star\), then
\(\overline\pi_t^\star=\pi_t^\star\)
\(\mu_t^\star\)-almost everywhere, and hence both kernels induce the
same state--action marginal \(\gamma_t^\star\). The balance equation
then yields the same next state marginal \(\mu_{t+1}^\star\).
Induction over \(t\) therefore gives the same flow
\(\Gamma^\star\).

Finally, a \(\mu_t^\star\)-null set \(N_t\) cannot contain
any point atom. Thus, the modification leaves the policy
unchanged at every point atom and, in particular, preserves
both \(D\) and \(\mathcal Z^\star\). Consequently,
\(\overline\pi_t^\star(\cdot\mid s)\) is Dirac at every
state--time pair outside \(\mathcal Z^\star\), as claimed.
\end{proof}

\subsection{Proof of Corollary~\ref{cor:extreme-feasible-rank} ---
\nameref{cor:extreme-feasible-rank}}

\begin{proof}
Suppose first that \(\Gamma\in\operatorname{ext}(\Lambda_F)\).
Theorems~\ref{thm:randomization_atomic}
and~\ref{thm:global_randomization} establish the first
two conditions.

Now suppose that the first two conditions hold,
independently of whether \(\Gamma\) is extreme.
The previous discussion justifies that
\(
    \dim\mathcal T_\Gamma
    =
    \dim\mathcal C_\Gamma
    =
    D_\Gamma
\)
and the elementary propagated directions
\(V_1,\ldots,V_{D_\Gamma}\) constitute a basis of
\(\mathcal T_\Gamma\).

Since \(M_\Gamma\) is the matrix representation of
\(\mathrm d\mathcal R_\Gamma(\Gamma)\) with respect
to this basis, we have
\(
    \operatorname{rank}
    \bigl(\mathrm d\mathcal R_\Gamma(\Gamma)\bigr)
    =
    \operatorname{rank}(M_\Gamma).
\)
Let \(
    \mathcal T_{\Gamma,F}
    :=
    \left\{
        V\in E:
        \text{there exists }\varepsilon>0
        \text{ such that }
        \Gamma\pm\varepsilon V\in\Lambda_F
    \right\}
\) be the space of two-sided perturbation directions through
\(\Gamma\) in the constrained flow set.
We claim that
\(
    \mathcal T_{\Gamma,F}
    =
    \ker\mathrm d\mathcal R_\Gamma(\Gamma).
\)

Indeed, let \(V\in\mathcal T_{\Gamma,F}\).
Then there exists \(\varepsilon>0\) such that
\(\Gamma\pm\varepsilon V\in\Lambda_F\).
In particular, \(V\in\mathcal T_\Gamma\).
Since \(\Gamma\) is the midpoint of the two perturbed
flows and \(\mathcal C_\Gamma\) is a face of \(\Lambda\)
containing \(\Gamma\), both perturbed flows belong to
\(\mathcal C_\Gamma\).
For every \(n\in I_\Gamma\), feasibility and the
affineness of the constraint functionals yield
\(
    d_n
    \leq
    R^n(\Gamma\pm\varepsilon V)
    =
    d_n\pm\varepsilon\ell_{n,\Gamma}(V).
\)
Consequently,
\(\ell_{n,\Gamma}(V)=0\) for every \(n\in I_\Gamma\),
and hence
\(
    \mathrm d\mathcal R_\Gamma(\Gamma)[V]=0.
\)
This establishes that
\(
    \mathcal T_{\Gamma,F}
    \subseteq
    \ker\mathrm d\mathcal R_\Gamma(\Gamma).
\)

Conversely, let
\(V\in\ker\mathrm d\mathcal R_\Gamma(\Gamma)\).
Since \(V\in\mathcal T_\Gamma\), there exists
\(\varepsilon>0\) such that
\(\Gamma\pm\varepsilon V\in\Lambda\) and both perturbed
flows belong to \(\mathcal C_\Gamma\).
By the exact first-order expansion of
\(\mathcal R_\Gamma\), we have
\(
    \mathcal R_\Gamma(\Gamma\pm\varepsilon V)
    =
    \mathcal R_\Gamma(\Gamma).
\)
Thus, every active constraint remains satisfied.
Furthermore, for every inactive constraint
\(n\notin I_\Gamma\), we have
\(R^n(\Gamma)>d_n\).
Since the constraint functionals are finite-valued and
affine on \(\mathcal C_\Gamma\) and there are only
finitely many inactive constraints, we may decrease
\(\varepsilon\), if necessary, so that
\(
    \varepsilon|\ell_{n,\Gamma}(V)|
    <
    R^n(\Gamma)-d_n,
    \,\forall n\notin I_\Gamma.
\)
It follows that
\(\Gamma\pm\varepsilon V\in\Lambda_F\) and hence
\(V\in\mathcal T_{\Gamma,F}\).
We can conclude that \(
    \mathcal T_{\Gamma,F}
    =
    \ker\mathrm d\mathcal R_\Gamma(\Gamma).
\)

By the midpoint characterization of extreme points,
\[
    \Gamma\in\operatorname{ext}(\Lambda_F)
    \quad\Longleftrightarrow\quad
    \mathcal T_{\Gamma,F}=\{0\}
    \quad\Longleftrightarrow\quad
    \ker\mathrm d\mathcal R_\Gamma(\Gamma)=\{0\}
    \quad\Longleftrightarrow\quad
    \operatorname{rank}(M_\Gamma)=D_\Gamma,
\]
where the last equivalence follows from the rank-nullity
theorem. This establishes the stated characterization.

Finally, applying the geometric argument in the proof of
Corollary~\ref{cor:two-sided-direction-space} to the
convex set \(\Lambda_F\), we obtain
\(
    \dim\mathcal C_{\Gamma,F}
    =
    \dim\mathcal T_{\Gamma,F}.
\)
Combining this equality with the
rank-nullity theorem yields
\(
    \dim\mathcal C_{\Gamma,F}
    =
    \dim\ker\mathrm d\mathcal R_\Gamma(\Gamma)
    =
    D_\Gamma-\operatorname{rank}(M_\Gamma),
\).
\end{proof}

\subsection{Proof of Corollary~\ref{cor:nonatomic_deterministic} ---
Sufficiency of Deterministic Markov Policies under Nonatomic Dynamics}

\begin{proof}
Let us show that every
state marginal \(\mu_t^\star\) is nonatomic. By assumption,
\(\mu_0^\star=p_{\mathrm{init}}\) is nonatomic. Moreover, for every \(t\in\N_0\) and
\(x\in\mathsf S_{t+1}\), the balance equations give
\[
    \mu_{t+1}^\star(\{x\})
    =
    \int_{\mathsf S_t\times\mathsf A_t}
    p_t(\{x\}\mid s,a)\,
    \gamma_t^\star(ds,da)
    =
    0,
\]
since \(p_t(\cdot\mid s,a)\) is nonatomic. Hence, by Lemma~\ref{lem:point-atoms},
\(\mu_t^\star\) is nonatomic for every \(t\in\N_0\).
Consequently, \(\mathcal Z^\star=\varnothing\) and \(\pi^\star\), i.e. the equivalent optimal Markov policy given by Theorem~\ref{thm:global_randomization}, is therefore
deterministic.
\end{proof}

\subsection{Proof of Proposition~\ref{prop:constant_kernel_decomposition} ---
\nameref{prop:constant_kernel_decomposition}}

\begin{proof}
Consider a randomized state--time pair
\(z_\ell=(t_\ell,s_\ell)\in\mathcal Z^\star.\)
The \(\ell\)-th projection
\(\operatorname{pr}_\ell:P\to\Delta_\ell\)
is affine. Therefore
\[
\pi_{t_\ell}^\star(\cdot\mid s_\ell)=
p_\ell
=
\operatorname{pr}_\ell(x^\star)
=
\sum_{j=1}^N
\lambda_j
\operatorname{pr}_\ell(v^j)
=
\sum_{j=1}^N
\lambda_j
v^j_\ell
=\sum_{j=1}^N
\lambda_j
x^\ell_{k_\ell(j)}=
\sum_{j=1}^N
\lambda_j
\delta_{a_{\ell,k_\ell(j)}},
\]
where \(k_\ell(j)\in\{1,\ldots,r_\ell\}\) is determined by the vertex we may get from projecting \(v^j\) on the \(\ell\)-th local probability simplex. Either way, we obtain the main result by observing that, by definition, \(f_{t_\ell}^{v^j}(s_\ell)=a_{\ell,k_\ell(j)}, \forall v^j\in\{v^1,\ldots,v^N\}\).

It is interesting to notice that the coefficients
\(\lambda_j\), \(j=1,\ldots,N\), are the weights (also called generalized barycentric coordinates) of a convex
representation of \(x^\star\) in the simplotope \(P\) but if we project onto the
\(\ell\)-th simplex different global vertices of \(P\) may
collapse instead to the same vertex of \(\Delta_\ell\). More precisely,
for each \(k=1,\ldots,r_\ell\), we can define
\(
    J_{\ell,k}
    :=
    \left\{
        j\in\{1,\ldots,N\}:
        k_\ell(j)=k
    \right\} = \{j\in\{1,\ldots,N\}:v_\ell^j=x_k^\ell\}.
\)
Grouping together all vertices with the same \(\ell\)-th component
gives
\[
    p_\ell
    =
    \sum_{j=1}^N
    \lambda_j x^\ell_{k_\ell(j)}
    =
    \sum_{k=1}^{r_\ell}
    \left(
        \sum_{j\in J_{\ell,k}}\lambda_j
    \right)x^\ell_k.
\]
Recall that
\(
    x^\ell_1,\ldots,x^\ell_{r_\ell}
\)
form an affine basis for the \(\ell\)-th local probability simplex and thus the barycentric coordinates of
\(p_\ell\) are unique with respect to that affine basis. Consequently,
we obtain the desired relation,
\[
    p_{\ell,k}
    =
    \sum_{j\in J_{\ell,k}}\lambda_j,
    \qquad
    k=1,\ldots,r_\ell.
\]
Thus the probability assigned by \(\pi^\star\) to the action
\(a_{\ell,k}\) is exactly the sum of the global weights
\(\lambda_j\) of those vertices \(v^j\) which select that action at
the randomized state--time pair \(z_\ell\).

For every state--time pair \((t,s)\not\in\mathcal Z^\star\),
by construction, 
\(
\sum_{j=1}^N
\lambda_j\delta_{f_t^{v^j}(s)}
= \delta_{g_t(s)} =
\pi_t^\star(\cdot\mid s).
\) Hence the same representation
holds there as well, proving the result.
\end{proof}

\subsection{Proof of Theorem~\ref{thm:staircase} ---
\nameref{thm:staircase}}

\begin{proof}
We first prove the convex representation. Fix a simplex factor
\(\ell\in\{1,\ldots,L\}\) and a vertex
\(x_k^\ell\), \(k\in\{1,\ldots,r_\ell\}\).
By construction, the \(\ell\)-th component of the staircase equals
\(x_k^\ell\) throughout the interval
\(
    [C_{\ell,k-1},C_{\ell,k}).
\)
Thresholds belonging to the other factors may subdivide this interval,
but they do not change its total length. In particular, coinciding
global thresholds give rise to intermediate staircase vertices
associated with empty intervals and hence with zero coefficients. Since
\(\lambda_j=c_{j+1}-c_j\), it follows that
\[
    \sum_{\{j:\,v_\ell^j=x_k^\ell\}}
    \lambda_j
    =
    C_{\ell,k}-C_{\ell,k-1}
    =
    p_{\ell,k}.
\]
Therefore, as in the proof of Proposition~\ref{prop:constant_kernel_decomposition},
\[
    \operatorname{pr}_\ell
    \left(
        \sum_{j=0}^{D}\lambda_jv^j
    \right)
    =
    \sum_{j=0}^{D}\lambda_jv_\ell^j
    =
    \sum_{k=1}^{r_\ell}
    \left(
        \sum_{\{j:\,v_\ell^j=x_k^\ell\}}
        \lambda_j
    \right)x_k^\ell
    =
    \sum_{k=1}^{r_\ell}
    p_{\ell,k}x_k^\ell
    =
    p_\ell.
\]
Since this holds for every factor \(\ell\), it follows that
\(
    \sum_{j=0}^{D}\lambda_jv^j
    =
    (p_1,\ldots,p_L)
    =
    x^\star.
\)
Furthermore, the ordering of the thresholds gives
\(
    0=c_0\leq c_1\leq\cdots\leq c_D\leq c_{D+1}=1,
\)
and hence
\(
    \lambda_j=c_{j+1}-c_j\geq0,
\)
while telescoping yields
\(
    \sum_{j=0}^{D}\lambda_j
    =
    \sum_{j=0}^{D}(c_{j+1}-c_j)
    =
    c_{D+1}-c_0
    =
    1.
\)

By construction, \(v^{j-1}\) and \(v^j\) agree in every factor except
\(\ell_j\), where
\(
    x_{k_j}^{\ell_j}
    \text{ is replaced by }
    x_{k_j+1}^{\ell_j}.
\)
The two latter points are distinct vertices of the simplex
\(\Delta_{\ell_j}\) and hence are joined by an edge of that
simplex. Therefore \(v^{j-1}\) and \(v^j\) are joined by an edge of
the simplotope \(P\).
Moreover, within every factor \(\ell\), the construction visits the
vertices only in the order
\(
    x_1^\ell,
    x_2^\ell,
    \ldots,
    x_{r_\ell}^\ell
\)
and never returns to a previously visited one. Hence no global vertex
can be repeated and
\(
    v^0,v^1,\ldots,v^D
\)
is a simple path in \(G(P)\).

Finally, for every simplex factor \(\ell\), the vectors
\(
    x_{k+1}^\ell-x_k^\ell,
    \,
    k=1,\ldots,r_\ell-1,
\)
are linearly independent because
\(x_1^\ell,\ldots,x_{r_\ell}^\ell\) are affinely independent.
Directions belonging to different factors lie in distinct components
of the Cartesian product. Hence the \(D\) successive directions
\(
    v^j-v^{j-1},
    \,
    j=1,\ldots,D,
\)
are linearly independent. It follows that
\(v^0,\ldots,v^D\) are affinely independent and therefore \(\Sigma\) is a simplex such that 
\(
    \dim\Sigma
    =
    D
    =
    \dim P\leq a^\star \leq m.
\)
\end{proof}

\subsection{Proof of Theorem~\ref{prop:minimal_paths_are_staircases} ---
\nameref{prop:minimal_paths_are_staircases}}

\begin{proof}
Let
\(
    v^0-v^1-\cdots-v^D
\)
be a simple path whose convex hull is full-dimensional in \(P\)
and let \(n_\ell\) be the number of its edges that change the
\(\ell\)-th factor. Since an edge of the Cartesian product changes
exactly one simplex factor,
\(
    \sum_{\ell=1}^L n_\ell=D.
\)
Since the path simplex is full-dimensional in \(P\), its
projection onto each factor \(\Delta_\ell\) must also be
full-dimensional in that factor. Therefore, the projected
path must visit all \(r_\ell\) vertices of \(\Delta_\ell\),
which requires at least \(r_\ell-1\) moves. Hence
\(
    n_\ell\geq r_\ell-1.
\)
Since
\[
    D
    =
    \sum_{\ell=1}^L(r_\ell-1)
    =
    \sum_{\ell=1}^L n_\ell,
\]
equality must hold for every factor:
\(
    n_\ell=r_\ell-1.
\)

Since the projected path visits all \(r_\ell\) vertices
of \(\Delta_\ell\) in exactly \(r_\ell-1\) moves, it visits
each vertex exactly once, disregarding the steps in which
the \(\ell\)-th component remains unchanged.
Their order of appearance defines a local permutation
\(\sigma_\ell\in\mathfrak S_{r_\ell}\) and hence a local
vertex ordering
\[
    x_{\sigma_\ell(1)}^\ell,\ldots,
    x_{\sigma_\ell(r_\ell)}^\ell.
\]
The original path is precisely an interleaving of the successive moves
in these local orders and hence, due to Remark \ref{rem:other-staircase-simplices}, its convex hull is a maximal simplex
of the corresponding staircase triangulation.

It remains to characterize the essential degeneracy locus.
Fix \(x\in\operatorname{relint}P\). If
\(
    x\notin\mathfrak D_P^\sigma
\)
for some \(\sigma\in\mathfrak S\), then none of the inter-factor thresholds collide,
so \(x\) lies in the relative interior of a unique maximal simplex of
that staircase triangulation. Its \(D+1\) vertices form a simple path and therefore
\(
    x\notin\mathcal E_P.
\)
Conversely, if \(x\notin\mathcal E_P\), then \(x\) lies in the relative
interior of some full-dimensional \(D+1\)-vertex path simplex. By the first part of the proof, this simplex is maximal
in the staircase triangulation associated with some collection of
local orderings \(\sigma\). Hence
\(
    x\notin\mathfrak D_P^\sigma.
\)
The two implications show that
\[
    x\notin\mathcal E_P
    \quad\Longleftrightarrow\quad
    \exists\,\sigma\in\mathfrak S
    \text{ such that }
    x\notin\mathfrak D_P^\sigma.
\]
Equivalently, by negation, we arrive at the desired characterization of the essential degeneracy locus.
\end{proof}

\subsection{Proof of Lemma~\ref{lem:nonstat-residual-pivot} ---
\nameref{lem:nonstat-residual-pivot}}

\begin{proof}
Let
\(
    I(\pi,f)
    :=
    \{z\in\mathcal Z_\pi:q^f(z)>0\}
\)
be the set of active randomized state--time atoms, reached with positive probability
under the deterministic restriction \(\delta_f\), over which
the minimum defining \(\alpha\) is taken.
Since \(d_{\rm rnd}(\pi)>0\), the set of active atoms
\(\mathcal Z_\pi\) is nonempty, and hence the earliest active time
\(
    \tau(\pi)
    :=
    \min\{t:(t,s)\in\mathcal Z_\pi
              \text{ for some }s\in\mathsf S_t\}
\)
is well defined. Because \(\pi\) and every deterministic restriction
\(\delta_f\) make the same decisions before \(\tau(\pi)\), their
state marginals at that time coincide, that is, 
\(
    \mu_{\tau(\pi)}^f
    =
    \mu_{\tau(\pi)}^\pi.
\)
Moreover, if \(z=(\tau(\pi),s)\in\mathcal Z_\pi\), since \(\pi\) is a
residual policy, we have that
\(
    q^f(z)
    =
    \mu_{\tau(\pi)}^f(\{s\})
    =
    \mu_{\tau(\pi)}^\pi(\{s\})
    >0.
\)
Thus every active state--time atom at the earliest active time belongs to
\(I(\pi,f)\). Therefore, \(I(\pi,f)\) is nonempty and it is also finite because
\(\mathcal Z_\pi\subseteq\mathcal Z^\star\), making \(\alpha\) well defined.

Every ratio indexed by \(I(\pi,f)\) is strictly positive, since
\(f_t(s)\in\mathcal A_\pi(z)\). At an active state--time atom
\(z=(\tau(\pi),s)\) of the earliest active time, the reachability
factor is equal to one and hence
\[
    \rho_z(\pi,f)
    =
    \pi_{\tau(\pi)}
    \bigl(
        \{f_{\tau(\pi)}(s)\}\mid s
    \bigr)
    \in(0,1),
\]
where the strict upper bound follows from
\(|\mathcal A_\pi(z)|\geq2\). Consequently,
\(
    0<\alpha<1.
\)
Since the minimum is attained on the finite nonempty set \(I(\pi,f)\),
by definition, \(G\neq\varnothing\).

Let us define
\[
    \zeta
    :=
    \Gamma^\pi-\alpha\Gamma^f
    =
    (\zeta_t)_{t\in\N_0}\in E,
    \qquad
    \zeta_t
    :=
    \gamma_t^\pi-\alpha\gamma_t^f,
    \qquad
    \eta_t
    :=
    \mu_t^\pi-\alpha\mu_t^f,
\]
where \(\zeta\) is the
unnormalized residual obtained after subtracting
\(\alpha\Gamma^f\) from \(\Gamma^\pi\) and,
by linearity of marginalization, \(\eta_t\) is the
\(\mathsf S_t\)-marginal of \(\zeta_t\) for each \(t\in\N_0\). We want to show recursively that
\(\zeta_t\) and \(\eta_t\) are nonnegative measures for every time \(t\).

Initially,
\(
    \eta_0
    =
    (1-\alpha)p_{\mathrm{init}}
    \geq0.
\)
Suppose that \(\eta_t\geq0\), and set
\(
    \tilde{B}_t
    :=
    \{s:(t,s)\in\mathcal Z_\pi\}.
\)
The set \(\tilde{B}_t\) is finite. On \(\mathsf S_t\setminus \tilde{B}_t\), since \(\delta_f\) is a deterministic restriction of \(\pi\), we have 
\(
    \pi_t(\cdot\mid s)
    =
    \delta_{f_t(s)}(\cdot).
\)
Hence
\(
    \zeta_t(ds,da)
    =
    \eta_t(ds)\delta_{f_t(s)}(da)
\)
on
\((\mathsf S_t\setminus\tilde B_t)\times\mathsf A_t\), and is therefore
nonnegative there.

Now fix an active state-time atom \(z=(t,s)\in\mathcal Z_\pi\). On the fiber
\(\{s\}\times\mathsf A_t\),
\[
    \zeta_t(\{s\}\times da)
    =
    \mu_t^\pi(\{s\})\pi_t(da\mid s)
    -
    \alpha q^f(z)\delta_{f_t(s)}(da).
\]
Every action in
\(\mathcal A_\pi(z)\setminus\{f_t(s)\}\)
keeps its original strictly positive mass since the second term vanishes. At the selected action,
\(
    \zeta_t
    \bigl(
        \{s\}\times\{f_t(s)\}
    \bigr)
    =
    \gamma_t^\pi
    \bigl(
        \{s\}\times\{f_t(s)\}
    \bigr)
    -
    \alpha q^f(z).
\)
If \(q^f(z)=0\), this quantity is immediately nonnegative. If
\(q^f(z)>0\), then by definition of \(\alpha\),
\[
    \alpha
    \leq
    \rho_z(\pi,f)
    =
    \frac{
        \gamma_t^\pi
        (\{s\}\times\{f_t(s)\})
    }{
        q^f(z)
    },
\]
which gives the same conclusion. Since
\(\pi_t(\cdot\mid s)\) is supported on the finite set
\(\mathcal A_\pi(z)\), these atomwise inequalities imply that
\(\zeta_t\) is nonnegative on the entire fiber
\(\{s\}\times\mathsf A_t\). Combining the finitely many active fibers
with their complement yields
\(
    \zeta_t\geq0.
\)

Using the balance equations for \(\Gamma^\pi\) and \(\Gamma^f\), for
every \(C\in\mathcal B(\mathsf S_{t+1})\),
\[
    \eta_{t+1}(C)
    =
    \int_{K_t}
    p_t(C\mid s,a)\,\zeta_t(ds,da)
    \geq0.
\]
Thus \(\eta_t\geq0\) implies first \(\zeta_t\geq0\) and then
\(\eta_{t+1}\geq0\). Starting from \(\eta_0\geq0\), both sequences
are therefore nonnegative for every \(t\in\N_0\).
Furthermore, for any \(\alpha'>\alpha\), choosing
\(z=(t,s)\in G\) gives
\(
    (\gamma_t^\pi-\alpha'\gamma_t^f)
    (\{s\}\times\{f_t(s)\})
    =
    (\alpha-\alpha')q^f(z)<0.
\)
Thus \(\alpha\) is the largest coefficient for which the
unnormalized residual flow is coordinatewise nonnegative.

Since both \(\gamma_t^\pi\) and \(\gamma_t^f\) are probability measures,
\(
    \zeta_t(\mathsf S_t\times\mathsf A_t)
    =
    1-\alpha.
\)
Hence
\(
    \overline\gamma_t
    :=
    \frac{\zeta_t}{1-\alpha}
\)
is a probability measure concentrated on \(K_t\), with state marginal
\(
    \overline\mu_t
    :=
    \frac{\eta_t}{1-\alpha}.
\)
In particular, \(\overline\mu_0=p_{\mathrm{init}}\), and the preceding balance
identity gives
\[
    \overline\mu_{t+1}(C)
    =
    \int_{K_t}
    p_t(C\mid s,a)\,
    \overline\gamma_t(ds,da).
\]
Proposition~\ref{prop:flow-characterization} implies that the normalized residual is itself an attainable flow
\(
    \overline\Gamma
    =
    (\overline\gamma_t)_{t\geq0}
    \in\Lambda
\),
which is induced by a Markov policy \(\overline\pi\) such that \(
    \zeta_t(ds,da)
    =
    \eta_t(ds)\overline\pi_t(da\mid s)
\). 

Since
\(
    0\leq\eta_t\leq\mu_t^\pi,
\)
we have
\(\overline\mu_t\ll\mu_t^\pi\). Away from the active fibers,
\[
    \zeta_t(ds,da)
    =
    \eta_t(ds)\delta_{f_t(s)}(da) = \eta_t(ds)\overline\pi_t(da\mid s),
\]
and so \(\overline\pi_t(\cdot\mid s)=\delta_{f_t(s)}\) for \(\overline\mu_t\)-almost every such state.
Modify it on the remaining \(\overline\mu_t\)-null set to equal that
same admissible deterministic kernel pointwise. This modification
leaves \(\overline\Gamma\) unchanged.

Now let \(z=(t,s)\in\mathcal Z_\pi\). For every
\(a\in\mathcal A_\pi(z)\),
\[
    \overline\gamma_t(\{s\}\times\{a\})
    =
    \frac{1}{1-\alpha}
    \begin{cases}
        \gamma_t^\pi(\{s\}\times\{a\}),
            & a\neq f_t(s),\\[1mm]
        \gamma_t^\pi(\{s\}\times\{f_t(s)\})
        -\alpha q^f(z),
            & a=f_t(s).
    \end{cases}
\]
For every
\(a\in\mathcal A_\pi(z)\setminus\{f_t(s)\}\),
the displayed mass is strictly positive. Since
\(z\in\mathcal Z_\pi\), the set \(\mathcal A_\pi(z)\) contains at
least two actions, and therefore at least one such unselected action
exists. Consequently,
\(
    \overline\mu_t(\{s\})>0
    \text{ for every }z=(t,s)\in\mathcal Z_\pi.
\)
The displayed state--action masses therefore determine the
conditional support of
\(\overline\pi_t(\cdot\mid s)\).

The residual mass of the selected action \(f_t(s)\) is zero exactly
when \(q^f(z)>0\) and
\(
    \rho_z(\pi,f)=\alpha,
\)
that is, exactly when \(z\in G\). Otherwise, it is strictly positive.
Hence
\[
    \mathcal A_{\overline\pi}(z)
    =
    \begin{cases}
        \mathcal A_\pi(z)\setminus\{f_t(s)\},
            & z\in G,\\
        \mathcal A_\pi(z),
            & z\notin G.
    \end{cases}
\]
Outside \(\mathcal Z_\pi\), the modified residual kernels
agree with those of \(\pi\) at every state--time pair.
Moreover, every state--time pair in \(\mathcal Z_\pi\)
retains strictly positive state marginal mass under
\(\overline\pi\).
Thus \(\overline\pi\) is again a residual policy relative
to \(\pi^\star\).
Exactly one supported action is removed at each atom in
\(G\), while all other supports remain unchanged.
Consequently,
\(
    d_{\rm rnd}(\overline\pi)
    =
    d_{\rm rnd}(\pi)-|G|.
\)
\end{proof}

\subsection{Proof of Theorem~\ref{thm:weak-exact-nonstationary-flow} ---
\nameref{thm:weak-exact-nonstationary-flow}}

\begin{proof}
If \(D=0\), then \(\pi^\star\) is deterministic. Hence
\(\pi^\star=\delta_{f^0}\) for some admissible selector family
\(f^0\) and taking \(\beta_0=1\) proves the claim. Thus, we may still assume \(D\geq1\).

Set \(\pi^0:=\pi^\star\), choose any deterministic restriction \(\delta_{h^0}\) of \(\pi^0\), and set \(w_0:=1\). At iteration \(n\in\N_0\), provided \(d_{\rm rnd}(\pi^n)>0\), apply Lemma~\ref{lem:nonstat-residual-pivot} to \((\pi^n,h^n)\). Denote the resulting minimum ratio by \(\alpha_n\), the set of minimizers by \(G_n\), the residual policy by \(\pi^{n+1}\), and set \(k_n:=|G_n|\) and \(w_{n+1}:=w_n(1-\alpha_n)\). Then
\[
    \Gamma^{\pi^n}
    =\alpha_n\Gamma^{h^n}+(1-\alpha_n)\Gamma^{\pi^{n+1}},
    \qquad
    d_{\rm rnd}(\pi^{n+1})=d_{\rm rnd}(\pi^n)-k_n.
\]
At every active atom in \(G_n\), the action selected by \(h^n\) has
disappeared from the support of \(\pi^{n+1}\), while every
unselected supported action remains. We can therefore choose a deterministic
restriction \(\delta_{h^{n+1}}\) of \(\pi^{n+1}\) which
agrees with \(\delta_{h^n}\) away from \(G_n\) and selects
any remaining supported action at each atom of \(G_n\).

Since \(k_n\geq1\), the randomization degree strictly decreases at each iteration. The construction therefore stops after finitely many iterations, say \(N\), with \(d_{\rm rnd}(\pi^N)=0\). Summing the degree drops gives
\(
    \sum_{n=0}^{N-1}k_n=D.
\)
Thus, \(\mathcal Z_{\pi^N}=\varnothing\) and the terminal residual policy is a deterministic Markov policy, with \(\pi^N=\delta_{h^N}.\) Iterating the residual identities from above gives
\[
    \Gamma^\star
    =\sum_{n=0}^{N-1}w_n\alpha_n\Gamma^{h^n}
     +w_N\Gamma^{h^N}.
\]
All coefficients in this displayed mixture are strictly positive. Moreover,
\(
    w_n\alpha_n=w_n-w_{n+1}
\), so they telescope to
\(
    \sum_{n=0}^{N-1}w_n\alpha_n+w_N=w_0=1.
\)

It remains to refine the resulting sequence of deterministic restrictions in order to satisfy the simplicity property. Fix a randomized state-time atom
\(
    z_\ell=(t_\ell,s_\ell),
    \ell=1,\ldots,L.
\)
Each time \(z_\ell\in G_n\), exactly one action is removed from the
residual support at \(z_\ell\). Since this support initially has
cardinality \(r_\ell\) and the terminal residual is deterministic,
\(z_\ell\) belongs to the sets \(G_n\) exactly \(r_\ell-1\) times.

These successive removals induce an ordering of the original
action support. More precisely, let
\(
    b_{\ell,1}:=h^0_{t_\ell}(s_\ell).
\)
Whenever \(z_\ell\in G_n\) for the \(k\)-th time, the currently
selected action
\(
    b_{\ell,k}=h^n_{t_\ell}(s_\ell)
\)
is removed from the residual support and replaced by
\(
    b_{\ell,k+1}:=h^{n+1}_{t_\ell}(s_\ell).
\)
Since eliminated actions can never be selected again,
\(b_{\ell,1},\ldots,b_{\ell,r_\ell}\) are distinct and hence
\(
    \{b_{\ell,1},\ldots,b_{\ell,r_\ell}\}
    =
    \mathcal A^\star(z_\ell).
\)
Thus the splitting recursion induces, in every simplex factor, the
local ordering
\[
    b_{\ell,1}
    \longrightarrow
    b_{\ell,2}
    \longrightarrow
    \cdots
    \longrightarrow
    b_{\ell,r_\ell}.
\]

For each iteration \(n\), choose an arbitrary ordering
\(
    G_n
    =
    \{z_{n,1},\ldots,z_{n,k_n}\}.
\)
Starting from \(h^n\), change the selected actions at these
\(k_n\) atoms one at a time, in that order, to their values
under \(h^{n+1}\). This produces deterministic restrictions
of \(\pi^\star\),
\(
    \delta_{h^{n,0}},\ldots,\delta_{h^{n,k_n}},
\)
with
\(
    h^{n,0}=h^n
    \quad\text{and}\quad
    h^{n,k_n}=h^{n+1},
\)
and consecutive restrictions differing at exactly one
randomized state--time atom.

Concatenating these blocks, while identifying the common endpoint of
one block with the initial point of the next, yields
\(
    1+\sum_{n=0}^{N-1}k_n
    =
    D+1
\)
deterministic restrictions. Denote the resulting deterministic restrictions by
\(
    \delta_{f^0},\ldots,\delta_{f^D}
\)
and their corresponding vertices in \(P\) by
\(
    v^0,\ldots,v^D.
\)
By construction, the projection of this vertex sequence
onto each simplex factor \(\Delta_\ell\) follows the
local vertex ordering
\(
    \delta_{b_{\ell,1}}
    \longrightarrow
    \delta_{b_{\ell,2}}
    \longrightarrow
    \cdots
    \longrightarrow
    \delta_{b_{\ell,r_\ell}},
\)
disregarding the steps in which that component remains
unchanged. Thus the global sequence is obtained by
interleaving these local moves while preserving their
order within each factor.
By Remark~\ref{rem:other-staircase-simplices},
\(
    v^0,\ldots,v^D
\)
are distinct vertices forming a simple path in \(G(P)\)
and
\(
    \operatorname{conv}\{v^0,\ldots,v^D\}
\)
is a maximal staircase simplex of \(P\). In particular,
\(v^{j-1}\) and \(v^j\) are adjacent vertices of \(P\) for every
\(j=1,\ldots,D\).

Assign coefficient \(w_n\alpha_n\) to each genuine deterministic
restriction \(\delta_{h^n}\) selected during the splitting
procedure, coefficient zero to the \(k_n-1\) intermediate
restrictions inserted inside the \(n\)-th block and
coefficient \(w_N\) to the terminal restriction
\(\delta_{h^N}\). Relabeling these coefficients as
\(\beta_0,\ldots,\beta_D\), we obtain a sequence of
distinct deterministic restrictions
\(
    \delta_{f^0},\ldots,\delta_{f^D}
\)
satisfying the simplicity property, with
\(
    \beta_j\geq0,
    \,
    \sum_{j=0}^D\beta_j=1
    \text{ and }
    \Gamma^\star
    =
    \sum_{j=0}^D\beta_j\Gamma^{f^j}.
\)
\end{proof}

\subsection{Proof of Corollary~\ref{cor:adjacent-flow-mixture} ---
\nameref{cor:adjacent-flow-mixture}}

\begin{proof}
Let
\(\delta_{f^0},\ldots,\delta_{f^D}\)
and
\(\beta_0,\ldots,\beta_D\)
be given by
Theorem~\ref{thm:weak-exact-nonstationary-flow}.
By the barycentric closure of \(\mathcal D\),
\[
    P^{\mathrm{mix}}
    :=
    \sum_{j=0}^{D}
    \beta_j P^{f^j}
    \in\mathcal D.
\]
Hence there exists an admissible policy
\(\pi^{\mathrm{mix}}\) such that
\(P^{\pi^{\mathrm{mix}}}=P^{\mathrm{mix}}\).

Since the flow projection \(\Phi\) is affine,
\(
    \Gamma^{\pi^{\mathrm{mix}}}
    =
    \Phi(P^{\mathrm{mix}})
    =
    \sum_{j=0}^{D}
    \beta_j\Gamma^{f^j}
    =
    \Gamma^\star.
\)
As all criteria factor through the flow, \(\pi^{\mathrm{mix}}\) is feasible and optimal.
Moreover, the deterministic Markov policies
\(\delta_{f^0},\ldots,\delta_{f^D}\) satisfy the simplicity
property.
Thus, \(\pi^{\mathrm{mix}}\) is a simple \(D\)-deterministic
policy by definition. Moreover, \(
d_{\rm rnd}(\pi^{\rm mix})
=
d_{\rm rnd}(\Gamma^\star)
=
D.
\)
\end{proof}

\vskip 0.2in
\bibliography{JMLR_NonSta_Paper}

\end{document}